\documentclass[11pt,a4paper,oneside,reqno]{amsart}
\usepackage{shadethm,framed}
\usepackage[T1]{fontenc}
\usepackage[utf8]{inputenc}
\usepackage[english]{babel}
\usepackage[papersize={21cm,29.7cm},left=2.5cm,right=2.5cm,top=2.5cm,bottom=2.5cm]{geometry}
\usepackage{amsthm, amsfonts, amssymb, amsmath}
\usepackage{tikz,tikz-cd}
\usepackage{tcolorbox}
\usepackage{enumitem}
\usepackage{setspace}
\usepackage{caption}
\usepackage{calrsfs}
\usepackage{bbold}
\usepackage[normalem]{ulem}
\usepackage[all]{xy}
\usepackage{amsthm}

\definecolor{blou}{rgb}{0.66, 0.44, 0.98}
\usepackage[hidelinks,urlcolor=blue]{hyperref}
\hypersetup{
    colorlinks,
    linkcolor={blue!50!black},
    citecolor=blou,
    urlcolor={blue!80!black}
}

\usepackage{pgfplots}
\pgfplotsset{width=7cm, compat=1.10}
\usepgfplotslibrary{fillbetween}
\pgfmathdeclarefunction{poly}{0}{\pgfmathparse{sin(x)+x}}

\tikzcdset{arrow style=tikz,diagrams={>={Straight Barb[scale=0.8]},all arrow/.append style = -{Latex[scale=0.8]}}}

\tcbset{
    frame code={}
    center title,
    left=0pt,
    right=0pt,
    top=0pt,
    bottom=0pt,
    colback=red!70,
    colframe=white,
    width=\dimexpr\textwidth\relax,
    enlarge left by=0mm,
    boxsep=5pt,
    arc=0pt,outer arc=0pt,
    }

\makeatletter
\renewenvironment{proof}[1][\proofname]{\par
  \normalfont
  \trivlist
  \item[\hskip\labelsep\itshape
    #1.]\ignorespaces
}{%
  \endtrivlist
}
\makeatother

\newcounter{foo}

\newtheorem{lem}{Lemma}[section]
\newtheorem{cor}[lem]{Corollary}
\newtheorem{thm}[lem]{Theorem}
\newtheorem{introThm}[foo]{Theorem}
\newtheorem{fact}[lem]{Fact}
\newtheorem{prop}[lem]{Proposition}
\theoremstyle{definition}
\newtheorem{definition}[lem]{Definition}
\newtheorem{ex}[lem]{Example}
\newtheorem{examples}[lem]{Examples}
\newtheorem{rmk}[lem]{Remark}

\newtheorem{obs}[lem]{Observation}
\newtheorem{notation}[lem]{Notation}

\numberwithin{equation}{section}

\newcommand{\Cf}{\mathbb{C}}
\newcommand{\Rf}{\mathbb{R}}
\newcommand{\Hf}{\mathbb{H}}
\newcommand{\Sf}{\mathbb{S}}

\newcommand{\SL}{\operatorname{SL}}
\newcommand{\PSL}{\operatorname{PSL}}
\newcommand{\SO}{\operatorname{SO}}
\newcommand{\PSO}{\operatorname{PSO}}

\newcommand{\GL}{\operatorname{GL}}
\newcommand{\PGL}{\operatorname{PGL}}

\newcommand{\Sp}{\operatorname{Sp}}
\newcommand{\PSp}{\operatorname{PSp}}

\newcommand{\g}{\mathfrak{g}}

\newcommand{\aaa}{\mathfrak{a}}
\newcommand{\sll}{\mathfrak{sl}}

\newcommand{\Gr}{\mathrm{Gr}}

\def\Or{o}

\newcommand{\sgn}{\varepsilon}

\newcommand{\PP}{\mathbb{P}}

\newcommand{\Ad}{\operatorname{Ad}}

\newcommand{\E}{\mathcal{E}}
\newcommand{\F}{\mathcal{F}}

\renewcommand{\qed}{\hfill\square}

\newcommand{\Orb}{\mathcal{O}_\theta^\rho}
\newcommand{\RP}{\mathbb{RP}}

\newcommand{\diag}{\mathrm{diag}}
\newcommand{\Zf}{\mathbb{Z}}

\newcommand{\h}[1]{\widehat{#1}}
\newcommand{\Deck}{\operatorname{Deck}}

\newcommand{\CSL}{\widetilde{\mathrm{SL}}}

\newcommand{\MT}{\mathfrak{L}_\theta}
\newcommand{\MG}{\mathfrak{L}}
\newcommand{\FT}{\mathcal{F}_\theta}
\newcommand{\sign}{\varepsilon}

\newcommand{\ie}{i.e.}
\newcommand{\eg}{e.g.}
\newcommand{\resp}{resp.}

\makeatletter
\newcommand{\tpitchfork}{%
  \vbox{
    \baselineskip\z@skip
    \lineskip-.52ex
    \lineskiplimit\maxdimen
    \m@th
    \ialign{##\crcr\hidewidth\smash{$-$}\hidewidth\crcr$\pitchfork$\crcr}
  }%
}
\makeatother

\title{Topological aspects of Anosov representations}
\author{Fanny Kassel and Alexander Nolte}
\address{Laboratoire Alexander Grothendieck, CNRS \& Institut des Hautes \'Etudes Scientifiques, Universit\'e Paris-Saclay, 35 route de Chartres, 91440 Bures-sur-Yvette, France}
\email{kassel@ihes.fr, nolte@ihes.fr}
\date{\today}
\thanks{A.N.~was supported by NSF-DMS grant 2502952.}

\begin{document}

\begin{abstract}
Let $\Gamma$ be the fundamental group of a closed orientable surface of genus $g\geq 2$.
We prove a general formula that relates the characteristic invariant of an Anosov representation of $\Gamma$ into a real semisimple Lie group to the homotopy type of its limit curve.
In the process, we establish strong constraints on homotopy types of limit curves of Anosov representations and build a framework for understanding eigenvalue-sign data for these representations.

We derive several applications.
For instance, all non-Hitchin Borel Anosov representations of $\Gamma$ into $\PSL(n,\Rf)$ lie in the same, explicitly determined, connected component of the $\PSL(n,\Rf)$-character variety of~$\Gamma$ if $n=3$, $n$ is even, or $g$ is odd.
We determine explicitly all possible values of the characteristic invariant for $P_n$-Anosov representations of $\Gamma$ into $\Sp(2n,\Rf)$.
We also obtain some new settings in which every Gromov hyperbolic group admitting an Anosov representation is virtually a surface group or a free group.
\end{abstract} 
\maketitle

\tableofcontents

\section{Introduction}

In this paper, we study topological invariants of Anosov representations of fundamental groups $\Gamma_g$ of closed orientable surfaces $S_g$ of genus $g \geq 2$ into real semisimple Lie groups $G$.

Anosov representations, introduced by Labourie \cite{labourie2006anosov} for $G = \SL(n,\Rf)$ and by Guichard-Wienhard for general linear semisimple $G$ \cite{guichardWienhard2012anosov}, are discrete and faithful representations with strong dynamical properties, which form an open subset of the representation variety $\mathrm{Hom}(\Gamma_g,G)$.
This openness stands in contrast to the rigidity that had previously dominated the theory of discrete subgroups of semisimple Lie groups of real rank at least $2$ (\eg~\cite{baderFisherMillerStover,kazhdan1967connection,kleinerLeeb1997rigidity,margulis1975arithmeticity,margulis1975discrete,mostow1973strong}), and leads to a deformation theory in higher rank that extends that of convex cocompact representations in rank $1$.
Ensuing developments have shown both that many of the remarkable aspects of the rank-$1$ settings of Teichm\"uller theory and Kleinian groups persist in higher rank \cite{bonahonDreyer2017hitchin,bridgeman2015pressure,burgerPozzetti2017Maximal,choi1993convex,goldman1990convex,kapovichLeebPorti2018dynamics,leeZhang2017collar,ouyangTamburelli2021limits,potrie2017eigenvalues-entropy}, and the emergence of rich new phenomena \cite{bradlowGarciaPradaGothenOliveira2024General,guichard2008convex,nolte2023leaves,stecker2023balanced,zhang2015degeneration}.

A fundamental result in Teichm\"uller theory, whose proof was completed by Goldman \cite{fenchelNielsen2003discontinuous,goldman1988components,goldman1980discontinuous,kazdanMargulis1968selberg,weil1960discrete}, is the topological rigidity of Fuchsian representations into $\PSL(2,\Rf)$.
Namely, a representation $\rho : \Gamma_g \to \PSL(2,\Rf)$ is discrete and faithful (which in this setting is equivalent to Anosov) if and only if its Euler class $\chi(\rho)$ is given by $\pm (2g-2)$ in $\pi_1(\PSL(2,\Rf)) \cong \Zf$.

One direction of this rigidity has been shown by Burger-Iozzi-Wienhard to extend to Hermitian Lie groups of tube type: representations of $\Gamma_g$ to such groups with extremal Toledo invariant are discrete and faithful \cite{burgerIozziWienhard2010surface}, and in fact Anosov \cite{guichardLabourieWienhard2026positivity}.
Here the Toledo invariant of a representation $\rho$ is essentially its \textit{characteristic invariant} $\chi(\rho)$.
We study the other direction of this rigidity: constraints on the characteristic invariant $\chi(\rho)$ from the condition that $\rho$ be Anosov.

Our main result (Theorem~\ref{thm:main}) is an extension of the result that Fuchsian representations have characteristic invariant $\pm (2g-2)$ to Anosov representations of surface groups into any simple real Lie group $G$, and sees new phenomena that emerge in this generality.
As applications of Theorem~\ref{thm:main}, we give restrictions on which connected components of the $G$-character variety $\mathfrak{X}_G(\Gamma_g)$ of~$\Gamma_g$ contain Anosov representations (\S\,\ref{ss:sample-applications} and \ref{ss:component-constraints}).
We work in general, but note that Theorem~\ref{thm:main} is already new for $\SL(3,\Rf)$.

Our methods have a number of other consequences.
First, we produce strong constraints on homotopy types of limit maps of Anosov representations (Theorem~\ref{thm:homotopy-central}), and we develop a framework for studying the eigenvalue-sign data of Anosov representations into general semisimple Lie groups.
Our methods are also relevant to the question of what Gromov hyperbolic groups admit Anosov representations: we exhibit (Theorem~\ref{thm:sambarino}) new pairs $(G, P)$ of simple Lie groups $G$ and parabolic subgroups $P$ such that if an infinite Gromov hyperbolic group $\Gamma$ has a $P$-Anosov representation into~$G$, then $\Gamma$ is virtually a surface group or a free group.

\subsection{Sample applications} \label{ss:sample-applications}

Before stating our general results, we illustrate the sort of consequences they have in examples by discussing restrictions on what connected components of the $G$-character variety $\mathfrak{X}_G(\Gamma_g)$ of~$\Gamma_g$ contain Anosov representations when $G$ is $\PSL(n,\Rf)$ or $\Sp(2n,\Rf)$.
These restrictions are expressed through constraints on the characteristic invariant $\chi(\rho)$, which is valued in $\pi_1(G)$.

\subsubsection{{$\PSL(n,\Rf)$}} \label{sss:SL-intro}

The Anosov condition is a strengthening of discrete and faithfulness that is satisfied by all discrete and faithful representations $\rho: \Gamma_g \to \PSL(2,\mathbb{R})$.
To be precise, for a representation $\rho : \Gamma_g \to \PSL(n,\Rf)$, write the $i^\mathrm{th}$-largest singular value of $\rho(\gamma)$ as $e^{\sigma_i(\gamma)}$ for $i =1,\dots,n$.
Then $\rho$ is \textit{$P_i$-Anosov} for an index $i\in\{1,\dots,n-1\}$ if and only if $\sigma_i(\gamma) - \sigma_{i+1}(\gamma)$ grows coarsely linearly in the word length of $\gamma$ with respect to a finite generating set of $\Gamma_g$ (\cite{bochiPotrieSambarino2019Anosov,kapovitchLeebPorti2018morse}, see \S\,\ref{ss:Anosov-reps}).
Note that $P_i$-Anosov is equivalent to $P_{n-i}$-Anosov.
If $\rho$ is $P_i$-Anosov for all $i$, then $\rho$ is said to be \textit{Borel Anosov}.
Experience has shown that for $n\geq 4$, Borel Anosov representations are much more difficult to construct than representations that are only required to be $P_i$-Anosov for a single $i$ (and $n-i$) \cite{dancigerGK2018pseudohyperbolic,dancigerGueritaudKassel2024ConvexCocompact,deyKapovitch2025klein,doubaFlechellesWeismanZhu2025cubulated,doubaTsouvalas2024Anosov}.

The fundamental group $\pi_1(\SL(n,\Rf))$ is isomorphic to $\pi_1(\SO(n)) \cong \Zf/2\Zf$ for all $n \geq 3$; we write its nontrivial element as $c$.
In odd dimensions, $\PSL(2k+1,\Rf) = \SL(2k+1,\Rf)$.
In even dimensions, $\pi_1(\PSL(2k,\Rf))$ for $k > 1$ is a group of order $4$ containing $\pi_1(\SL(2k,\Rf)) = \{e,c\}$; we have $\pi_1(\PSL(2k,\Rf)) \cong (\Zf/2\Zf)^2$ if $k$ is even and $\pi_1(\PSL(2k,\Rf)) \cong \Zf/4\Zf$ if $k$ is odd.

We begin with $\SL(2k+1,\Rf)$, where the character variety $\mathfrak{X}_{\SL(2k+1,\Rf)}(\Gamma_g)$ has $3$ connected components \cite{hitchin1992lie}.
One, the \textit{Hitchin component} $\mathcal{H}_{2k+1}$, consists entirely of Borel Anosov representations $\rho$ with $\chi(\rho) = e$.
The other two components are distinguished by $\chi(\rho)$, and we write them correspondingly as $\mathcal{C}(e)$ and $\mathcal{C}(c)$.

In the special case of $n=3$, as mentioned above, there is only one Anosov condition.
Barbot \cite{barbot2001flag} has examples of non-Hitchin Anosov representations of $\Gamma_g$ into $\SL(3,\Rf)$.
They all lie in the same component of $\mathfrak{X}_{\SL(3,\Rf)}(\Gamma_g)$, and for these examples the value $\chi(\rho)$ alternates in $g$ with pattern $\chi(\rho) = c^{g-1}$.
Whether the other component $\mathcal{C}(c^g)$ contains Anosov representations has been a well-known question.
The analogue for triangle groups was solved by Lee-Lee-Stecker \cite{leeLeeStecker2026anosov}; we give the case of closed orientable surface groups.

\begin{cor} \label{cor:SL3}
	In $\mathfrak{X}_{\SL(3,\Rf)}(\Gamma_g)$, the component $\mathcal{C}(c^g)$ contains no Anosov representations.
\end{cor}

Cor.\,\ref{cor:SL3} was also obtained independently by Faraco-Rungi \cite[Th.\,B]{faracoRungi2026branched} and by Brum-Carvajales-Potrie \cite[Th.\,1.4]{brumCarvajalesPotrie2026}.
The work of Faraco-Rungi is a broad study of the geometry of non-Hitchin representations $\rho$ of $\Gamma_g$ to $\SL(3,\Rf)$; their proof of Cor.\,\ref{cor:SL3} uses the natural flat $\Rf^3$-bundle over $T^1(S_g)$ associated to~$\rho$.
The work of Brum-Carvajales-Potrie focuses on Anosov representations $\rho$ of $\Gamma_g$ into $\SL(3,\Rf)$ and on the associated cocompact domain of discontinuity $\Omega_\rho$ in the full flag manifold of $\Rf^3$ (from \cite{barbot2010three}); their proof of Cor.\,\ref{cor:SL3} uses the structure of the quotient $\rho(\Gamma_g)\backslash\Omega_\rho$ as a circle bundle over~$S_g$, which they compute explictly.
We note that Brum-Carvajales-Potrie also apply their methods to exhibit the existence of discrete and faithful representations of $\Gamma_g$ into $\SL(3,\Rf)$ that are not limits of Anosov representations.

For $\SL(2k+1,\Rf)$ with $k > 1$, all components of $\mathfrak{X}_{\SL(2k+1,\Rf)}(\Gamma_g)$ contain $P_1$-Anosov representations (see Example~\ref{ex:limit-curve-indifferent}), but we find a constraint for Borel Anosov representations.

\begin{cor}
	In $\mathfrak{X}_{\SL(2k+1,\Rf)}(\Gamma_g)$ with $k > 1$, the component $\mathcal{C}(c)$ contains Borel Anosov representations if and only if $g$ is even, and $\mathcal{C}(e)$ always contains Borel Anosov representations.
\end{cor}

We now turn to $\PSL(2k,\Rf)$ with $k > 1$, where the character variety $\mathfrak{X}_{\PSL(2k,\Rf)}(\Gamma_g)$ has $6$ connected components, and a $\Zf/2\Zf$-action on the connected components by conjugation in $\PGL(2k,\Rf)$.
Two of these components are Hitchin components $\mathcal{H}_{2k}$ and $\overline{\mathcal{H}}_{2k}$, which are conjugate in $\PGL(2k,\Rf)$ and consist of Borel Anosov representations $\rho$ with $\chi(\rho)= c^{k(g-1)}$.
The four other components are distinguished by $\chi(\rho)$.
Of them, $\mathcal{C}(e)$ and $\mathcal{C}(c)$ (corresponding respectively to $\chi(\rho)=e$ and $\chi(\rho)=c$), are fixed by the $\Zf/2\Zf$-action.
The remaining two components of $\mathfrak{X}_{\PSL(2k,\Rf)}(\Gamma_g)$ are interchanged if and only if $k$ is odd.
In this setting, we prove the following rigidity result, showing a genus alternation phenomenon in half of the dimensions.

\begin{cor}
	In $\mathfrak{X}_{\PSL(2k,\Rf)}(\Gamma_g)$ with $k > 1$, all non-Hitchin Borel Anosov representations lie in $\mathcal{C}(c^{k(g-1)})$.
	More generally, for odd $i \in \{1,\dots,k-1\}$, all non-Hitchin $P_i$-Anosov representations lie in $\mathcal{C}(e)$ or $\mathcal{C}(c)$.
\end{cor}

When $3$ divides $2k$, it was recently shown in \cite{yaoZhang2026NonHitchin} that non-Hitchin Borel Anosov representations of $\Gamma_g$ into $\PSL(2k,\Rf)$ exist, and so our constraint is sharp in these cases.
The construction of \cite{yaoZhang2026NonHitchin} leads us to expect that it is likely to be sharp in general.
For Borel Anosov representations of $\Gamma_g$ into $\SL(2k+1,\Rf)$ and $P_1$-Anosov representations of $\Gamma_g$ into $\PSL(n,\Rf)$ with $g \geq 3$, these results are also sharp (see \S \ref{ss:constructions-components-exs}).

\subsubsection{{$\Sp(2n,\Rf)$}} \label{sss:Sp-intro}

In contrast to the case of $G = \SL(n,\Rf)$ for $n\geq 3$, we show that the classical behavior in $\SL(2,\Rf) = \Sp(2,\Rf)$ extends to the symplectic groups $\Sp(2n,\Rf)$ for $n\geq 2$, as we now describe.
In order to give a statement independent of the parity of~$n$, we work in $\Sp(2n,\Rf)$ instead of $\PSp(2n,\Rf)$.
The Anosov condition has the same meaning in $\Sp(2n,\Rf)$ as in $\SL(2n,\Rf)$, in the sense that a representation $\rho : \Gamma_g \to \Sp(2n,\Rf)$ is $P_i$-Anosov in $\Sp(2n,\Rf)$ if and only if it is $P_i$-Anosov in $\SL(2n,\Rf)$.
In $\Sp(2n,\Rf)$, a special role is played by $P_n$-Anosov representations.

We have $\pi_1(\Sp(2n,\Rf)) \cong \Zf$, and a Milnor-Wood type inequality \cite{clercOrsted2003Gromov,domicToledo1987Gromov} shows that for any representation $\rho : \Gamma_g \to \Sp(2n,\Rf)$, the characteristic invariant $\chi(\rho)\in\Zf$ (which in this setting is called the \emph{Toledo invariant}) satisfies $|\chi(\rho)| \leq n(g-1)$.
There are many \textit{maximal components} with the maximal value $|\chi(\rho)| = n(g-1)$, and these components consist entirely of $P_n$-Anosov representations \cite{burgerIozziLabourieWienhard2005}.
For any $k \in \Zf$ with $|k| < n(g-1)$, there are representations with $\chi(\rho) = k$.
For $n=2$ it is known that for $|k| < n(g-1)$, the space $\chi^{-1}(k)$ is connected \cite{gothenOliveira2012rankTwo}; the analogue is an open problem for general $\Sp(2n,\Rf)$ and is expected to hold \cite{bradlow2024global}.

We determine what characteristic values are obtained by $P_n$-Anosov representations:

\begin{cor}
	For $n\geq 1$ and $k \in \Zf$, there are $P_n$-Anosov representations $\rho : \Gamma_g \to \Sp(2n,\Rf)$ with $\chi(\rho) = k$ if and only if $k = (n-2j)(g-1)$ for some integer $0 \leq j \leq n$.
\end{cor}

Similar constraints hold for other Hermitian Lie groups $G$ of tube type (Theorem~\ref{thm:components-hermitian}).

\subsection{A general formula} \label{subsec:intro-main-result}

Let us now turn to stating our main result.
In $\PSL(n,\Rf)$, the Anosov condition is quantified by a set of indices $\theta \subset \{1, \dots, n-1\}$ specifying the $i$ for which a representation $\rho$ is $P_i$-Anosov.
For general Lie groups, the choice of $\theta \subset \{1, \dots, n-1\}$ is generalized to a set $\theta \subset \Delta$, where $\Delta$ is a choice of simple roots for the restricted root system of $G$, see \S\,\ref{ss:Anosov-reps}.

We need to introduce three other objects to state Theorem~\ref{thm:main}.
First, any $P_\theta$-Anosov representation $\rho: \Gamma_g \to G$ induces a continuous equivariant \textit{limit curve} $\xi : \partial \Gamma_g \to G/P_\theta$ from the Gromov boundary $\partial \Gamma_g \cong \Sf^1$ of $\Gamma_g$ to the \textit{flag manifold} $G/P_\theta$.
Let $[\xi] \in \pi_1(G/P_\theta)$ be its homotopy type.

Second, the natural projection $G \to G/P_{\theta}$ induces a group homomorphism $j_\theta: \pi_1(G) \to \pi_1(G/P_\theta)$, which we call the \textit{$\theta$-visibility homomorphism}.
Its image $J_\theta := \mathrm{Im}(j_{\theta})$ identifies with $\pi_1(G)/\ker(j_{\theta})$; we call it the \textit{$\theta$-visible quotient} of $\pi_1(G)$.
The point of this terminology is that if $\alpha \in \pi_1(G)$, then $j_\theta(\alpha)$ is the information about $\alpha$ that can be seen from its action on the universal cover of $G/P_\theta$.

The final object is a new invariant $\sgn_\theta(\rho)$ of an Anosov representation $\rho : \Gamma_g\to G$ that we call the \textit{$\theta$-sign invariant} of $\rho$.
We give a definition of sign invariants in \S\,\ref{ss:sign-class}, and for now note a few of their properties.
First, $\sgn_\theta(\rho)$ is valued in a subgroup $C_\theta(G)$ of $J_\theta$ of order at most $2$ when $G$ is simple, and is determined by the action of $\rho(\Gamma_g)$ on the connected components of the preimage of $\xi(\partial \Gamma_g)$ in the \textit{oriented flag manifold} $G/P_{\theta}^0$.
Second, $\sgn_\theta(\rho)$ is defined in terms of a Lie-theoretic generalization of signs of eigenvalues (see \S\,\ref{ss:signs}) that adapts Benoist's \textit{group of signs} \cite{benoist2005convexesIII} to a parabolic subgroup which is not necessarily minimal.

We express the purely algebraic invariant $j_\theta(\chi(\rho))$ of an Anosov representation $\rho$ in terms of the geometric invariants $\sgn_\theta(\rho)$ and $[\xi]$, which reflect the action of $\rho$ on the flag manifold $G/P_{\theta}$.

\begin{introThm}\label{thm:main}	
	Let $G$ be a connected semisimple real Lie group, let $\rho: \Gamma_g \to G$ be a $P_\theta$-Anosov representation with limit curve $\xi : \partial \Gamma_g \to G/P_\theta$ and $\theta$-sign invariant $\sgn_\theta(\rho)$, and let
$j_\theta(\chi(\rho))$ be the image of the characteristic invariant $\chi(\rho)$ in $\pi_1(G/P_\theta)$. Then
	\begin{align}
		j_\theta(\chi(\rho)) = \sgn_\theta(\rho) [\xi]^{2g-2}.\label{eq:main-formula}
	\end{align}
\end{introThm}

\subsubsection*{Remarks}

We make a few remarks on Theorem~\ref{thm:main}.
First, if $G$ is split and $\Delta = \theta$, then $j_\Delta$ is an injection.
So Theorem~\ref{thm:main} gives a formula for $\chi(\rho)$ in this case.
In general, the kernel of~$j_\theta$ is closely related to Guichard-Wienhard's notion of $\Theta$-positivity \cite{guichardWienhard2022generalizinglusztigs} (see \S\,\ref{s:orb-tameness-group-by-group}).
In particular, $j_\Delta$ is nontrivial if and only if $G$ admits a nontrivial $\Theta$-positive structure.
So we restrict our attention to groups admitting positivity structures below.

Second, every term in (\ref{eq:main-formula}) is necessary.
We give examples in $\PSL(n,\Rf)$ for $n > 3$ of $P_1$-Anosov representations where $\varepsilon_\theta(\rho)$ and $[\xi]$ do not determine $\chi(\rho)$ (Ex.~\ref{ex:limit-curve-indifferent}), so considering $j_\theta(\chi(\rho))$ is necessary.
Similarly, using work of Kineider-Troubat \cite{kineiderTroubat2026connected}, we construct Anosov representations $\rho : \Gamma_g \to \SO(n,3n)^0$ for which $\varepsilon_\theta(\rho)$ is nontrivial (\S\,\ref{ss:nonvanishing-sign-exs}).
So the $\sgn_\theta(\rho)$ term is also necessary.

Third, the sign invariant is an object that emerges in higher rank and always vanishes for Anosov representations into $\PSL(n,\Rf)$ and $\PSp(2n,\Rf)$ (\S\,\ref{ss:intro-signs-limit-curves}).
It comes from fundamental groups of flag manifolds $\pi_1(G/P_\theta)$ not being abelian in general, a phenomenon which is responsible for much of the difficulty of Theorem~\ref{thm:main}.

We mention that while Theorem~\ref{thm:main} simultaneously treats all simple $G$ and $\theta \subset \Delta$, for most specific $(G,\theta)$, (\ref{eq:main-formula}) simplifies in some way due to constraints on $[\xi]^{2g-2}$ or $\sgn_\theta(\rho)$ (Table \ref{table:constraints}).
Our constraints on $[\xi]^{2g-2}$ fully characterize what values of $[\xi]^{2g-2}$ can occur in all real semisimple Lie groups $G$.
We prove a number of restrictions on $\sgn_\theta(\rho)$, but more remains to be understood of them.
For instance, we do not know of examples of Borel Anosov representations $\rho$ of $\Gamma_g$ into split groups for which $\sgn_\Delta(\rho)$ is nontrivial.

\begin{table}
	\begin{center}
		\begin{tabular}{ | c | c | c | c| }
			\hline
			Group Family & Range & Constraint & $\# \pi_1(G)$ \\
			\hline
			$\SL(3,\Rf)$  & & $\chi(\rho) = c^{g-1}$ if $\rho$ not Hitchin & $2$ \\
			\hline
			$\SL(2k+1,\Rf)$ & $k\geq 1$ & $\chi(\rho) \in \{e, c^{g-1}\}$ & 2 \\
			\hline
			$\PSL(2k,\Rf)$ & $k\geq 2$ even & $\chi(\rho) = e$ & $4$ \\ 
			\hline
			$\PSL(2k,\Rf)$ & $k\geq 3$ odd & $\chi(\rho) = c^{g-1}$ & $4$ \\
			\hline
			$\mathrm{SO}(n,n+1)^0$ & $n\geq 3$ & $\chi(\rho) \in \{e,c\}$ & $4$ \\
			\hline
			$\mathrm{PSO}(2k+1, 2k+1)^0$ & $k\geq 1$ & $\chi(\rho) \in \{e,c\}$ & $4$ \\
			\hline
			$\mathrm{PSO}(2k,2k)^0$ & $k\geq 1$ & $\chi(\rho) \in \{e,c\}$ & $8$ \\
			\hline
			$E_{7(7)}$ & & $\chi(\rho) \in \{e,c\} $ & $4$ \\
			\hline
		\end{tabular}
	\end{center}
	\caption{Constraints on $\chi(\rho)$ for Borel Anosov representations $\rho$ into split groups $G$ with finite $\pi_1(G)$. Here, $c$ is the unique nontrivial central element of $\pi_1(G/P_\Delta)$. We have $c^2 =e$.} \label{table:split-component-constraints}
\end{table}

\subsection{Component constraints}\label{ss:component-constraints}

In many cases, Theorem~\ref{thm:main} and the constraints we prove on $\sgn_\theta(\rho)$ and $[\xi]$ limit the possible values of $\chi(\rho)$.
Since $\chi(\rho)$ is constant on connected components of $\mathfrak{X}_G(\Gamma_g)$, results from the large literature on component classifications in $\mathfrak{X}_G(\Gamma_g)$ (\eg~\cite{apariciArroyBradlowEtAl2019SOHiggs,bradlow2024global,bradlowGarciaPradaGothen2003Surface,guichardWienhard2010topological}) can then be used to deduce constraints on what connected components of $\mathfrak{X}_G(\Gamma_g)$ contain Anosov representations as in \S\,\ref{ss:sample-applications}.
What is new here, and cleaner to state, are the constraints on $\chi(\rho)$.
So we phrase the constraints in this way.

The following three results give such applications of Theorem~\ref{thm:main}.

First, the case of $\PSL(n,\Rf)$ in \S\ref{sss:SL-intro} (including the case of $\PSL(3,\Rf)$ treated in \cite{brumCarvajalesPotrie2026,faracoRungi2026branched}) fits into the following family of restrictions:

\begin{introThm}[Component Constraints: $G$ Split]\label{thm:components-split} For $G$ a connected simple split real Lie group that is not Hermitian, let $c$ be the unique nontrivial central element of $\pi_1(G/P_\Delta)$.
	Then Borel Anosov representations $\rho: \Gamma_g \to G$ satisfy the restrictions on $\chi(\rho)$ given by Table \ref{table:split-component-constraints}.
\end{introThm}

Second, the case of  $\Sp(2n,\Rf)$ in \S\,\ref{sss:Sp-intro} is derived from the following general result:

\begin{introThm}[Component Constraints: $G$ Hermitian]\label{thm:components-hermitian}
Let $G$ be a connected simple Hermitian Lie group of tube type with trivial center, and let $\theta=\{\beta\}$ where $\beta\in\Delta$ is the long simple restricted root.
Then
\begin{enumerate}
  \item \label{case:full-J} $j_{\theta}(\pi_1(G)) = \pi_1(G/P_\theta) \cong \Zf$ if $G = \PSp(4n+2,\Rf)$, $\mathrm{PSU}(n,n)$, $\mathrm{PSO}^*(4n)$, $\PSO(2,2n)^0$, or $E_{7(-25)}$;
  \item \label{case:half-J} $j_{\theta}(\pi_1(G))$ is an index-2 subgroup of $\pi_1(G/P_\theta) \cong \Zf$ if $G = \PSp(4n,\Rf)$ or $\SO(2,2n+1)^0$.
\end{enumerate}
Let $t_\beta$ be a generator of $\pi_1(G/P_\theta)$.
For $k\in\Zf$, there is a $P_\theta$-Anosov representation $\rho : \Gamma_g\to G$ with $j_\theta(\chi(\rho)) = k\,t_\beta$ if and only if
\begin{align} \label{eqn:components-hermitian}
k = (\mathrm{rank}_{\Rf}(G) - 2j) (2g-2) \text{ for some integer }0 \leq j \leq \mathrm{rank}_{\Rf}(G).
\end{align}
\end{introThm}

Here, the constraints in \eqref{eqn:components-hermitian} are stronger by a factor of $2$ in case (\ref{case:full-J}) on $j_\theta(\pi_1(G))$ compared to case (\ref{case:half-J}).
We note that Barbot \cite{barbot2015deformations} gave related results using the bounded Euler class for convex cocompact $P_1$-Anosov representations into $\SO(2,n)^0$, which in particular have $[\xi] = e$.

Finally, in some non-split $\mathrm{PSO}(p,q)^0$, we obtain further restrictions.
For restricted root systems of type $B_n$ and $F_4$, let $\Theta \subset \Delta$ be the set of long simple restricted roots, so that $(\mathfrak{g}, \Theta)$ is positive in the sense of Guichard-Wienhard.

\begin{introThm}[Component Constraints: $\mathrm{PO}(p,q)^0$]\label{thm:components-PO}
	If $p$ and $q$ are even with $4 \leq p < q - 1$, then $\pi_1(\mathrm{PO}(p,q)^0)$ has order $8$ and the image of $j_\Theta$ has order $4$.
	If $\rho : \Gamma_g \to \mathrm{PO}(p,q)^0$ is $\Theta$-Anosov, then $j_\Theta(\rho) \in \{e,c\}$.
\end{introThm}

For the other simple $G$ with $\Theta$-positive structures, Theorem~\ref{thm:main} gives a way of computing data about $\chi(\rho)$, but our methods do not constrain $j_\Theta(\chi(\rho))$.
The data obtained is as follows.
If $p,q\geq 3$ and $p$ or $q$ is odd, then $\pi_1(\mathrm{PO}(p,q)^0)$ has order $4$ and $\mathrm{Im}(j_\Theta)$ has order $2$.
For all $G$ with restricted root system of type $F_4$, the map $j_\Theta$ has image of order $2$.
For $F_{4(4)}$ the map $j_\Theta$ is an isomorphism, for $E_{6(2)}$ we have $\mathrm{ker}(j_\Theta) \cong \Zf/3\Zf$, and for $E_{7(-5)}$ we have $\mathrm{ker}(j_\theta) \cong \Zf/2\Zf$.

Thms \ref{thm:components-split}, \ref{thm:components-hermitian}, and~\ref{thm:components-PO} are all based on the following.

\begin{introThm}[Simplifications]\label{thm:simplifications}
	Let $G$ be a simple real Lie group with trivial center, $\theta \subset \Delta$, and $\rho : \Gamma_g \to G$ be $P_\theta$-Anosov.
	Then the homotopy type $[\xi]$ satisfies the constraints in Table \ref{table:constraints}.
	
	Furthermore, $\sgn_\theta(\rho) = e$ if $G = \PSL(n,\Rf)$ or if $G$ is a Hermitian group of tube type.
	If $\theta$ contains no subset $\Theta$ for which $(\mathfrak{g}, \Theta)$ is positive, then $\sgn_\theta(\rho) = [\xi]^{2g-2} = e$.
\end{introThm}

The constraints given by Theorem~\ref{thm:simplifications} on the value of $[\xi]^{2g-2}$ are sharp, see \S\,\ref{s:components}.

\begin{table}
	\begin{tabular}{ | c | c | c|  }
		\hline
		Constraint & Group & $\theta \subset \Delta$  \\
		\hline
		$[\xi]^{2g-2} = e $ & $G$ split, type $A_{4k-1} , B_p, D_q, E_6, E_8, F_4,G_2 $  & All $\theta$ \\ 
		\, & $G$ not split and not Hermitian of tube type & All $\theta$ \\
		\hline
		$[\xi]^{2g-2} = c^{g-1}$ & $\PSL(4k+2,\Rf), E_{7(7)}$ & $\theta = \Delta$ \\
		\, & $\SL(3,\Rf)$ if $\rho$ not Hitchin & $\theta = \Delta$ \\
		\hline
		$[\xi]^{2g-2} \in \{ e, c^{g-1}\}$ & $\SL(2k+1, \Rf)$ & $\theta = \Delta$ \\
		\hline
		$[\xi] \notin 2 \pi_1(G/P_\theta),$ & $\PSp(4k+2,\Rf), \mathrm{PSU}(2k+1,2k+1)$ & $\beta \in \theta$, $\beta$ long \\
		$[ \langle [\xi] \rangle : \pi_1(G/P_\theta) ] \leq \mathrm{rank}_{\Rf}(G)$ &  $\mathrm{PSO}^*(8k+4), E_{7(-25)}$ & $\beta \in \theta$, $\beta$ long  \\
		\hline
		$[\xi] \in 2\pi_1(G/P_\theta)$, & $\mathrm{PSU}(2k,2k)$, $\mathrm{PSO}^*(8k)$, $\mathrm{SO}(2,p)^0$  & $\beta \in \theta,$ $\beta$ long \\
		$[ \langle [\xi] \rangle : \pi_1(G/P_\theta) ] \leq \mathrm{rank}_{\Rf}(G)$ & $\PSp(4k,\Rf)$ & $\{\beta\} = \theta,$ $\beta$ long \\
		\hline
	\end{tabular}
	\caption{Constraints satisfied by $[\xi]$ for simple $G$ with trivial center, valid for all $k \geq 1, p \geq 3$, and $ q \geq 4$. }\label{table:constraints}
\end{table}

\subsection{Constraints}\label{ss:intro-signs-limit-curves}

An important role in both the proof of Theorem~\ref{thm:main} and its applications is played by new structure results we obtain on limit curves and eigenvalue signs of Anosov representations.
We explain these results here.

We begin by giving a simply stated consequence of the general result (Theorem~\ref{thm:homotopy-central}).

\begin{cor}[Centrality]\label{cor:centrality}
Let $G$ be a connected simple real Lie group with trivial center, $\theta\subset\Delta$ a subset of the simple restricted roots of~$G$, and $\xi : \partial\Gamma_g\to G/P_{\theta}$ the limit map of a $P_\theta$-Anosov representation of $\Gamma_g$ into~$G$.
		Then the homotopy type $[\xi]$ is contained in the center of $\pi_1(G/P_\theta)$ as soon as $G$ is not $\PSL(n,\Rf)$ or the split real form of $E_6$, or as soon as $\theta \neq \Delta$.
\end{cor}

We note that the center of $\pi_1(G/P_\Delta)$ is typically small for non-Hermitian $G$.
For instance, for the exceptional split groups of type $E_7, E_8, F_4,$ and $G_2$, the sizes of $\pi_1(G/P_\Delta)$ are given by  256, 512, 32, and 8 and the sizes of $Z(\pi_1(G/P_\Delta))$ are given by 4, 2, 8, and 2, respectively.

We now turn to stating our constraints fully.
In \S\,\ref{ss:signs}, we introduce a group $\MT(G)$ of \textit{$\theta$-signs} of $G$ that adapts Benoist's group of signs to $P_\theta$.
If $\rho$ is $P_\theta$-Anosov and $G$ is \eg~algebraic, then every $\rho(\gamma)$ has a uniquely defined $\theta$-sign $\sign_\theta(\rho(\gamma)) \in \MT(G)$.
In the case of Borel Anosov $\rho$ into $\SL(n,\Rf)$, the group $\MG_\Delta(\SL(n,\Rf))$ is isomorphic to the group of diagonal matrices with values $\pm 1$ and determinant $1$, and $\sign_\Delta(\rho(\gamma))$ is the list of signs of eigenvalues of $\rho(\gamma)$, ordered by decreasing modulus.

Though the map $\gamma \mapsto \sign_\theta(\rho(\gamma))$ is \textit{not} a homomorphism in general, the sign invariant $\sgn_\theta(\rho)$ is defined with an analogous construction to that of $\chi(\rho)$, using the map $\gamma \mapsto \sign_\theta(\gamma)$ and the central extension $J_\theta \to \MT(\widetilde{G}) \to \MT(G)$.
See \S\,\ref{ss:sign-class} for details.

Let $\iota$ be an opposition involution of $G$; this is an automorphism of $G$ of order at most $2$ that arises from an automorphism of the Dynkin diagram of $\Delta$.
For example, for $\PSL(n,\Rf)$, $\iota$ reverses indices: $\iota(i) = n-i$.
For $\theta$ with $\iota(\theta) = \theta$, the map $\iota$ acts on $\pi_1(G/P_{\theta})$ and on $\MT(G)$.
Let $\pi_1(G/P_{\theta})^{\iota}$ and $\MT(G)^{\iota}$ be the subgroups of $\iota$-invariant elements of $\pi_1(G/P)$ and $\MT(G)$, respectively.

For a simple root $\alpha \in \Delta$, the fundamental group $\pi_1(G/P_{\alpha})$ is nontrivial if and only if $\alpha$ has multiplicity $1$, and is isomorphic to $\Zf/2\Zf$ or $\Zf$ (see \cite{wiggerman1998fundamental}).
We obtain the following constraints.

\begin{introThm}\label{thm:homotopy-central}
Let $G$ be a connected semisimple real Lie group with trivial center.

Let $\theta\subset\Delta$ be an $\iota$-invariant subset of the simple restricted roots of~$G$, and $\xi : \partial\Gamma_g\to G/P_{\theta}$ the limit map of a $P_\theta$-Anosov representation of $\Gamma_g$ into~$G$.
Then the homotopy type $[\xi]$ lies in the center of the $\iota$-invariant subgroup $\pi_1(G/P_{\theta})^{\iota}$, and for every $\gamma \in \Gamma_g$, the $\theta$-sign $\sign_\theta(\rho(\gamma))$ lies in the $\iota$-invariant subgroup $\MT(G)^{\iota}$.

	Furthermore, if $\alpha \in \Delta$ has multiplicity $1$ and satisfies $\iota(\alpha) = \alpha$, then there exists $n(\alpha) \in \pi_1(G/P_{\alpha})/2\pi_1(G/P_\alpha) \cong \Zf/2\Zf$ such that the homotopy type $[\xi_\alpha]$ of the limit curve of any $P_{\alpha}$-Anosov representation projects to $n(\alpha)$ in $\pi_1(G/P_{\alpha})/2\pi_1(G/P_\alpha)$.
\end{introThm}

The values of $n(\alpha)$ can be determined from Theorem~\ref{thm:homotopy-central} for every root of multiplicity $1$ using the representation theory of Lie groups and results of Benoist \cite{benoist2000automorphismes} on groups preserving a symplectic or orthogonal form. We carry this out in \S\,\ref{s:orb-tameness-group-by-group} (see Table~\ref{table:bourbaki}).
One point at the heart of this article is a striking and somewhat mysterious phenomenon in which the values of $n(\alpha)$ align perfectly so that the correct generalization of Cor.~\ref{cor:centrality} holds for all $G$ (see Rmk.~\ref{remark:remarkable}).

In the special case $(G,\theta) = (\SL(3,\Rf),\Delta)$, the fact that the $\theta$-sign $\sign_\theta(\rho(\gamma))$ lies in $\MT(G)^{\iota}$ was also obtained by Faraco-Rungi \cite{faracoRungi2026branched} and Brum-Carvajales-Potrie \cite{brumCarvajalesPotrie2026}.
We mention that for $P_k$-Anosov representations into $\SL(2k+1,\Rf)$ and $\gamma \in \Gamma_g$, the $(k+1)$-th largest generalized eigenvalue $\lambda^k(\rho(\gamma))$ of $\rho(\gamma)$ is always real, and Theorem \ref{thm:homotopy-central} implies that in fact $\lambda^k(\rho(\gamma)) > 0$ for all $\gamma \in \Gamma_g$.

In prior work, the constraints placed by preservation of a symplectic or orthogonal form on the shape of a limit set were recognized and studied by Benoist \cite{benoist2000automorphismes}.
This idea was then brought to the study of Anosov representations by Tsouvalas \cite{tsouvalas2020BorelEven}, and has since been used by Pozzetti-Tsouvalas \cite{pozzettiTsouvalas2024projective} and Evans-Riestenberg \cite{evansRiestenberg2025transverse}.
Theorem~\ref{thm:homotopy-central} gives two improvements here.
First, we systematize the methods of \cite{evansRiestenberg2025transverse,pozzettiTsouvalas2024projective,tsouvalas2020BorelEven} in a way that allows us to treat all simple Lie groups, including non-split ones.
Second, Theorem~\ref{thm:homotopy-central} deduces constraints on the homotopy type of $[\xi]$.
This is enabled by a new characterization of convex cocompactness in $\RP^{n-1}$ (in the sense of \cite{dancigerGueritaudKassel2024ConvexCocompact}) for projective Anosov representations into $\PSL(n,\Rf)$, which comes from work in progress of the second-named author and J.~Danciger \cite{dancigerNolte2027monotone} and that we present with permission:

\begin{prop}\label{prop:monotone-characterization}
	Let $\Gamma$ be a one-ended Gromov hyperbolic group, and let $\rho : \Gamma \to \PSL(n,\Rf)$ be a $P_1$-Anosov representation with limit map $\xi : \partial \Gamma \to \RP^{n-1}$.
	Then $\xi_*(\pi_1(\partial \Gamma)) = \{e\}$ if and only if $\rho$ is convex cocompact in $\RP^{n-1}$.
\end{prop}

We note that the case $n = 3$ is due to Barbot \cite{barbot2010three}.

\subsection{Restrictions on Anosov groups}

In the study of Anosov representations, one of the basic existence questions is, given a pair $(G,\theta)$, whether every Gromov hyperbolic group $\Gamma$ admitting a $P_\theta$-Anosov representation into~$G$ contains a surface group or free group of finite index.
This question was first asked by A.~Sambarino for the case of $(G,\theta) = (\SL(n,\Rf),\Delta)$, and its generalization to arbitrary parabolic subgroups $P_\theta$ in simple Lie groups $G$ is usually referred to as Sambarino's question.
Contributions towards this question in various cases have been made by Canary-Tsouvalas \cite{canaryTsouvalas2020topological}, Tsouvalas \cite{tsouvalas2020BorelEven}, Pozzetti-Tsouvalas \cite{pozzettiTsouvalas2024projective}, Dey \cite{dey2025Borel}, Dey-Riestenberg-Greenberg \cite{deyGreeenbergRiestenberg2024restrictions}, Evans-Riestenberg \cite{evansRiestenberg2025transverse}, and Kineider-Troubat \cite{kineiderTroubat2026connected}.

A side-effect of the proof of Theorem~\ref{thm:homotopy-central} is to produce the input necessary for Tsouvalas's argument in \cite{tsouvalas2020BorelEven}.
The following result gives the cases where this yields new answers to Sambarino's question.

\begin{introThm}\label{thm:sambarino}
	For the following simple real Lie groups $G$ and simple restricted roots $\alpha \in \Delta$, if $\Gamma$ is any infinite Gromov hyperbolic group admitting a $P_{\{\alpha\}}$-Anosov representation of $\Gamma$ into $G$ or a connected cover of~$G$, then $\Gamma$ is virtually a surface group or free group:
	\begin{enumerate}
		\item $G  = \mathrm{PSU}(2n+1,2n+1)$ and $\alpha$ is the long simple restricted root $(n \geq 1)$,
		\item $G = \mathrm{PSO}^*(8n+4)$ and $\alpha$ is the long restricted simple root $(n \geq 1)$,
		\item $G = E_{7(-25)}$ and $\alpha$ is the long simple restricted root,
		\item $G$ the split real form $E_{7(7)}$ of $E_7$ and $\alpha \in \{\alpha_2, \alpha_5, \alpha_7\}$ in the Bourbaki labeling \cite{bourbaki1968groupesAlgebresIVtoVI}.
	\end{enumerate}
\end{introThm}
	
	Our proof of Theorem~\ref{thm:sambarino} uses that certain representations of the above groups preserve symplectic forms, and the result includes all odd-rank non-split simple Hermitian Lie groups of tube type.
	
This argument of Tsouvalas was previously known to work in $\PSL(4n+2, \Rf)$ \cite{tsouvalas2020BorelEven}, $\PSp(2n,\Rf)$ \cite{pozzettiTsouvalas2024projective}, and for $\{\alpha_7\}$ in $E_{7(7)}$ \cite{evansRiestenberg2025transverse}.
In $\mathrm{SO}(n,n+1)^0$ and $\mathrm{PSO}(n,n)^0$, our argument also recovers the constraints of Kineider-Troubat \cite{kineiderTroubat2026connected} with a simpler proof.
In particular, our analysis shows that the results of Dey \cite{dey2025Borel} for $\PSL(n,\Rf)$ with $n \equiv 3,4,5 \pmod 8$ are the only known cases of positive answers to Sambarino's question that cannot be obtained with Tsouvalas's method.

We remark that in the case of $E_{7(7)}$, our proof contradicts the statement of Theorem~0.2 in \cite{evansRiestenberg2025transverse} for the roots $\alpha_2$ and $\alpha_5$.
The authors have discussed this with the authors of \cite{evansRiestenberg2025transverse}; the discrepancy is caused by an isolated error in \cite{evansRiestenberg2025transverse} in the case of $E_{7(7)}$ that will be corrected.

\subsection{Generalizations}

We see the most interesting settings for generalization of Theorem~\ref{thm:main} to be for Anosov representations of Gromov hyperbolic groups with $\partial \Gamma \cong \Sf^1$ that are not $\pi_1(S_g)$: for instance, non-orientable surface groups and orbifold surface groups.
This is because we see the substance of Theorem~\ref{thm:main} as in the interactions between $[\xi]$ and the $\theta$-signs of $\rho$, which trivialize when $\partial \Gamma$ strictly contains $\Sf^1$ due to an observation of Dey (see \cite{evansRiestenberg2025transverse}).

We describe this trivialization for one-ended torsion-free $\Gamma$ as it occurs.
The relevant result is as follows.
The definition of $\sgn_\theta(\rho)$ has an appropriate analogue in this setting, and in this generality, $j_\theta(\chi(\rho))$ and $\sgn_\theta(\rho)$ are both elements of $\mathrm{H}^2(\Gamma;J_\theta)$.
We have:

\begin{prop}\label{prop:boring-generalization}
	Let $\Gamma$ be a one-ended torsion-free Gromov hyperbolic group with $\partial \Gamma \not\simeq \Sf^1$.
	Let $G$ be a connected semisimple real Lie group, $\theta\subset\Delta$ a nonempty subset of the simple restricted roots, and $\rho : \Gamma \to G$ a $P_\theta$-Anosov representation.
	Then
	\begin{align}
		j_\theta(\chi(\rho)) = \sgn_\theta(\rho).
	\end{align}
\end{prop}

\subsection{Organization of the paper}

In \S\,\ref{s:reminders} we give some reminders on Lie theory, flag manifolds, and Anosov representations.
In \S\,\ref{s:sign-class} we establish a framework for treating eigenvalue-sign data of Anosov representations in general Lie groups and introduce the sign invariant (Def.~\ref{def:sign-class}).
We then study the lifting of Anosov representations in \S\,\ref{s:split-lifting}, and prove Theorem \ref{thm:main} for Anosov representations of $\Gamma_g$ satisfying a condition that we call \textit{orbital tameness} (Def.~\ref{def:orbitally-tame}).

The following sections develop constraints on homotopy types $[\xi]$ of limit curves and $\theta$-signs of Anosov representations, and prove that every Anosov representation of $\Gamma_g$ is orbitally tame (Theorem \ref{thm:orbital-tameness}).
In \S\,\ref{ss:fundamental-weight-reps} we give reminders on representations of real semisimple Lie groups.
Then in \S\,\ref{s:general-constraints-curves-signs} we prove Prop.~\ref{prop:monotone-characterization} and the claims on $\theta$-signs and the existence of $n(\alpha)$ in Theorem \ref{thm:homotopy-central}.
In \S\,\ref{s:orb-tameness-group-by-group} we combine these constraints with the classification of real semisimple Lie groups by Satake diagrams to prove Cor.~\ref{cor:centrality}, Theorem \ref{thm:homotopy-central}, and the Orbital Tameness Theorem \ref{thm:orbital-tameness}.
We conclude in \S\,\ref{s:components} by deducing or proving the remaining results claimed in the introduction.

\subsection*{AI contributions} None.

\subsection*{Acknowledgements}

We thank Parker Evans, Suzanne Schlich, Ilia Smilga, Rom\'eo Troubat, and Konstantinos Tsouvalas for discussions, and Rom\'eo Troubat for pointing us to the construction of \cite{kineiderTroubat2026connected}.
We are grateful to Marc Burger for enlightening comments on our results in the case of Hermitian Lie groups, and for providing the alternative proof of \eqref{eqn:components-hermitian} in \S\,\ref{ss:other-proof-Hermitian}.
F.K. is grateful to Jean-Philippe Burelle, with whom she started thinking about connected components of Anosov representations into $\SL(3,\Rf)$ in Fall 2017.

We thank Joaqu\'in Brum, Le\'on Carvajales, and Rafael Potrie for kindly sharing with us a preliminary version of their paper \cite{brumCarvajalesPotrie2026} while we were finalizing the present paper.

\section{Reminders: Lie theory and fundamental groups of flag manifolds} \label{s:reminders}

We begin by giving some first reminders on Lie theory, Anosov representations, lifting obstructions, and fundamental groups of Lie groups.
For the whole of this section, we fix a connected real Lie group~$G$ with Lie algebra $\g$.
We allow $G$ to be nonlinear.
We assume $G$ to be semisimple, in the sense that $\g$ is semisimple (\ie~is a direct sum of simple Lie algebras).

Throughout the paper, we will write the identity component of a Lie group $H$ as~$H^0$.

\subsection{Restricted roots} \label{ss:remind-roots}

Let $\kappa$ be the Killing form of~$\g$.
In the whole paper, we fix a Cartan involution $\vartheta$ of~$\g$, \ie~an involution for which the symmetric bilinear form $-\kappa(\cdot,\vartheta\cdot)$ is positive definite on~$\g$ (see \cite[Ch.\,III, \S\,7]{helgason1978differential}).
Let $\mathfrak{k} = \g^{\vartheta}$ be the set of fixed points of $\vartheta$ in~$\g$, and let $K = \exp(\mathfrak{k})$; then $K$ is closed in~$G$, contains the center $Z(G)$ of~$G$, and $\Ad_G(K)$ is compact (see \cite[Ch.\,VI, Th.\,1.1]{helgason1978differential}).
(Here, $\Ad_G : G\to\GL(\g)$ is the adjoint representation, whose kernel is $Z(G)$.)

We fix a maximal abelian subspace $\aaa$ of the set of fixed points of $-\vartheta$ in~$\g$ (such an $\aaa$ is called a \emph{Cartan subspace} of~$\g$).
Write $M = Z_K(\mathfrak{a})$ and let $\mathfrak{m}$ be the Lie algebra of $M$.
The set of \emph{restricted roots of $\aaa$ in~$\g$} is by definition the set of linear forms $\alpha\in\aaa^* - \{0\}$ for which
$$\g_{\alpha} := \{ Y\in\g ~|~ [X,Y] = \alpha(X)\,Y\quad\forall X\in\aaa\}$$
is nonzero; we denote it by~$\Sigma$.

We choose once and for all a system $\Delta$ of \emph{simple restricted roots}: this means that $\Delta$ is a subset of~$\Sigma$ with the property that any element of~$\Sigma$ can be written as a linear combination of elements of~$\Delta$ with integer coefficients that are all of the same sign (nonnegative or nonpositive).
We denote by $\Sigma^+$ the set of elements of~$\Sigma$ for which these coefficients are all nonnegative.
The choice of~$\Delta$ determines the \emph{positive closed Weyl chamber} $\aaa^+$ of~$\aaa$:
$$\aaa^+ := \{ X\in\aaa ~|~ \alpha(X)\geq 0\quad\forall\alpha\in\Delta\} .$$

The restriction of the Killing form of~$\g$ to~$\aaa$ is positive definite, \ie~is an inner product, which we denote for simplicity by $\langle\cdot,\cdot\rangle$.
For any $\alpha,\beta\in\Delta$, we have
\begin{equation} \label{eqn:c-alpha-beta}
c(\alpha,\beta) := 2 \frac{\langle\alpha,\beta\rangle}{\langle\alpha,\alpha\rangle} \in \{ -3,-2,-1,0\}.
\end{equation}
The Dynkin diagram of~$G$ is a diagram with vertex set~$\Delta$ and, for any $\alpha\neq\beta$ in~$\Delta$,
\begin{enumerate}
  \item a simple edge between $\alpha$ and~$\beta$ if $c(\alpha,\beta)=-1$ and $\langle\alpha,\alpha\rangle = \langle\beta,\beta\rangle$;
  \item a double edge between $\alpha$ and~$\beta$, oriented from $\alpha$ to~$\beta$, if $c(\alpha,\beta)=-1$ and $\langle\alpha,\alpha\rangle > \langle\beta,\beta\rangle$;
  \item a triple edge between $\alpha$ and~$\beta$ if $c(\alpha,\beta)=-3$.
\end{enumerate}
For a pair $(\alpha,\beta)\in\Delta^2$, we then have $c(\alpha,\beta)=-2$ if and only if there is a double edge between $\alpha$ and~$\beta$ which is oriented from $\beta$ to~$\alpha$.

Let $W := N_G(\aaa)/Z_G(\aaa)$ be the restricted Weyl group, and $w_0\in W$ its longest element.
The involution $\iota : \aaa\to\aaa$ given by $\iota(X) = -w_0\cdot X$ is called the \emph{opposition involution}.
If $\g$ is simple, then $\iota$ is always trivial except if the restricted root system $\Sigma$ is of type $A_n$, $D_{2n-1}$, or $E_6$ (where $n\geq 2$).
We still denote by~$\iota$ the corresponding involution of~$\aaa^*$, which is equivalent to an involution of the Dynkin diagram of~$G$.

\begin{ex} \label{ex:PSLn-roots}
Let $G = \PSL(n,\Rf)$ with $n\geq 2$.
Taking the Cartan involution $\vartheta$ of~$\g$ to be minus the transpose, we have $K = \PSO(n)$.
We can choose $\aaa$ to be the set of diagonal matrices in $\g$:
$$\aaa = \{ \mathrm{diag}(t_1,\dots,t_n) ~|~ t_i\in\Rf,\ t_1+\dots+t_n=0\} .$$
Then $\Sigma = \{ \varepsilon_i-\varepsilon_j \,|\, 1\leq i\neq j\leq n\}$, where $\varepsilon_i : \mathrm{diag}(t_1,\dots,t_n)\mapsto t_i$.
Setting $\alpha_i := \varepsilon_i - \varepsilon_{i+1}$, we can choose $\Delta = \{ \alpha_1,\dots,\alpha_{n-1}\} $.
Then $\Sigma^+ = \{ \varepsilon_i-\varepsilon_j \,|\, 1\leq i<j\leq n\}$ and
$$\aaa^+ = \{ \mathrm{diag}(t_1,\dots,t_n) \in \aaa ~|~ t_1\geq\dots\geq t_n\} .$$
For any $\alpha\neq\beta$ in~$\Delta$, we have $\langle\alpha,\alpha\rangle = \langle\beta,\beta\rangle$ and $c(\alpha,\beta)=1$.
The Weyl group $W$ identifies with the permutation group $\mathfrak{S}_n$, acting on~$\aaa$ by permuting the coordinates.
The opposition involution $\iota$ is given by $\mathrm{diag}(t_1,\dots,t_n) \mapsto \mathrm{diag}(-t_n,\dots,-t_1)$.
\end{ex}

\subsection{Parabolic subgroups} \label{ss:parabolics}

Let $\g^{\Cf}$ be the complexification of~$\g$.
Recall that a \emph{parabolic subalgebra} of~$\g$ is a Lie subalgebra whose complexification in~$\g^{\Cf}$ contains a maximal solvable subalgebra of~$\g^{\Cf}$; a \emph{parabolic subgroup} of~$G$ is the normalizer in~$G$ of a parabolic subalgebra of~$\g$.

For $\theta\subset\Delta$, let $\Sigma_{\theta}^+ := \Sigma^+ - \mathrm{span}(\Delta - \theta)$ be the set of positive restricted roots that do \emph{not} belong to the span of $\Delta - \theta$.
Then the following are parabolic subalgebras of~$\g$ (called \emph{standard}):
\begin{equation} \label{eqn:p-theta}
\mathfrak{p}_{\theta} := \g_0 \oplus \bigoplus_{\alpha\in\Sigma^+} \g_{\alpha} \oplus \bigoplus_{\alpha\in\Sigma^+ - \Sigma_\theta^+} \g_{-\alpha} \quad\quad\mathrm{and}\quad\quad \mathfrak{p}_{\theta}^- := \g_0 \oplus \bigoplus_{\alpha\in\Sigma^+} \g_{-\alpha} \oplus \bigoplus_{\alpha\in\Sigma^+ - \Sigma_\theta^+} \g_{\alpha}.
\end{equation}
We denote their respective normalizers in~$G$ by $P_{\theta}$ and $P_{\theta}^-$.
Note that $P_{\emptyset} = P_{\emptyset}^- = G$ and $P_\Delta,P_\Delta^-$ are minimal parabolic subgroups of~$G$.
Any parabolic subgroup of~$G$ is conjugate to $P_{\theta}$ for a unique $\theta\subset\Delta$, and $P_{\theta}^-$ is conjugate to $P_{\iota(\theta)}$.

The quotients $\FT(G) := G/P_\theta$ for $\theta\subset\Delta$ are called the \textit{flag manifolds} of~$G$.
They are the same for $G$ and for any covering of~$G$, by the following important remark.

\begin{rmk} \label{rem:G/P-cover-G}
For any $\theta\subset\Delta$, the kernel $Z(G)$ of the adjoint representation $\Ad_G : G\to\GL(\g)$ is contained in~$P_{\theta}$, hence $\Ad_G(G)/\Ad_G(P_{\theta})$ is isomorphic to $G/P_{\theta}$ as a $G$-homogeneous space.
\end{rmk}

For any $\theta\subset\Delta$, there is a unique open $G$-orbit in $G/P_{\theta} \times G/P_{\theta}^-$, namely the orbit of $(eP_{\theta},eP_{\theta}^-)$; we say that a pair $(x,y) \in G/P_{\theta} \times G/P_{\theta}^-$ is \emph{transverse} if it lies in this orbit.
The stabilizer in~$G$ of $(eP_{\theta},eP_{\theta}^-)$ is $L_{\theta} := P_\theta \cap P_\theta^-$, which is a reductive subgroup of~$G$.
If $\theta = \iota(\theta)$, then $G/P_\theta$ and $G/P_\theta^-$ are identified, and transversality is defined for pairs of points in $G/P_\theta$.

There is also a unique closed $G$-orbit in $G/P_\theta \times G/P_\theta^-$, namely the orbit of $(eP_{\theta},w_0P_{\theta}^-)$; we say that a pair $(x,y) \in G/P_{\theta} \times G/P_{\theta}^-$ is \emph{compatible} if it lies in this orbit.
The stabilizer in~$G$ of $(eP_{\theta},w_0P_{\theta}^-)$ is the parabolic subgroup $P_{\theta\cup\iota(\theta)}$.

\begin{ex}
	Let $n \geq 0$ and $1 \leq k \leq n/2$.
	Then $\PSL(n,\Rf)/P_{ \{k\}}$ is the Grassmannian $\mathrm{Gr}_k(\Rf^n)$ of $k$-planes in $\Rf^n$ and $\PSL(n,\Rf)/P_{\{k\}}^-$ is the opposite Grassmannian $\Gr_{n-k}(\Rf)^n$ of $(n-k)$-planes in $\Rf^n$.
	Two subspaces $x \in \Gr_k(\Rf^n)$ and $y \in \Gr_{n-k}$ are transverse if $x \cap y = \{0\}$, and compatible if $x \subset y$.
\end{ex}

We say that an element $g \in G$ is \textit{$\theta$-proximal} if it has a unique attracting fixed point $x^+$ in $G/P_\theta$; in this case, $g$ automatically has a unique repelling fixed point $x^-$ in $G/P_{\theta}^-$, with $(x^+, x^-)$ transverse, and $g$ is conjugate in~$G$ to an element of~$L_{\theta}$ with attracting fixed point $eP_{\theta}$ in $G/P_{\theta}$ and repelling fixed point $eP_{\theta}^-$ in $G/P_{\theta}^-$ (see \eg~\cite[\S\,2.4]{gueritadGuichardKasselWienhard2017Anosov}).
We note that $\theta$-proximality implies $\theta'$-proximality for all $\theta' \subset \theta$.

\subsection{Anosov representations} \label{ss:Anosov-reps}

Fix a nonempty subset $\theta \subset \Delta$ of the simple restricted roots of~$G$.
Let $\Gamma$ be an infinite Gromov hyperbolic group, with Gromov boundary $\partial\Gamma$.
Following \cite{guichardWienhard2012anosov,labourie2006anosov}, a representation $\rho : \Gamma\to G$ is called \emph{$P_\theta$-Anosov} if there exist continuous, $\rho$-equivariant maps $\xi : \partial \Gamma \to G/P_{\theta}$ and $\xi^- : \partial \Gamma \to G/P_{\theta}^-$ which
\begin{enumerate}
  \item are \textit{compatible} in the sense that for any $x \in \partial \Gamma$, the pair $(\xi(x),\xi^-(x))$ is compatible,
  \item are \emph{transverse} in the sense that for any $x\neq y$ in $\partial\Gamma$, the pair $(\xi(x),\xi^-(y))$ is transverse;
  \item is \emph{dynamics-preserving} in the sense that for any infinite-order element $\gamma\in\Gamma$, the element $\rho(\gamma)\in G$ is $\theta$-proximal, and $\xi$ (\resp~$\xi^-$) sends the attracting fixed point of $\gamma$ in $\partial\Gamma$ to to the attracting fixed point of $\rho(\gamma)$ in $G/P_{\theta}$ (\resp~$G/P_\theta^-$);
  \item has an associated flow with a uniform contraction and expansion property described in \cite{guichardWienhard2012anosov,labourie2006anosov}.
\end{enumerate}
We do not state this last condition precisely, as it will not play a role in this paper.
The maps $\xi$ and $\xi^-$ are called \textit{boundary maps}, \textit{limit maps}, or \textit{limit curves} (if $\partial\Gamma \simeq \Sf^1$) of~$\rho$.
Note that if $\rho$ is $P_\theta$-Anosov, then so is any conjugate of $\rho$ under~$G$.
It is easy to see that if $\rho$ is $P_{\theta}$-Anosov, then it is also $P_{\iota(\theta)}$-Anosov, and in fact $P_{\theta\cup\iota(\theta)}$-Anosov \cite{guichardWienhard2012anosov} (note that $G/P_\theta^- \simeq G/P_{\iota(\theta)}$).
In the case when $\theta = \iota(\theta)$, we have $G/P_{\theta} \simeq G/P_\theta^-$ and $\xi = \xi^-$.
In particular, if $\rho$ is $P_\theta$-Anosov, then by projecting the induced limit map in $G/P_{\theta \cup \iota(\theta)}$, one can obtain continuous, $\rho$-equivariant maps $\partial \Gamma \to G/P_{\theta'}$ for any $\theta' \subset \theta \cup \iota(\theta)$. When $\theta = \{\alpha\}$ is a single root, we write the corresponding projection as $\xi^{\alpha}$.

Originally the above definition was given for linear~$G$, but it also works for nonlinear~$G$ thanks to Remark~\ref{rem:G/P-cover-G}: a representation $\rho : \Gamma\to G$ is $P_\theta$-Anosov if and only if $\Ad_G \circ \rho : \Gamma\to\Ad_G(G)$ is $P_\theta$-Anosov, with the same boundary map from $\partial\Gamma$ to $G/P_\theta \simeq \Ad_G(G)/\Ad_G(P_\theta)$.

Anosov representations admit many characterizations.
As mentioned in the introduction, one of them involves the Cartan projection $\mu : G\to\aaa^+$ associated to the Cartan decomposition $G = K \exp(\aaa^+) K$: for linear~$G$, it is a result of \cite{kapovichLeebPorti2018dynamics}, also proved in \cite{bochiPotrieSambarino2019Anosov}, that $\rho : \Gamma \to G$ is $P_\theta$-Anosov if and only if there exist $c,c'>0$ such that $\langle \alpha, \mu(\rho(\gamma)) \rangle \geq c |\gamma|_\Gamma - c'$ for all $\alpha \in \theta$ and $\gamma \in \Gamma$, where $|\cdot|_\Gamma : \Gamma\to\mathbb{N}$ is the word length function with respect to some fixed choice of finite generating subset of~$\Gamma$.
Again, this also works for nonlinear~$G$.

\subsection{Fundamental groups of flag manifolds}\label{sss:fund-group-flags-v2}

Let $\Delta^1 \subset \Delta$ be the collection of simple restricted roots of multiplicity~$1$, \ie~such that $\dim \mathfrak{g}_\alpha = 1$.
For $\alpha \in \Delta^1$, we define the class $t_\alpha \in \pi_1(\F_\Delta(G))$ in terms of the following path, based at the identity coset $x_0$ in $G/P$: let $E_\alpha \in \g_{\alpha}-\{0\}$ and $\gamma_\alpha(s) = \exp(s (E_\alpha + \vartheta(E_\alpha))) \in G$ for $s\in\Rf$; we can normalize $E_\alpha$ such that $\gamma_\alpha(s)\cdot x_0 \neq x_0$ for $s \in (0,1)$ and $\gamma_\alpha(1)\cdot x_0=x_0$; we then set $t_\alpha(s) = \gamma_\alpha(s)\cdot x_0$ for $s \in (0,1)$ (see \cite{wiggerman1998fundamental}).
By a little abuse of notation, we still denote by $t_{\alpha}$ the image of $t_{\alpha}$ under the natural projection $G/P_{\Delta} \to G/P_{\theta}$ for $\theta \subset \Delta$.
We note that $t_{\alpha}$ defines a trivial element of $\pi_1(G/P_{\theta})$ when $\alpha\notin\theta$.

For $\alpha, \beta \in \Delta$, we set $\varepsilon(\alpha,\beta) := (-1)^{c(\alpha,\beta)}$ (see \eqref{eqn:c-alpha-beta}).
Then the following holds.

\begin{fact}[Wiggerman \cite{wiggerman1998fundamental}] \label{fact:wiggerman}
For $\theta \subset \Delta$, the fundamental group $\pi_1(G/P_{\theta})$ is generated by $t_\alpha$ ($\alpha \in \Delta^1$) with relations $t_{\beta} t_{\alpha} = t_{\alpha}t_{\beta}^{\varepsilon(\alpha,\beta)}$ for all $\alpha, \beta \in \Delta^1$ and $t_\alpha = e$ for $\alpha \in \Delta^1 - \theta$.
\end{fact}

When the roots of $\Delta$ are labelled by indices, we write $t_{\alpha_i}$ as $t_i$.

From Fact~\ref{fact:wiggerman}, we deduce in particular the following (see \S\,\ref{ss:remind-roots} for an interpretation of $c(\alpha,\beta)$ in terms of edges in the Dynkin diagram of~$G$).

\begin{ex} \label{ex:pi1-G/Palpha}
Let $\theta = \{\alpha\}$ for some $\alpha\in\Delta^1$.
Then $\pi_1(G/P_\theta)$ is isomorphic to $\Zf/2\Zf$ if there exists $\beta\in\Delta^1$ with $c(\beta,\alpha)$ odd, and to $\Zf$ otherwise.
\end{ex}

For $\alpha \in \theta$, Fact~\ref{fact:wiggerman} gives surjections $\pi_\alpha : \pi_1(G/P_\theta) \to \pi_1(G/P_\alpha)$ by adjoining relations.
It is straightforward to see that the map $\pi_\theta : \pi_1(G/P_\theta) \to \prod_{\alpha \in \theta} \pi_1(G/P_\alpha)$ is surjective, with the kernel of $\pi_\theta$ generated by elements of the form $t_\alpha^2$ with $\alpha \in \theta$.

\begin{ex} \label{ex:SLn-pi1-G/B}
Let $G=\PSL(n,\Rf)$ with $n\geq 2$ and $\theta = \Delta$.
Then $\pi_1(G/P_{\theta})$ is the group $Q(n-1)$ defined by generators $t_1,\dots,t_{n-1}$ and relations
$$\left\{ \begin{array}{ll}
t_i t_j = t_j t_i & \text{if } |i-j|>1,\\
t_i t_j = t_j t_i^{-1} & \text{if } |i-j|=1.
\end{array}\right.$$
We have $Q(1) \cong \Zf$ and $Q(2)$ is the quaternion group (a nonabelian group with $8$ elements).
In general, it is an easy exercise to check that if $n\geq 2$, then $c := t_1^2 = \dots = t_{n-1}^2$ is a central, order-$2$ element of $Q(n)$.
The element~$c$ generates the commutator subgroup of $Q(n-1)$, and the abelianization of $Q(n-1)$ is isomorphic to $(\Zf/2\Zf)^{n-1}$.
\end{ex}

\begin{ex}\label{ex:SO-split-pi1-G/B}
Let $G=\PSO(n+1,n)^0$ with $n\geq 1$ and $\theta=\Delta$.
Then $\pi_1(G/P_\theta) \cong Q(n-1) \times \Zf/2\Zf$ (see Example~\ref{ex:SLn-pi1-G/B}).
\end{ex}

\begin{ex}
Let $G=\PSp(2n,\Rf)$ with $n\geq 1$.
For $\theta=\Delta$ we have $\pi_1(G/P_\theta) \cong (\Zf/2\Zf)^{n-1} \times \Zf$, while for $\theta = \{\alpha_n\}$ (the long simple restricted root) we have $\pi_1(G/P_\theta) \cong \Zf$ (see Example~\ref{ex:pi1-G/Palpha}).
\end{ex}

The commutator subgroup
\begin{equation} \label{eqn:C-theta}
C_\theta(G) := [\pi_1(G/P_\theta),\pi_1(G/P_\theta)]
\end{equation}
will play a distinguished role below.
By Fact~\ref{fact:wiggerman}, it satisfies the following properties (see \S\ref{ss:centers-commutators} for a more detailed discussion of this and of related facts).

\begin{lem} \label{lem:commutator-subgroup}
	Let $G$ be a connected simple real Lie group.
	Then $C_\theta(G)$ has order at most $2$ and is contained in $Z(\pi_1(G/P_\theta))$.
	When $C_\theta(G) \neq \{e\}$, we write its nontrivial element as $c$.
	
	If $\pi_1(G/P_\theta)$ contains $\Zf$, then $C_\theta(G) = \{e\}$ (\ie~$\pi_1(G/P_\theta)$ is abelian).
	If $\pi_1(G/P_\theta)$ does not contain $\Zf$, then $\beta^2 \in C_\theta(G)$ for all $\beta \in \pi_1(G/P_\theta)$.
\end{lem}

\begin{proof}
	By the classification of real Lie algebras by Satake diagrams e.g.~\cite[Table VI]{helgason1978differential}, the set of roots $\Delta^1$ of multiplicity $1$ is connected in the Dynkin diagram of $\Delta$.
	For $\alpha$ and $\beta$ not connected in $\Delta^1$ by an edge, $c(\alpha, \beta) = 0$ and $[t_\alpha, t_\beta] = e$.
	On the other hand, from Fact \ref{fact:wiggerman}, one verifies that $[t_\alpha, t_\beta] = t_\alpha^2 = t_\beta^2 = t_\alpha^{-2} = t_\beta^{-2}$ whenever $\alpha, \beta \in \Delta^1$ are joined by an odd number of edges (i.e.~1 or 3), regardless of whether or not $\alpha, \beta \in \theta$.
	So $C_\theta(G)$ has at most one element $t_\alpha^2$ for each connected component of the diagram formed from $\Delta^1$ by removing all double edges.
		
	When $\alpha$ and $\beta$ are joined by a double edge with $\beta$ the long root, one instead obtains $t_\alpha t_\beta = t_\beta t_\alpha$ and $t_\alpha^2 = e$.
	So, in fact, $C_\theta(G)$ has no nontrivial elements of the form $t_\alpha^2$ for $\alpha$ for the connected family of roots in $\Delta^1$ on the short side of any double edge.
	
	It now follows from the classification of Dynkin diagrams that $C_\theta(G)$ has order at most $2$.
	Note that when $C_\theta(G) = \{e,c\}$, then $c \in Z(\pi_1(G/P_\theta))$.
	Indeed, $c$ commutes with each $t_\alpha$ for $\alpha \in \Delta$, because either $c = t_\alpha^2$ or there is a $\beta \neq \alpha$ with $c = t_\beta^2$ and $t_\beta t_\alpha = t_\alpha t_\beta$.
		
	Furthermore, it follows that $C_\theta(G)$ is trivial whenever there is exactly one root in $\Delta^1$ on the long side of a double edge or $\Delta^1$ is a singleton.
	This implies that $C_\theta(G) = \{e\}$ whenever $\pi_1(G/P_\theta)$ contains $\Zf$.
	The commutation identity $[t_\alpha, t_\beta] = t_\alpha^2 = t_{\alpha}^{-2}$ for $\alpha, \beta \in \Delta^1$ connected by $1$ or $3$ edges now implies the last claim.
	 $\qed$
\end{proof}

\subsection{Fundamental groups of semisimple Lie groups and visibility homomorphisms} \label{ss.remind-j-theta}

Recall that in general, the fundamental group of any connected Lie group is abelian.

In our setting where $G$ is connected and semisimple (but not necessarily linear), it follows from the Iwasawa decomposition $G=KAN$ (see \cite[Ch.\,IX, Th.\,1.3]{helgason1978differential}) that $G$ deformation retracts onto~$K$, hence $\pi_1(G)$ identifies with $\pi_1(K)$.

\begin{ex} \label{ex:PSLn-pi1-G}
Let $G=\PSL(n,\Rf)$ with $n\geq 2$.
We can take $K = \PSO(n)$ as in Example~\ref{ex:PSLn-roots}.

For odd~$n$, we have $K = \PSO(n) = \SO(n)$ and $\pi_1(G) \cong \pi_1(K) \cong \Zf/2\Zf$, generated by rotation by angle $2\pi$ in any plane of~$\Rf^n$.
We write this element as $c$.

For $n$ divisible by~$4$, we have $\pi_1(G) \cong \pi_1(K) \cong \Zf/2\Zf \times \Zf/2\Zf$, with one generator given by rotation by angle $2\pi$ in any plane of~$\Rf^n$, and another generator given by simultaneous rotation by angle $\pi$ in a direct sum of $n/2$ planes of~$\Rf^n$.

For $n$ even but not divisible by~$4$, we have $\pi_1(G) \cong \pi_1(K) \cong \Zf/4\Zf$, generated by simultaneous rotation by angle $\pi$ in a direct sum of $n/2$ planes of~$\Rf^n$.
We denote the element generated by simulataneous rotation by angle $\pi$ in $n/2$ planes as $-\mathbb{1}$, as the endpoint of this path lifts to $-\mathbb{1} \in \SL(n,\Rf)$.
\end{ex}

The groups $\pi_1(G)$ were computed for all split real simple $G$ by Cartan \cite[Ch.\,II]{cartan1927certaines}, and are listed in Onishchik-Vinberg \cite[Table\,10]{onishchikVinberg1990Lie}.

Let $\varpi : \widetilde{G} \to G$ be the universal covering of~$G$.
For a subgroup $H$ of $\pi_1(G)$, we shall write
\begin{equation} \label{eqn:pi-H}
\xymatrix{\widetilde{G} \ar[r]^{\widetilde{\varpi}_H} \ar@/_2pc/[rr]_{\varpi} & G_H \ar[r]^{\varpi_H} & G}
\end{equation}
for the coverings corresponding to $H$, so that $\pi_1(G_H) \cong H$.
(In particular, $G_{\{e\}} = \widetilde{G}$.)

Let $\theta\subset\Delta$ be a subset of the simple restricted roots of~$G$.
As in \S\,\ref{subsec:intro-main-result}, let $j_{\theta} : \pi_1(G) \to \pi_1(G/P_{\theta})$
be the group homomorphism induced by the natural projection $G \to G/P_{\theta}$, which we call the \textit{$\theta$-visibility homomorphism}.
Here is another way to describe it: identifying $\pi_1(G)$ with the center of the universal cover $\widetilde{G}$ gives a natural action of $\pi_1(G)$ on the universal cover of $G/P_\theta$, which induces the group homomorphism $j_\theta : \pi_1(G) \to \pi_1(G/P_\theta)$.
We call its image $J_\theta = \mathrm{Im}(j_{\theta}) \cong \pi_1(G)/\ker(j_{\theta})$ the \textit{$\theta$-visible quotient} of $\pi_1(G)$.

\begin{ex}
Let $G=\PSL(n,\Rf)$ with $n\geq 2$.

For $\theta = \{\alpha_1\}$, we have $G/P_\theta = G/P_1 = \RP^{n-1}$ and $\pi_1(\RP^{n-1}) \cong \Zf/2\Zf$.
Since $-\mathbb{1}$ acts nontrivially on the universal cover $\Sf^{n-1}$ of $\RP^{n-1}$, we get that $j_{\alpha_1}(-\mathbb{1})$ is the nontrivial element of $\pi_1(\RP^{n-1})$.
On the other hand, the element $c\in\pi_1(G)$ (see Example~\ref{ex:PSLn-pi1-G}) acts trivially on $\Sf^{n-1}$ and so $c \in \ker(j_{\alpha_1})$.

In general $n$, the map $j_\Delta : \pi_1(G) \to \pi_1(\F_\Delta(G))$ is injective, and takes $c$ to the central element $t_i^2$ for any $i$.
When $n$ is even, $j_\Delta$ maps $-\mathbb{1}$ to the product of the odd $t_i$, \ie~$-\mathbb{1} = t_1 t_3 \dots t_{n-1}$.
So if $\theta \subsetneqq \Delta$ then $j_\theta(c) = e$ and $j_\theta(-\mathbb{1})$ is nontrivial if and only if $\theta$ contains an odd index $i$.
\end{ex}

\subsection{Coverings of flag manifolds} \label{ss:coverings-flags}

We now introduce some terminology and notation.
Throughout the following, we fix a nonempty subset $\theta \subset \Delta$ of the simple restricted roots of~$G$.

We call $G/P_\theta^0$ the \textit{oriented $\theta$-flag manifold} of $G$.
For example, if $G = \PSL(n,\Rf)$, then $G/P_\theta^0$ is the collection of full flags $(\{0\} \subset V_1 \subset \dots \subset V_{n-1} \subset \Rf^n)$ of $\Rf^n$ with a choice of orientation on each~$V_i$, defined up to a global change of orientation on all~$V_i$ simultaneously when $n$ is even.
We have $\pi_1(G/P_\theta^0) \cong J_\theta$, which justifies the following elementary but very useful observation.

\begin{rmk}\label{rmk:perspectives-on-covers}
Coverings of $G/P^0_\theta$ are $1$-to-$1$ correspondence with subgroups of $J_\theta \cong\linebreak \pi_1(G)/\ker(j_{\theta})$, or equivalently with subgroups of $\pi_1(G)$ containing $\ker(j_\theta)$.
\end{rmk}

As in \eqref{eqn:pi-H}, let $\varpi : \widetilde{G} \to G$ be the universal covering of~$G$.
Then $\widetilde{P}_\theta := \varpi^{-1}(P_\theta)$ is a parabolic subgroup of~$\widetilde{G}$, and $\widetilde{G}/\widetilde{P}_\theta$ is $G$-equivariantly isomorphic to $G/P_\theta$ (see Remark~\ref{rem:G/P-cover-G}).
One sees directly from the long exact sequences of the fibrations $\widetilde{P}_\theta^0 \to \widetilde{G} \to \widetilde{G}/\widetilde{P}_\theta^0$ and $\widetilde{P}_\theta \to \widetilde{G} \to G/P_\theta$ that $\widetilde{G}/\widetilde{P}_\theta^0$ is the universal covering of $G/P_\theta$ and that $\pi_1(G/P_\theta) \cong \pi_0(\widetilde{P}_\theta)$.
From this perspective, we see that $\ker(j_\theta) = \varpi^{-1}(e) \cap \widetilde{P}_\theta^0$, which is in turn identified as the image of the group homomorphism $i_\theta : \pi_1(P_\theta^0) \to \pi_1(G) $ induced by the inclusion $P_\theta^0 \to G$.

More generally, for any subgroup $H$ of $\pi_1(G)$, using notation \eqref{eqn:pi-H}, the group $P_{\theta,H} = \varpi_H^{-1}(P_\theta)$ is a parabolic subgroup of $G_H$, and $G_H/P_{\theta,H}$ is $G$-equivariantly isomorphic to $G/P_\theta$ (see Remark~\ref{rem:G/P-cover-G}).
The fiber $\varpi_H^{-1}(e)$ naturally identifies with $\pi_1(G)/H$, and the lifting lemma implies that under this identification $P_{\theta,H}^0 \cap \varpi_H^{-1}(e) \cong \mathrm{Im}(i_\theta) /(\mathrm{Im}(i_\theta) \cap H)$.
We adapt the definition of $J_\theta$ to $H$ by setting $J_\theta(H) = \varpi_H^{-1}(e) / (P_{\theta,H}^0 \cap \varpi_H^{-1}(e))$.

From the long exact sequence of the fibration $P_{\theta,H} \to G_H \to G_H/P_{\theta,H} \simeq G/P$, we see that $\pi_0(P_{\theta,H}) \cong \pi_1(G/P)/j_{\theta}(H)$.
We also introduce the notation $H_\theta := \ker(j_\theta)$.

\begin{notation} \label{notation:covers-general}
	Let $\FT(G) = G/P_{\theta}$ and denote the coverings given by restricting to quotients by identity components by $\FT^\Or(G) = G/ P_{\theta}^0$, $\FT^\Or(G_H) = G_H /{P}_{\theta,H}^0$, and $\FT^\Or(\widetilde{G}) = \widetilde{G}/\widetilde{P}_\theta^0$.
	Denote the coverings between these spaces as follows (recall Remark~\ref{rem:G/P-cover-G}):
$$\xymatrix{\FT^\Or(\widetilde{G}) \ar[r]^{\widetilde{p}^H_\theta} \ar@/^3pc/[rrr]^{\widetilde{p}_\theta} & \FT^\Or(G_H) \ar[r]^{\bar{p}^H_\theta} \ar@/_2pc/[rr]_{p_\theta^H} & \FT^\Or(G)  \ar[r]^{p_\theta^\Or} & \FT(G)} \simeq \FT(G_H).$$
\end{notation}

We next describe our preferred manner of adapting the visibility homomorphism to partial coverings.
Because $\varpi_H^{-1}(e)$ is contained in $Z(G_H)$, the left and right actions of $\varpi_H^{-1}(e)$ on $\FT^\Or(G_H)$ agree and we have the following observation.

\begin{obs}\label{obs:observable-Deck}
	Restricting the left action of $G_H$ on $\FT^\Or(G_H)$ to $\varpi_H^{-1}(e)$ induces an injective homomorphism $j_\theta^H : J_\theta(H) \to \Deck(p_\theta^H)$, where $\Deck(p_\theta^H)$ is the group of covering transformations. We call this map the \textit{$H$-visibility homomorphism}.
\end{obs}

Finally, because $\FT^\Or(\widetilde{G})$ is canonically identified with $\FT^\Or(G_{H_\theta})$, it is convenient to have distinguished notation on the group side that terminates coverings at $G_{H_\theta}$.
To this end, we write $G_\theta = G_{H_\theta}$ and denote the covering maps
\begin{equation} \label{eqn:pi-theta}
\xymatrix{\widetilde{G} \ar[r]^{\widetilde{\varpi}_{H_\theta}} & G_\theta \ar[r]^{\varpi_H^\theta} \ar@/_2pc/[rr]_{\varpi_{H_\theta}} & G_H \ar[r]^{\varpi^\theta} & G}.
\end{equation}
We note that the covering $G_\theta$ of $G$ is characterized by the property that $G_\theta$ is the minimal covering $G_H$ of $G$ for which $\FT^\Or(G_H)$ is the universal cover of $\FT(G)$.

\subsection{The characteristic invariant} \label{ss.chi-rho}

If $S$ is orientable, then $\Gamma_g = \pi_1(S)$ admits the following standard presentation by generators and relations:
\begin{equation} \label{eqn:Gamma_g-presentation}
\Gamma_g = \langle a_1,\dots,a_g,b_1,\dots,b_g ~|~ \prod_{1=1}^g [a_i, b_i] = 1\rangle.
\end{equation}
For any representation $\rho : \Gamma_g \to G$, we choose respective lifts $\tilde{\rho}(a_i)$, $\tilde{\rho}(b_i)$ of $\rho(a_i)$, $\rho(b_i)$ to~$\widetilde{G}$ and set
\begin{align} \label{eq:char-class}
\chi(\rho) := \prod_{1=1}^g [\tilde{\rho}(a_i), \tilde{\rho}(b_i)] \in \varpi^{-1}(e) < Z(\widetilde{G}).
\end{align}
Note that when $G$ has trivial center, $\varpi^{-1}(e) = Z(\widetilde{G}) \cong \pi_1(G)$.
We denote the analogue of (\ref{eq:char-class}) for $H < \pi_1(G)$ as $\chi_H(\rho)$, which is valued in $\varpi_H^{-1}(e) < Z(G_H)$.
We note that $\chi_H(\rho) = \widetilde{\varpi}_H(\chi(\rho))$.
The representation $\rho$ lifts to a representation from $\Gamma_g$ to $G_H$ if and only if $\chi_H(\rho)$ is trivial.

More generally, for a group $\Gamma$ and representation $\rho: \Gamma \to G$, write the universal covering $\widetilde{G} \to G$ as $\varpi$.
Then the obstruction to lifting $\rho$ to a representation from $\Gamma$ to $\widetilde{G}$ is given by the class $\chi(\rho) \in \mathrm{H}^2(\Gamma, \varpi^{-1}(e))$ defined as the pullback by $\rho$ of the class in $\mathrm{H}^2(G, \varpi^{-1}(e))$ representing the central extension $\varpi^{-1}(e) \to \widetilde{G} \to G$.

\section{The sign invariant}\label{s:sign-class}

In this section we fix a connected semisimple real Lie group~$G$, and use the notation of \S\,\ref{s:reminders}; we also fix a nonempty subset $\theta\subset\Delta$ of the simple restricted roots.
We introduce $\theta$-signs and the sign invariant $\sgn_\theta(\rho)$, which appears in our main Theorem~\ref{thm:main}.

\subsection{The group of $\theta$-signs and $\theta$-tameness} \label{ss:signs}

We begin by explaining how Benoist's \textit{group of signs} \cite{benoist2005convexesIII} can be adapted to an arbitrary (not necessarily minimal) proper parabolic subgroup of~$G$, and how groups of signs change under coverings.

Recall the reductive subgroup $L_{\theta} = P_\theta \cap P_\theta^-$ from \S\,\ref{ss:parabolics}.
We set
\begin{equation} \label{eqn:MT-theta}
\MT(G) := \pi_0(L_{\theta}).
\end{equation}
Generalizing Benoist \cite{benoist2005convexesIII} in the case $\theta = \Delta$, we call $\MT(G)$ the \textit{group of $\theta$-signs} of~$G$.
Because $P_\theta$ deformation retracts to $L_\theta$, the group $\MT(G)$ is identified with $\pi_0(P_\theta)$.

For a subgroup $H$ of $\pi_1(G)$, the subgroups $P_{\theta,H} := \varpi^{-1}(P_{\theta})$ and $P_{\theta,H}^- := \varpi^{-1}(P_{\theta}^-)$ of $G_H$ are parabolic subgroups, with intersection $L_{\theta,H} := \varpi_H^{-1}(L_\theta)$.
We set $\MT(G_H) := \pi_0(L_{\theta,H})$.
In the special case $H = H_\theta = \ker(j_{\theta})$, we write $\MT(G_{\theta}) = \MT$; the groups $\MT$ and $\MT(\widetilde{G})$ are canonically identified.
We note that the coverings $G_H \to G_{H'}$ for $H < H' < \pi_1(G)$ induce surjective group homomorphisms $\MT(G_H) \to \MT(G_{H'})$.
We shall use the notation
\begin{equation} \label{eqn:q-theta}
\xymatrix{\MT(\widetilde{G}) \ar[r]^{\widetilde{q}^H_\theta} & \MT(G_H) \ar[r]^{q^H_\theta} & \MT(G)}.
\end{equation}

\begin{examples} \label{ex:MTG-algebraic}
If $G$ is the identity component (for the real topology) of the $\Rf$-points of a linear algebraic group, then $\MT(G) \cong (\Zf/2\Zf)^{r}$ for some integer $1 \leq r \leq \mathrm{rank}_\Rf(G)$ (see \cite[\S\,4]{benoist2005convexesIII}).

If $G$ has trivial center, then there exists $H < \pi_1(G)$ such that $G_H$ is algebraic as above, and so $\MT(G) = q^H_\theta(\MT(G_H))$ is abelian.

We have $\MT(\widetilde{G}) \cong \pi_0(\widetilde{P}_\theta) \cong \pi_1(G/P_\theta)$ (see \S\,\ref{ss:coverings-flags}).
This group is not necessarily abelian, see Ex.\,\ref{ex:SLn-pi1-G/B} or \ref{ex:SO-split-pi1-G/B} for $G = \SL(n,\Rf)$ or $\SO(n+1,n)^0$ and $\theta=\Delta$.
\end{examples}

We shall use the following terminology.

\begin{definition} \label{def:theta-tame}
The connected semisimple real Lie group $G$ is \textit{$\theta$-tame} (where $\theta\subset\Delta$ is a subset of the simple restricted roots) if $\MT(G)$ is abelian.
\end{definition}

The fact that $G$ is $\theta$-tame means that $G$ is not too high a covering of $\Ad_G(G)$.
This will be useful in \S\,\ref{s:split-lifting}.
We refer to \S\,\ref{ss:centers-commutators} for precise information on which $G$ are $\theta$-tame.

\subsection{Two actions of the group of $\theta$-signs} \label{ss:theta-signs-decks}

There are two natural group actions on the oriented flag manifold $\FT^\Or(G) =  G/P_{\theta}^0$:
\begin{enumerate}
  \item the left action of $G$ on $G/P_{\theta}^0$ by left multiplication,
  \item\label{item:action-pi0-P-on-G/P^0} the right action of $\pi_0(P_{\theta}) = P_{\theta}^0\backslash P_{\theta}$ on $G/P_{\theta}^0$ by right multiplication; this action preserves the fibers of the covering $p_\theta^\Or : \FT^\Or(G) \to \FT(G)$ and gives a bijection $\pi_0(P_\theta) \to \Deck(p_\theta^\Or)$, which we will denote by $\psi_\theta$. Here $\Deck(p_\theta^\Or)$ is the deck group of $p_\theta^\Or$, and $\pi_0(P_\theta) \cong \MT(G)$.
 \end{enumerate}
These two actions commute.

\begin{rmk} \label{rmk:anti-iso}
 Since the action \eqref{item:action-pi0-P-on-G/P^0} is a right action (and not a left action), the bijection $\psi_\theta : \pi_0(P_\theta) \to \Deck(p_\theta^\Or)$ is an \emph{anti-isomorphism}: $\psi_\theta(\wp_1 \wp_2) = \psi_\theta(\wp_2) \, \psi_\theta(\wp_1)$ for all $\wp_1, \wp_2 \in \pi_0(P_\theta)$.
\end{rmk}

Let $x_0 = e P_\theta \in \FT(G)$.
Then the fiber $(p_\theta^\Or)^{-1}(x_0)$ identifies with $\pi_0(P_\theta) \cong \MT(G)$.
The restriction of the left action of $G$ to $P_\theta$ preserves this fiber, and factors through an action of $\MT(G)$ corresponding to the action of $\MT(G)$ on itself by left multiplication.
On the other hand, the restriction of the right action of $\MT(G)$ to the fiber $(p_\theta^\Or)^{-1}(x_0)$ corresponds to the action of $\MT(G)$ on itself by right multiplication.
These two actions of $\MT(G)$ on itself coincide if and only if $\MT(G)$ is abelian, \ie~$G$ is $\theta$-tame.
In general, the two actions differ as follows.

\begin{rmk} \label{rem:swap-to-Deck-gen}
	For any $\ell \in \MT(G)$ and any $f\in P_\theta$, we have $\ell \, (f x_0) = (f x_0) \, (f^{-1} \ell f)$.
\end{rmk}

\subsection{Signs of proximal elements}

We introduce the following general definition.

\begin{definition} \label{def:sign}
For any $\theta$-proximal element $g\in G$, we choose a conjugate of $g$ in~$L_{\theta}$ with attracting fixed point $eP_{\theta}$ in $G/P_{\theta}$ and repelling fixed point $eP_{\theta}^-$ in $G/P_{\theta}^-$ (see \S\,\ref{ss:parabolics}) and define the \textit{$\theta$-sign} $\sign_\theta(g) \in \MT(G)$ of~$g$ to be the class of that element in $\MT(G)$.
For $z \in Z(G) \subset L_{\theta}$, we also define the \textit{$\theta$-sign} $\sign_\theta(z)$ of~$z$ to be the class of $z$ in $\MT(G)$.
\end{definition}

Note that, in particular, $\sign_\theta(e)$ is the identity element of $\MT(G)$.

\begin{lem} \label{lem:signs}
For any $\theta$-proximal element $g\in G$, the $\theta$-sign $\sign_\theta(g)$ is uniquely determined by~$g$ modulo conjugation in $\MT(G)$; in particular, it is uniquely determined by~$g$ if $G$ is $\theta$-tame (Def.~\ref{def:theta-tame}).
\end{lem}

\begin{proof}
Consider $g,g'\in G$ such that $g'$ and $gg'g^{-1}$ are both elements of~$L_\theta$ with attracting fixed point $eP_{\theta}$ in $G/P_{\theta}$ and repelling fixed point $eP_{\theta}^-$ in $G/P_{\theta}^-$.
Then $g$ fixes $eP_{\theta}$ in $G/P_{\theta}$ and $eP_{\theta}^-$ in $G/P_{\theta}^-$, hence $g$ belongs to $P_{\theta} \cap P_{\theta}^- = L_{\theta}$, and the classes of $g'$ and $gg'g^{-1}$ in $\MT(G)$ are conjugate.$\qed$
\end{proof}

The case $\theta=\Delta$ for linear $G$ was first considered by Benoist \cite[\S\,5.3]{benoist2005convexesIII}; in that case, $L_{\theta} = M A$ where $M = Z_K(\aaa)$ is a compact group, and $\MT(G) \cong \pi_0(M)$.
The terminology ``sign'' comes from the following example.

\begin{ex}
Let $G = \SL(n,\Rf)$ with $n\geq 2$, and let $\vartheta$, $K$, $\aaa$, $\Delta$ be as in Ex.~\ref{ex:PSLn-roots}.

If we take $\theta = \{ \alpha_1\}$, then for any $\theta$-proximal element $g\in G$, the $\theta$-sign $\sign_{\theta}(g) \in \MT(G) \cong \Zf/2\Zf$ is given by the sign of the top eigenvalue of~$g$.

If we take $\theta = \Delta$, then for any $\theta$-proximal element $g\in G$, the $\theta$-sign $\sign_{\theta}(g) \in \MT(G) \cong (\Zf/2\Zf)^{n-1}$ is given by the signs of the various eigenvalues of~$g$, ordered in nonincreasing order of absolute value.
\end{ex}

\subsection{Link with oriented Anosov representations}

Let us briefly note a connection of our perspective in this section to work of Stecker-Treib \cite{steckerTreib2022domains} on domains of discontinuity for Anosov representations in oriented flag manifolds.
In our language, Stecker and Treib consider groups $G$ that are $\theta$-tame and for which $\MT(G) \cong (\mathbb{Z}/2\mathbb{Z})^r$ for some $r \geq 0$ (see Ex.~\ref{ex:MTG-algebraic}).

For such $G$ and for subgroups $P_\theta^0 < P_R < P_\theta$, Stecker and Treib say that a $P_{\theta}$-Anosov representation $\rho : \Gamma_g \to G$ is \textit{$P_R$-Anosov} if its boundary map $\xi : \partial\Gamma \to G/P_\theta$ lifts to a continuous equivariant map $\h{\xi} : \partial\Gamma_g \to G/P_R$.
When an Anosov representation is $P_R$-Anosov can be expressed cleanly in our framework; the following is the description for $P_R = P_\theta^0$ in the case of $G$ with trivial center, for which $G/P_R = \FT^\Or(G)$.
The same idea gives similar statements in general, once enough notation is introduced.

\begin{prop}[Oriented Anosov characterization]
	Let $G$ be a semisimple real Lie group with trivial center, and let $\theta\subset\Delta$ be a nonempty subset of the simple restricted roots.
	Then a $P_\theta$-Anosov representation $\rho : \Gamma_g \to G$ is $P_\theta^0$-Anosov if and only if $[\xi] \in J_\theta$ and $\varepsilon_\theta(\rho(\gamma))$ is the identity element of $\MT(G)$ for all $\gamma \in \Gamma$.
\end{prop}

\begin{proof}
	By the lifting lemma, the map $\xi : \partial \Gamma_g \to \FT(G)$ lifts to $\FT^\Or(G)$ if and only if $[\xi]$ is contained in the image of the induced map $(p_\theta^\Or)_* : \pi_1(\FT^\Or(G)) \to \pi_1(\FT(G))$.
	The image of $(p_\theta^\Or)_*$ is $J_\theta$, so the existence of a lift of $\xi$ to $\FT^\Or(G)$ is equivalent to the condition $[\xi] \in J_\theta$.
	
	Once $\xi$ is lifted to $\h{\xi}: \partial \Gamma_g \to \FT^\Or(G)$, the equivariance of the lift $\h{\xi}$ is equivalent to $\rho(\gamma)$ preserving $\h{\xi}(\partial \Gamma)$ for all $\gamma \in \Gamma$.
	So let $\gamma \in \Gamma$, and arrange our normalization such that $\gamma^+ \in \FT(G)$ is the identity coset $eP_\theta$.
	Then $(p_\theta^\Or)^{-1}(\gamma^+)$ intersects $\h{\xi}(\partial \Gamma)$ in a unique point $\h{\gamma}^+$, and $\rho(\gamma)$ permutes $(p_\theta^\Or)^{-1}(\gamma^+)$.
	By the definition of $\theta$-signs, we have $\rho(\gamma)\h{\gamma}^+ = \sgn_\theta(\rho(\gamma)) \h{\gamma}^+$, so that $\rho(\gamma)$ preserves $\h{\xi}(\partial \Gamma)$ if and only if $\sgn_\theta(\rho(\gamma))$ is the identity element of $\MT(G)$.
	So the equivariance of the lift $\h{\xi}$ is equivalent to the vanishing of $\sgn_\theta(\rho(\gamma))$ for all $\gamma \in\Gamma$, as desired. 
	$\qed$
\end{proof}

\subsection{Sign invariants: surface groups} \label{ss:sign-class}

We now introduce an invariant of certain representations of $\Gamma_g$, using $\theta$-signs.

If $\rho : \Gamma_g\to G$ is a $P_\theta$-Anosov representation, then for any $\gamma \in \Gamma - \{e\}$ the element $\rho(\gamma)$ is $\theta$-proximal (see \S\,\ref{ss:Anosov-reps}), and so has a $\theta$-sign $\sign_\theta(\gamma) \in \MT(G)$ (Def.~\ref{def:sign}).
We observe that even when $\sign_\theta(\gamma)$ is uniquely defined (\eg~if $G$ is $\theta$-tame), the map $\gamma \mapsto \sign_\theta(\gamma)$ is \textit{not} a group homomorphism from $\Gamma$ to $\MT(G)$ in general.
Indeed, it is a consequence of \cite{benoist2000automorphismes} that for Fuchsian representations $\rho : \Gamma_g \to \SL(2,\Rf)$ that $\gamma \mapsto \sign_\theta(\rho(\gamma))$ is never a homomorphism.
However, a parallel construction to that of $\chi(\rho)$ using $\theta$-signs nevertheless give a well-defined invariant.

\begin{definition}[Sign invariants] \label{def:sign-class}
Let $G$ be a connected semisimple real Lie group, $\theta\subset\Delta$ a nonempty subset of the simple restricted roots, and $\rho : \Gamma_g\to G$ a $P_\theta$-Anosov representation.
Let $H$ be a subgroup of $\pi_1(G)$.
Choose elements $\h{\rho}(a_i)$ and $\h{\rho}(b_i)$ in $\varpi_H^{-1}(\rho(a_i))$ and $\varpi_H^{-1}(\rho(b_i))$, respectively, and let ${\sign}_\theta(\h{\rho}(a_i)), {\sign}_\theta(\h{\rho}(b_i)) \in \MT(G_H)$ be their $\theta$-signs (see Def.~\ref{def:sign} with $G_H$ instead of~$G$).
The \textit{$\theta$-sign invariant} of $\rho$ in $G_H$ is
\begin{align}
	\sgn_\theta^H(\rho) := \prod_{i=1}^g \, [\sign_\theta(\h{\rho}(a_i)),\sign_\theta(\h{\rho}(b_i))] \in \MT(G_H).\label{eq:sign-class}
\end{align}
Write the $\theta$-sign invariant of $\rho$ for $H = \{e\}$ as $\sgn_\theta(\rho)$.
\end{definition}

We make a few remarks on sign invariants.
First, we note that a side-effect of Theorem~\ref{thm:main} and Lem.~\ref{lem:sign-classes} below is that $\sgn_\theta^H(\rho)$ does not depend on the choice of standard generators of $\Gamma_g$, as $[\xi]^{2g-2}$ and $j_\theta(\chi(\rho))$ do not depend on the choice of standard generators.

Second, Def.~\ref{def:sign-class} makes sense for a representation $\rho: \Gamma_g \to G$ as soon as $\rho(a_i)$ and $\rho(b_i)$ are $\theta$-proximal for $i = 1, ..., g$.
However, we prefer to restrict to the case of $P_\theta$-Anosov representations $\rho$ because many of the properties of sign invariants that we prove below rely essentially on $\rho$ being Anosov, and it is not clear to what extent this definition is meaningful for other representations.	
In particular, the well-definition of $\sgn_\theta^H(\rho)$ would depend on a choice of standard generators in that setting, and it is not clear to us that the value of (\ref{eq:sign-class}) would be independent of the choice of admissible standard generators. 

Next, if $G$ is $\theta$-tame, then every Anosov representation $\rho : \Gamma_g \to G$ satisfies $\sgn_\theta^{\pi_1(G)}(\rho) = e$, i.e.~the sign invariant only becomes nontrivial in coverings.
We caution the reader that when $G$ is not $\theta$-tame, it is \textit{a priori} possible that $\sgn_\theta^{\pi_1(G)}(\rho) \neq e$.
Our later results will rule this out for all real connected simple $G$ and $\theta \subset \Delta$ except for $(G, \theta) = (\widetilde{E}_{7(7)}, \Delta)$, where $\widetilde{E}_{7(7)}$ is the universal cover of the split real form of $E_7$.
In this case, it is not clear whether or not this is possible.

Sign invariants have the following basic properties; see \eqref{eqn:q-theta} for $q_{\theta}^H : \MT(G_H) \to \MT(G)$.

\begin{lem} \label{lem:sign-classes}
	Let $\rho : \Gamma_g\to G$ be a $P_\theta$-Anosov representation and let $H$ be a subgroup of $\pi_1(G)$.
	\begin{enumerate}
		\item \label{claim:sign-class-well-def} The sign invariant $\sgn_\theta^H(\rho)$ is a well-defined element of the commutator subgroup of $\MT(G_H)$, independent of the choices of $\h{\rho}(a_i), \h{\rho}(b_i)$ and of the choices involved in the $\theta$-signs in Def.~\ref{def:sign}.
		\item \label{claim:tame-char} Suppose $G$ is $\theta$-tame.
		Choose any elements $\h{\sign}_\theta(\rho(a_i)) \in (q_{\theta}^H)^{-1}(\sign_\theta(\rho(a_i)))$ and $\h{\sign}_\theta(\rho(b_i)) \in (q_\theta^H)^{-1}(\sign_\theta(\rho(b_i)))$.
Then 
		$\sgn_\theta^H(\rho) = \prod_{i=1}^g[\h{\sign}_\theta(\rho(a_i)),\h{\sign}_\theta(\rho(b_i))].$
		\item \label{claim:sign-J} If $G$ is $\theta$-tame, then $\sgn_\theta^H(\rho) \in j_\theta(H)$.
	\item \label{claim:sign-classes-projections}	 For any subgroup $H$ of $\pi_1(G)$, we have $\sgn_\theta^H(\rho) = \widetilde{q}_{\theta}^H(\sgn_\theta(\rho))$.  
\end{enumerate}
\end{lem}

\begin{proof}
	(\ref{claim:sign-class-well-def}).~Any two choices of $\h{\rho}(a_i) \in \varpi_H^{-1}(\rho(a_i))$ differ by an element of $Z(G_H)$ by definition.
	By Lem.~\ref{lem:commutator-subgroup}, the commutator subgroup of $\MT(G_H)$ is contained in $Z(\MT(G_H))$; therefore, Lem.~\ref{lem:signs} implies that the $\theta$-sign $\sign_\theta(\h{\rho}(a_i))$  is uniquely determined by $\rho(a_i)$ modulo the center of $Z(\MT(G_H))$.
	Similarly, the $\theta$-sign $\sign_\theta(\h{\rho}(b_i))$  is uniquely determined by $\rho(b_i)$ modulo the center of $Z(\MT(G_H))$.
	This shows that (\ref{eq:sign-class}) is well-defined, as the elements of the center of $Z(\MT(G_H))$ vanish when taking commutators.
	
	(\ref{claim:tame-char}).~The elements $\h{\sign}_\theta(\rho(a_i))$ and $\h{\sign}_\theta(\rho(b_i))$ in this formulation are valid choices in Def.~\ref{def:sign-class}.
		
	(\ref{claim:sign-J}).~In this case, since $\MT(G)$ is abelian, $q_\theta^H(\sgn_\theta^H(\rho)) = e$.
	So $\sgn_\theta^H(\rho)$ is contained in $(q_\theta^H)^{-1}(e)$.
	
(\ref{claim:sign-classes-projections}).~This is because the definition of $\sgn_\theta^H(\rho)$ is natural with respect to taking subgroups $H' < H$.
	$\qed$
\end{proof}

\subsection{Sign invariants: one-ended torsion-free Gromov hyperbolic groups} \label{ss:sign-class-non-surface}

We now give another definition of the sign invariant, which is well-defined for all Anosov representations of a quite general class of Gromov hyperbolic groups, but with some restriction on the Anosov representation in the case of $\Gamma_g$.
We refer to the relevant places in \S\,\ref{s:split-lifting} where the facts used in the definition are established.

Let $\Gamma$ be a one-ended torsion-free Gromov hyperbolic group and let $\rho : \Gamma\to G$ be a $P_\theta$-Anosov representation with limit map $\xi : \partial\Gamma \to \FT(G)$.
If $\partial \Gamma \not\simeq \Sf^1$, then $\xi$ always lifts to the universal cover $\FT^\Or(\widetilde{G})$ of $\FT(G)$, by an observation of Dey (see \cite[p.\,7]{evansRiestenberg2025transverse}); if $\partial\Gamma \simeq \Sf^1$, then we make the assumption that $\xi$ lifts to $\FT^\Or(\widetilde{G})$.
Then Lem.~\ref{lem:init-agreement-M} below distinguishes a choice $\ell_\theta^H(\h{\rho}(\gamma )) \in \MT(G_H)$ of $\theta$-sign in the conjugacy class of $\sign_\theta(\h{\rho}(\gamma))$ for any $\gamma \in \Gamma$ of infinite order, any lift $\h{\rho}(\gamma) \in \varpi_H^{-1}(\rho(\gamma))$, and any subgroup $H$ of $\pi_1(G)$.
Furthermore, Prop.~\ref{prop:hom-to-M-etc} below shows that the map $\ell_\rho^H : \varpi_H^{-1}(\rho(\Gamma)) \to \MT(G_H)$ given by $\h{\rho}(\gamma) \mapsto \ell_\theta^H(\h{\rho}(\gamma))$ is a group homomorphism.
This causes the central difficulties of working with $\theta$-signs to trivialize, and in particular allows for group cohomology classes to be pulled back by the homomorphism $\ell_\rho^{\pi_1(G)} : \Gamma \to \MT(G)$ by e.g.~\cite[Ch.\,IV, \S\,3, Exer.\,1]{brown1994cohomology}.
Doing so allows for the following definition:

\begin{definition}
Let $G$ be a connected semisimple real Lie group and $\theta\subset\Delta$ a nonempty subset of the simple restricted roots.
	Let $\Gamma$ be a one-ended torsion-free Gromov hyperbolic group and $\rho : \Gamma \to G$ a $P_\theta$-Anosov representation whose limit map $\xi : \partial\Gamma \to \FT(G)$ lifts to $\FT^\Or(\widetilde{G})$.
	For a subgroup $H$ of $\pi_1(G)$, let $\beta_{\sign}^H \in \mathrm{H}^2(G; \varpi_H^{-1}(e))$ represent the central extension $J_\theta(H) \to \MT(G_H) \to \MT(G)$.
	Then the \textit{$\theta$-sign invariant} $\sign_\theta^H(\rho) \in \mathrm{H}^2(\Gamma; \varpi_H^{-1}(e))$ of $\rho$ relative to $H$ is $(\ell_\rho^{\pi_1(G)})^*(\beta_{\sign}^H)$.
	We define $\sign_\theta(\rho)$ to be $\sign_\theta^{\{e\}}(\rho)$.
\end{definition}

It is an exercise to check that this coincides with Def.~\ref{def:sign-class} for $\Gamma = \Gamma_g$ when the limit curve lifts to $\FT^\Or(\widetilde{G})$.

\section{Lifting Anosov representations} \label{s:split-lifting}

The goal of this section is to introduce a notion of \emph{$\theta$-orbital tameness} and to prove the following.

\begin{thm} \label{thm:orb-tame-main}
	Let $G$ be a connected semisimple real Lie group and $\rho: \Gamma_g \to G$ a $P_\theta$-Anosov representation with limit curve $\xi : \partial \Gamma_g \to G/P_\theta$.
	If, additionally, $G$ is simple with trivial center and $\rho$ is $\theta$-orbitally tame (Def.~\ref{def:orbitally-tame}), then \eqref{eq:main-formula} holds: $j_\theta(\chi(\rho)) = \sgn_\theta(\rho) [\xi]^{2g-2}$.
\end{thm}

We define orbital tameness and describe its consequences in \S\ref{ss:component-action}.
Informally, it means that the homotopy class $[\xi] \in \pi_1(G/P_\theta)$ interacts in a sufficiently abelian way with the $\theta$-signs of $\rho(\Gamma)$.

\subsection{Notation and idea of the proof}

Throughout \S\,\ref{s:split-lifting}, we fix a connected semisimple real Lie group~$G$, and use the notation of \S\,\ref{s:reminders}.
We fix a subset $\theta \subset \Delta$ of the simple restricted roots, and suppress $\theta$ in our notation for parabolic subgroups, \eg~we write $P_\theta$ as $P$.

We also fix a one-ended torsion-free Gromov hyperbolic group $\Gamma$ and a $P$-Anosov representation $\rho: \Gamma \to G$ with boundary map $\xi : \partial \Gamma \to G/P = \FT(G)$, and set $\Lambda_\rho := \xi(\partial \Gamma)$.
Up to replacing $\rho$ by its conjugate by some element of~$G$ (which only translates $\xi$ by that element of~$G$, and does not change $\chi(\rho)$ or $\sgn_\theta(\rho)$), we may and shall assume that the point $x_0 := eP\in G/P=\FT(G)$ is contained in~$\Lambda_\rho$.

The group $\rho(\Gamma)$ acts on $\Lambda_\rho^\Or := (p_\theta^\Or)^{-1}(\Lambda_\rho)$ in $\FT^\Or(G)$ (see Notation~\ref{notation:covers-general}). 
For a subgroup $H$ of $\pi_1(G)$ containing $\ker(j_{\theta})$, write $\Lambda^{H}_{\theta} := (p_\theta^H)^{-1}(\Lambda_\rho)$ (which is a subset of $\FT^\Or(G_H)$).
In the special case $H = \ker(j_\theta)$, write $\Lambda_\rho^H$ as $\widetilde{\Lambda}_\theta$.
Also write $\Gamma_H$ as the isomorphism type of $\varpi_H^{-1}(\rho(\Gamma))$, so that the inclusion of $\varpi_H^{-1}(\rho(\Gamma))$ into $G_H$ gives a representation of $\Gamma_H$ that we denote by $\rho_H$.
When $\Gamma = \Gamma_g$ is a surface group, we suppress $g$ from the notation, writing $\Gamma_H$ in place of \eg~$\Gamma_{g,H}$.

When lifting from $\FT^\Or(G)$ to $\FT^\Or(G_H)$, two behaviors can occur when comparing $\Lambda_\rho^H$ to $\Lambda_\rho^\Or$.
First, the projection $\bar{p}_\theta^H : \FT^\Or(G_H) \to \FT^\Or(G)$ can restrict to a covering of multiple sheets on each connected component of $\Lambda_\rho^H$, i.e.~each connected component of $\Lambda_\rho^\Or$ ``unwinds'' under the covering.
This is the only phenomenon that occurs in the case of $\PSL(2, \Rf)$.
Second, the number of connected components of $\Lambda_\rho^H$ can be larger than that of $\Lambda_\rho^\Or$, i.e.~the connected components of $\Lambda_\rho^\Or$ ``multiply.''

\begin{figure}
	\includegraphics[width=0.8\textwidth]{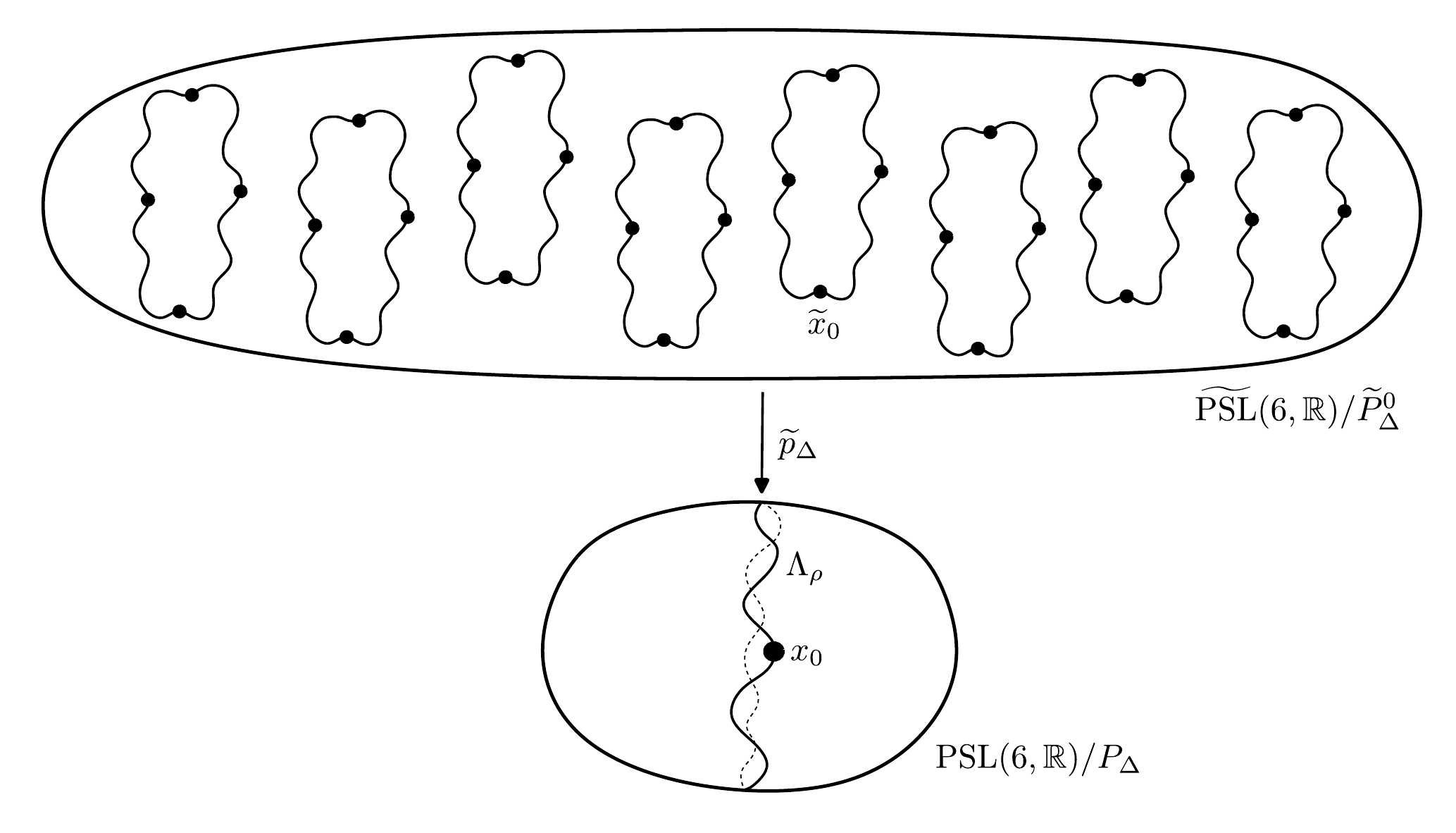}
	\caption{Sketch of the case $(G,\theta) = (\PSL(6,\Rf),\Delta)$. We will see in \S\,\ref{s:orb-tameness-group-by-group} that in this case $\widetilde{p}_\Delta^{-1}(\Lambda_\rho)$ has $8$ connected components, each a $4$-sheeted cover of $\Lambda_\rho$.}\label{fig:psl6}
\end{figure}

Both behaviors can occur at the same time, and each demands consideration.
For example, when $(G, \theta) = (\PSL(6, \mathbb{R}), \Delta)$, the covering $\widetilde{p}_{\theta}: \FT^\Or(\widetilde{\PSL}(6,\Rf)) \to \FT(\PSL(6,\Rf))$ is $32$-sheeted.
We will see in \S\,\ref{s:orb-tameness-group-by-group} that each connected component of $\widetilde{p}_\theta^{-1}(\Lambda_\rho)$ is a $4$-sheeted cover of $\Lambda_\rho$, and there are $8$ connected components of $\widetilde{p}_\theta^{-1}(\Lambda_\rho)$.
The situation is sketched in Figure \ref{fig:psl6}.

The group $\rho_H(\Gamma_H)$ acts on the connected components of $\Lambda_\rho^H$, and whether the action of $\rho(\Gamma_g)$ on $\Lambda_\rho^\Or$ can lift to $\Lambda_\rho^H$ is an obstruction to lifting of $\rho$ that does not occur in the case of $\PSL(2,\mathbb{R})$.
We will see that this obstruction is closely related to the sign invariant $\sign_\theta(\rho)$.

Our analysis below will treat coverings in which the number of connected components of $\Lambda_\rho$ increases, and coverings in which connected components of $\Lambda_\rho$ ``unwind'' separately; we treat coverings of the first type in \S\,\ref{ss:non-interacting-lifting} and of the second type in \S\,\ref{ss:interacting-lifting-split}.
We then prove Theorem~\ref{thm:orb-tame-main} in \S\ref{ss:orb-tame-main}.

\subsection{Orbit homomorphisms and orbital tameness}\label{ss:component-action}

When $G$ is not $\theta$-tame (\ie~$\MT(G)$ is not abelian), the choices in Def.~\ref{def:sign} of the $\theta$-signs of $\theta$-proximal elements of $G$ are not unique (see Lem.~\ref{lem:signs}).
This ambiguity makes it subtle to relate the action of $\rho(\Gamma)$ on the set $\pi_0(\Lambda_\rho^H)$ of connected components of $\Lambda_\rho^H$ to signs of group elements.
In this section, we give a condition on~$\rho$, which we call \emph{orbital tameness} (Def.~\ref{def:orbitally-tame}), that allows for such a connection to be made.

\subsubsection{Signs when $G$ is not tame}

Let $\widetilde{x}_0 := e\widetilde{P}^0 \in \widetilde{G}/\widetilde{P}^0 = \FT^\Or(\widetilde{G})$.
We shall use the following notation; the choice for $\partial \Gamma \not \simeq \Sf^1$ is motivated by the observation of Dey (see \cite[p.\,7]{evansRiestenberg2025transverse}) that in this case the limit map $\xi : \partial \Gamma \to \FT(G)$ is nullhomotopic.

\begin{notation} \label{not:s-theta-rho}
	If $\partial \Gamma \simeq \Sf^1$, we denote by $s_\theta^\rho$ the unique element of $\MT(G_\theta)$ such that $s_\theta^\rho \cdot x_0 = \widetilde{\xi}(1)$, where $\widetilde{\xi} : [0,1] \to \FT^\Or(G_\theta)$ is the lift of $\xi$ based at $\widetilde{x}_0$.
	If $\partial \Gamma \not \simeq \Sf^1$, we denote by $s_\theta^\rho$ the identity element of $\MT(G_\theta)$.
	
	In either case, for a subgroup $H$ of $\pi_1(G)$, we write $s_\theta^\rho(H) := \widetilde{q}_\theta^H(s_\theta^\rho)$, where $\widetilde{q}^H_\theta : \MT(\widetilde{G}) \cong \MT(G_\theta) \to \MT(G_H)$ is the natural projection from \eqref{eqn:q-theta}.
\end{notation}

For any subgroup $H$ of $\pi_1(G)$ containing $\ker(j_\theta)$ and any point $\h{x} \in \Lambda_\rho^H$, we denote by $\mathcal{E}_{\h{x}}$ the connected component of $\Lambda_\rho^H$ containing $\h{x}$.
For $\gamma \in \Gamma$ and for a lift $\h{\gamma} \in \varpi_H^{-1}(\rho(\gamma))$, we shall say that an element $\ell \in \MT(G_H)$ is \textit{component compatible with $\h{\gamma}$} if
\begin{equation} \label{eqn:ell-compat-with-hat-gamma}
		\E_{\ell\cdot\h{x}} = \h{\gamma} \cdot \E_{\h{x}} \quad\quad\text{for all }\h{x} \in (p_\theta^H)^{-1}(x_0).
	\end{equation}
This means that the element $\ell$ preserves the partition of $(p_\theta^H)^{-1}(x_0)$ given by grouping together the points $\h{x} \in (p_\theta^H)^{-1}(x_0)$ that are in the same connected component of $\Lambda_\rho^H$ and acts on this partition in the same way as $\h{\gamma}$.
Preservation of this partition is not automatic since $\MT(G_H)$ does not \textit{a priori} preserve the set $\Lambda_\rho^H$ (and, indeed, does not in many examples).

\begin{lem} \label{lem:init-agreement-M}
Let $H$ be a subgroup of $\pi_1(G)$ containing $\ker(j_\theta)$.
Then for any $\h{\gamma} \in \varpi_H^{-1}(\rho(\Gamma))$, there exists $\ell_\theta^H(\h{\gamma}) \in \MT(G_H)$ that is component compatible with $\h{\gamma}$ in the sense of \eqref{eqn:ell-compat-with-hat-gamma}.
Any other element of $\MT(G_H)$ which is component compatible with $\h{\gamma}$ differs from $\ell_\theta^H(\h{\gamma})$ by multiplication on the right by an element of $\langle s_\theta^\rho(H) \rangle$.
Moreover, $\ell_\theta^H(\h{\gamma})$ is a valid choice of $\theta$-sign of $\h{\gamma}$ in Def.~\ref{def:sign}.
\end{lem}

In particular, if $s_\theta^\rho(H)$ is trivial then Lem.~\ref{lem:init-agreement-M} canonically removes the conjugation ambiguity in the choice of the $\theta$-sign $\sign_\theta(\h{\gamma})$ for $\h{\gamma} \in \varpi_H^{-1}(\rho(\Gamma))$.

\begin{proof}
If $\h{\gamma} \in \varpi_H^{-1}(e)$, then $\h{\gamma} \in Z(G_H) \subset L_{\theta,H}$ and we can take $\ell_\theta^H(\h{\gamma})$ to be the class of $\h{\gamma}$ in $\MT(G_H)$.
Then $\ell_\theta^H(\h{\gamma})$ is component compatible with $\h{\gamma}$.

Now consider $\h{\gamma} \in \varpi_H^{-1}(\rho(\gamma))$ where $\gamma\in\Gamma-\{e\}$.
Since $\rho$ is $P$-Anosov and $\Gamma$ is torsion-free, the element $\rho(\gamma)$ is $\theta$-proximal, and so is $\h{\gamma}$.
As in Def.~\ref{def:sign}, there exists $g_1\in G_H$ such that $\ell_{1}(\h{\gamma}) := g_1^{-1}\h{\gamma}g_1$ belongs to $L_{\theta,H}$ and has attracting fixed point $eP_H$ in $\FT(G_H) = \FT(G)$.
Note that $\gamma^+ := g_1P_H \in \Lambda_\rho$ is then the attracting fixed point of $\h{\gamma}$ in $\FT(G_H) = \FT(G)$.
	
	We now homotope $g_1 P_H$ to $P_H$ and track what carries through.
	Take a path $(g_t)_{t\in [0,1]} \in G_H$ ending at~$g_1$, such that $g_0 \in L_{\theta,H}$ and such that the discrete subset $g_t P_H$ of $\FT^\Or(G_H)$ is contained in $\Lambda_\rho^H$ for all $t$.
	This last condition is equivalent to requiring that $\varpi_H(g_t) \cdot x_0 \in \Lambda_\rho$ for all $t$; such a path $(g_t)$ exists because $\partial \Gamma$ is path-connected.
	For $\partial \Gamma \simeq \Sf^1$ this is immediate; the general case is a well-known but deep result on Gromov boundaries \cite[Prop.\,4]{bonkKleiner2005quasi}, see also \cite{bestvinaMess1991boundary,bowditch1998boundaries,bowditch1999treelike,swarup1996cut,tukia1996spaces}.
	
	We observe that $g_t\cdot  (p_\theta^H)^{-1}(x_0) \subset \Lambda_\rho^H$ for all $t \in [0,1]$, as $\varpi_H(g_t)\cdot x_0 \in \Lambda_\rho$.
	Furthermore, the element $g_t \ell_1(\h{\gamma}) g_t^{-1}$ preserves the set $g_t \cdot (p_\theta^H)^{-1}(x_0)$ for all $t \in [0,1]$ and varies continuously in $t$.
	
		Define $\ell_\theta^H(\h{\gamma})$ to be the class in $\MT(G_H)$ of $g_0 \ell_1(\h{\gamma}) g_0^{-1} \in L_{\theta,H}$.
		
	We claim that $\ell_\theta^H(\h{\gamma})$ is component compatible with $\h{\gamma}$.
	Indeed, consider a point $\h{x} \in (p_\theta^H)^{-1}(x_0)$.
	The path $t \mapsto \h{x}(t) : = (g_t g_0^{-1}) \cdot \h{x}$ is a continuous lift to $\Lambda_\rho^H$ of the path $t \mapsto x(t) := \varpi_H(g_t) \cdot x_0$ in $\Lambda_\rho$, with $\h{x}(0) = \h{x}$.
	By the above observation, $(g_t \ell_1(\h{\gamma}) g_t^{-1}) \cdot \h{x}(t) \in \Lambda_\rho^H$ for all $t \in [0,1]$.
	By definition of $\ell_\theta^H(\h{\gamma})$, at $t = 0$ we have
	$$\ell_{\theta}^H(\h{\gamma}) \cdot \h{x} =  g_0 \ell_1(\h{\gamma})g_0^{-1} \cdot \h{x}(0) \in \E_{\ell_\theta^H(\h{\gamma})\cdot\h{x}}.$$
	At $t = 1$ we have $\h{x}(1) = g_1 g_0^{-1} \cdot \h{x}$, which is an element of $(p_\theta^{H})^{-1}(\gamma^+)$ by our choice of $g_1$.
	Then
	$$(g_1 \ell_1(\h{\gamma}) g_1^{-1}) \cdot \h{x}(1) = \h{\gamma} \cdot \h{x}(1) \in \h{\gamma}\cdot\E_{\h{x}}.$$
	So by continuity and the containment $(g_t \ell_1(\h{\gamma})g_t^{-1}) \cdot \h{x}(t) \in \Lambda_\rho^H$ for all $t \in [0,1]$, the points $\ell_\theta^H(\h{\gamma}) \cdot \h{x}$ and $\h{\gamma} \cdot \h{x}(1)$ lie in the same connected component of $\Lambda_\rho^H$, \ie~$\E_{\ell_\theta^H(\h{\gamma})\cdot\h{x}} = \h{\gamma} \cdot \E_{\h{x}}$.
	This shows that $\ell_\theta^H(\h{\gamma})$ is component compatible with $\h{\gamma}$.
	
	For bounding ill-definition of $\ell_\theta^H(\h{\gamma})$, we begin by noting that by construction, $\langle s_\theta^\rho(H)\rangle$ is the stabilizer in $\MT(G_H)$ of the set $(p_\theta^H)^{-1}(x_0) \cap \E_{\h{x}_0}$, where $\h{x}_0 := eP_H^0 \in G/P_H^0 = \FT^\Or(G_H)$.
	So if $\ell \in \MT(G_H)$ is another element that is component compatible with $\h{\gamma}$, then $\ell^{-1} \ell_\theta^H(\h{\gamma}) \in \MT(G_H)$ stabilizes $\E_{\h{x}_0}$ and so belongs to $\langle s_\theta^\rho(H) \rangle$. 

	Finally, we note that $\ell_1(\h{\gamma})$ is an element of $L_{\theta, H}$ conjugate to $\h{\gamma}$ and that the representative $ g_1 \ell_1(\h{\gamma})g_1^{-1}$ of $\ell_\theta^H(\h{\gamma})$ is conjugate in $L_{\theta,H}$ to $\ell_1(\h{\gamma})$.
So $\ell_\theta^H(\h{\gamma})$ is a valid choice of $\theta$-sign of $\h{\gamma}$.
	$\qed$
\end{proof}

\subsubsection{Orbital tameness}

We shall use the following notation.

\begin{notation} \label{def:notation}
We denote by $\E_0$ the connected component of $\widetilde{\Lambda}_\theta$ containing $\widetilde{x}_0$ in $\FT^\Or(\widetilde{G}) = \FT^\Or(G_{H_\theta})$, and by
$$\Orb := \bigcup\limits_{ \h{\gamma} \in \rho_{H_\theta}(\Gamma_{H_\theta})} \h{\gamma} \cdot \E_0$$
the union of the connected components of $\widetilde{\Lambda}_\theta$ corresponding to the $\rho_{H_\theta}(\Gamma_{H_\theta})$-orbit of $\E_0$.
For any subgroup $H$ of $\pi_1(G)$ containing $\ker(j_\theta)$ we set $\Orb(H) := \widetilde{p}_\theta^H(\Orb)\subset \FT^\Or(G_H)$ (see Notation~\ref{notation:covers-general}).
\end{notation}

With this notation set, we define:

\begin{definition}[Orbital tameness]\label{def:orbitally-tame}
Suppose $G$ is $\theta$-tame.
\begin{enumerate}
  \item For a subgroup $H$ of $\pi_1(G)$ containing $\ker(j_\theta)$, the \textit{group of $\theta$-signs of $\rho$ in $G_H$} is the stabilizer $\MT^\rho(G_H)$ in $\MT(G_H)$ of the set $(p_\theta^H)^{-1}(x_0) \cap \Orb(H)$.
  In the case $H = \ker(j_\theta)$, we write $\MT^\rho(G_H) = \MT^\rho$.
  \item The $P$-Anosov representation $\rho : \Gamma \to G$ is \textit{$\theta$-orbitally tame} if $s_\theta^\rho$ is an element of the center of $\MT^\rho$.
\end{enumerate}
\end{definition}

Note that if $\partial \Gamma \not\simeq \Sf^1$, then, as $\langle s_\theta^\rho \rangle = e$, all Anosov representations of $\Gamma$ are orbitally tame.
We will eventually show that all Anosov representations of closed orientable surface groups $\Gamma_g$ are also orbitally tame (Theorem~\ref{thm:orbital-tameness}).
Since this is a large task that demands a different set of tools than are being used here, we prefer to assume orbital tameness in the meantime.
We do not expect orbital tameness to hold for arbitrary Anosov representations of non-orientable surface groups.

We remark that only the weakening of orbital tameness that the group $\langle s_\theta^\rho \rangle$ generated by $s_\theta^\rho$ is contained in and normal in $\MT^\rho$ is essential to the arguments below, and most of our uses of orbital tameness are through this consequence.

We shall make use of the following basic consequences of orbital tameness:

\begin{lem} \label{lem:orb-tame-basics}
Suppose that $G$ is $\theta$-tame and that the $P$-Anosov representation $\rho : \Gamma \to G$ is $\theta$-orbitally tame.
Let $H$ be any subgroup of $\pi_1(G)$ containing $\ker(j_{\theta})$.
Then
	\begin{enumerate}
		\item \label{claim:defs-of-Omega-coincide} $\Orb(H) = \rho_H(\Gamma_H) \cdot \E_0^H$, where $\E_0^H := \widetilde{p}_H(\E_0)$ is a connected component of $\Lambda_\rho^H$,
		\item \label{claim:orb-tameness-descends} $\langle s_\theta^\rho(H) \rangle$ is contained in and normal in $\MT^\rho(G_H)$, and $\MT^\rho(G_H) = \widetilde{q}_\theta^H(\MT^\rho)$ (see \eqref{eqn:q-theta}),
		\item \label{claim:M-big-enough} $\MT^\rho(G_H)$ acts simply transitively on $(p_\theta^H)^{-1}(x_0) \cap \Orb(H)$,
		\item \label{claim:orb-tame-normal-signs} $\MT^\rho(G_H)$ is normal in $\MT(G_H)$.
	\end{enumerate}
\end{lem}

\begin{proof}
	(\ref{claim:defs-of-Omega-coincide}).~This is immediate from the fact that, by construction, $\rho_H(\Gamma_H) = \varpi_H^\theta(\rho_{H_\theta}(\Gamma_{H_\theta}))$ and $\E_0^H = \widetilde{p}_\theta^H(\E_0)$, and that the projection $\widetilde{p}_\theta^H$ is $\varpi_H^\theta$-equivariant (see \eqref{eqn:pi-theta}).
	
	We next prove (\ref{claim:M-big-enough}) in the special case of $\MT^\rho$, for use in (\ref{claim:orb-tameness-descends}) and (\ref{claim:M-big-enough}).
	We first note that $\ell_\theta^{H_\theta}(\widetilde{\gamma}) \in \MT^\rho$ for all $\widetilde{\gamma} \in \rho_{H_\theta}(\Gamma_{H_\theta})$ by Lem.~\ref{lem:init-agreement-M}.
	Now let $\widetilde{x} \in \widetilde{p}_\theta^{-1}(x_0) \cap \Orb$ be arbitrary.
	By the transitivity of $\rho_{H_\theta}(\Gamma_{H_\theta})$ on $\pi_0(\Orb)$ (from (\ref{claim:defs-of-Omega-coincide})) and Lem.~\ref{lem:init-agreement-M}, there exist $\widetilde{\gamma} \in \rho_{H_\theta}(\Gamma_{H_\theta})$, $\ell_\theta^{H_\theta}(\widetilde{\gamma}) \in \MT^\rho$, and $\widetilde{x}_0' \in \widetilde{p}_\theta^{-1}(x_0) \cap \E_0$ such that $\ell_\theta^{H_\theta}(\widetilde{\gamma})\cdot \widetilde{x}_0' = \widetilde{x}$.
	
	Furthermore, $\langle s_\theta^\rho \rangle$ acts transitively on $\widetilde{p}_\theta^{-1}(x_0) \cap \E_0$ by construction.
	So there exists $k \in \Zf$ such that $\ell_\theta^{H_\theta}(\widetilde{\gamma}) (s_\theta^\rho)^k \cdot \widetilde{x}_0 = \widetilde{x}$.
	Note that $\ell_\theta^{H_\theta}(\widetilde{\gamma}) (s_\theta^\rho)^k \in \MT^\rho(G_\theta)$ because $\langle s_\theta^\rho \rangle \subset \MT^\rho$ by orbital tameness.
	So $\MT^\rho$ acts transitively on $\widetilde{p}_\theta^{-1}(x_0) \cap \Orb(H)$.
	The action is simply transitive because the $\MT^\rho$-action on $\widetilde{p}_\theta^{-1}(x_0) \cap \Orb$ is free (see \S\,\ref{ss:theta-signs-decks}).
	This proves (\ref{claim:M-big-enough}) for $\MT^\rho$.
	
	(\ref{claim:orb-tameness-descends}).~First note that $\widetilde{q}_H^\theta(\MT^\rho)$ is a subgroup of $\MT^\rho(G_H)$ because $\Orb(H) = \widetilde{p}_\theta^H(\Orb)$ and $\widetilde{p}_\theta^H$ is $\varpi_H^\theta$-equivariant.
	By construction and the $\MT^\rho$-case of (\ref{claim:M-big-enough}), the action of $\varpi_H(\MT^\rho)$ is transitive on $(p_{\theta}^H)^{-1}(x_0) \cap \Orb(H)$.
	Because the $\MT(G_H)$-action on $(p_\theta^H)^{-1}(x_0) \cap \Orb$ is free, this shows that $\widetilde{q}^H_\theta(\MT^\rho) = \MT^\rho(G_H)$.
	Therefore the restriction of $\widetilde{q}_\theta^H$ to $\MT^\rho$ gives a surjection $\widetilde{q}_\theta^H : \MT^\rho \to \MT^\rho(G_H)$.
	So $s_\theta^\rho(H) $ is the image of a central element under a surjective homomorphism, and hence central in $\MT^\rho(G_H)$.
	
	(\ref{claim:M-big-enough}).~For the general case, we note that from (\ref{claim:orb-tameness-descends}) and the case of (\ref{claim:M-big-enough}) for $\MT^\rho$ that $\MT^\rho(G_H)$ acts transitively on $(p_{\theta}^H)^{-1}(x_0) \cap \Orb(H)$.
	The action is simply transitive because the $\MT(G_H)$-action on $(p_\theta^H)^{-1}(x_0) \cap \Orb$ is free.
	
	(\ref{claim:orb-tame-normal-signs}).~This is because $\MT(G_H)$ is a central extension $$1 \to J_\theta(H) \to \MT(G_H) \xrightarrow{q_\theta^H} \MT(G) \to 1$$ and the kernel of $q_\theta^H$ is contained in $\MT^\rho(G_H)$.
	$\qed$
\end{proof}

Lem.~\ref{lem:orb-tame-basics}.(\ref{claim:orb-tameness-descends}) allows for the following definition:

\begin{definition}[Adapted groups of $\theta$-signs]
In the setting of Lemma~\ref{lem:orb-tame-basics}, we define the \textit{group of $\theta$-signs of $\rho$ relative to $H$} as $\mathfrak{S}_\theta^\rho(H) = \MT^\rho(G_H) / \langle s_\theta^\rho(H) \rangle$ and we put $\mathfrak{S}_\theta^\rho= \mathfrak{S}_\theta^\rho(H_\theta)$.
\end{definition}

\subsubsection{Orbit homomorphisms}

The following is our main use of the hypothesis of orbital tameness, and relates the action of $\rho_H(\Gamma_H)$ on $\pi_0(\Orb(H))$ to the group $\mathfrak{S}_\theta^\rho(H)$ of $\theta$-signs of $\rho$ relative to~$H$.

\begin{prop}[Orbit homomorphisms] \label{prop:hom-to-M-etc}
	In the setting of Lemma~\ref{lem:orb-tame-basics},
	\begin{enumerate}
		\item \label{claim:stabilizer-if-good} for any connected component $\E$ of $\Orb(H)$, the stabilizer in $\MT(G_H)$ of the set\linebreak $(p_\theta^H)^{-1}(x_0) \cap \E$ is $\langle s_\theta^\rho(H) \rangle$;
		\item \label{claim:M-acts-components} the action of $\MT^\rho(G_H)$ on $(p_\theta^H)^{-1}(x_0)$ induces a transitive action of $\MT^\rho(G_H)$ on $\pi_0(\Orb(H))$, given by $\ell \cdot \E_{\h{x}} = \E_{\ell\cdot\h{x}}$ for all $\ell\in\MT^\rho(G_H)$ and all $\h{x} \in (p_\theta^H)^{-1}(x_0)$; this factors into a simply transitive action of $\mathfrak{S}_\theta^\rho(H)$ on $\pi_0(\Orb(H))$;
		\item \label{claim:hom-to-M} the map $\varphi_\rho^H : \Gamma_H \to \mathfrak{S}_\theta^\rho(H)$ given by $\varphi_\rho^H(\gamma) = [\ell_\theta^H(\rho_H(\gamma))]$ is a surjective group homomorphism.
	\end{enumerate}
\end{prop}

Before we give a proof, we remark that giving a correct statement of Prop.~\ref{prop:hom-to-M-etc} is quite delicate, and the statement becomes false if hypotheses or qualifications are omitted:

\begin{examples}
	If $G = \SL(2,\Rf)$ and $\rho$ is Fuchsian, then $\mathfrak{L}_\Delta(\SL(2,\Rf)) = \{\pm \mathbb{1}\}$ and $\sign_\Delta(\rho(\gamma))$ is trivial if and only if $\rho(\gamma)$ has positive eigenvalues.
	It is well-known that $\gamma \mapsto \sign_{\Delta}(\rho(\gamma))$ is never a homomorphism (see \eg~\cite{benoist2000automorphismes}).
	So considering the quotient $\mathfrak{S}_\Delta^\rho$ instead of $\MT^\rho$ is necessary in (\ref{claim:hom-to-M}).
	
	There are examples of Borel Anosov representations $\rho: \Gamma_g \to \SL(n,\Rf)$ ($n \geq 5$ odd) where $\langle s_\Delta^\rho \rangle$ is not normal in $\mathfrak{L}_\Delta(\CSL(n,\Rf))$.
	This is the case when $[\xi]$ is an order-$2$ non-central element of $\pi_1(\F(\SL(n,\Rf)))$, which occurs for direct sums of Hitchin representations in $\SL(4k,\Rf)$ and $\SL(2\ell-1,\Rf)$ for $k,\ell\geq 1$.
	In these cases, one can see that $\langle s_\Delta^\rho \rangle$ is index-$2$ in its normal closure in $\MG_\Delta(\CSL(n,\Rf))$, though $\langle s_\Delta^\rho \rangle$ is normal in $\MT^\rho$.
	Furthermore, in these cases, there are connected components of $\widetilde{\Lambda}_\rho$ that $s_\Delta^\rho$ does not stabilize.
		
	So restricting to $\Orb$ from $\widetilde{\Lambda}_\rho$ is necessary in claim (\ref{claim:stabilizer-if-good}), the hypothesis of $\langle s_\theta^\rho(H) \rangle$ being normal in $\MT^\rho(G_H)$ is strictly weaker than normality in $\MT(G_H)$, and restricting consideration to $\MT^\rho(G_H)$ is necessary for well-definition of $\varphi_\rho^H$ in (\ref{claim:hom-to-M}).

	Various strengthenings of orbital tameness are true in examples, but when $G$ is the split real form $E_{6(6)}$ of $E_6$ and $\Theta = \Delta$, it is not clear that any further strengthening holds.
	In particular, our constraints will not show that $\mathfrak{S}_\theta^\rho$ is abelian or that $\langle s_\theta^\rho \rangle$ is normal in $\MT(G)$.
\end{examples}

\begin{proof}[Proof of Prop.~\ref{prop:hom-to-M-etc}]
(\ref{claim:stabilizer-if-good}).~As in the proof of Lem.~\ref{lem:init-agreement-M}, by construction $\langle s_\theta^\rho(H) \rangle$ is the stabilizer in $\MT(G_H)$ of $(p_{\theta}^H)^{-1}(x_0) \cap \E_0^H$.
Let $\E \in \pi_0(\Orb(H))$.
By Lem.~\ref{lem:orb-tame-basics}.\eqref{claim:defs-of-Omega-coincide}, there exists $\h{\gamma} \in \rho_H(\Gamma_H)$ such that $\h{\gamma} \cdot \E_0^H = \E$.
Then the element $\ell_\theta^H(\h{\gamma}) \in \MT(G_H)$ of Lem.~\ref{lem:init-agreement-M} sends $(p_{\theta}^H)^{-1}(x_0) \cap \E_0^H$ to $(p_{\theta}^H)^{-1}(x_0) \cap \E$, and so the stabilizer in $\MT(G_H)$ of $(p_{\theta}^H)^{-1}(x_0) \cap \E$ is a conjugate of $\langle s_\theta^\rho(H) \rangle$.
By orbital tameness, this stabilizer is $\langle s_\theta^\rho(H) \rangle$ itself.

(\ref{claim:M-acts-components}).~We have $s_\theta^\rho \in \MT^\rho(G_H)$ by orbital tameness, and this implies that $\MT^\rho(G_H)$ acts transitively on $(p_\theta^H)^{-1}(x_0) \cap \E_0^H$.
So, by construction, the action of $\MT^\rho(G_H)$ on $(p_\theta^H)^{-1}(x_0) \cap \Orb(H)$ is transitive.
Furthermore, Lem.~\ref{lem:init-agreement-M} and Claim (\ref{claim:stabilizer-if-good}) then show that $\MT^\rho(G_H)$ is generated by classes $\ell \in \MT(G_H)$ that preserve the partition of $(p_\theta^H)^{-1}(x_0) \cap \Orb(H)$ induced by inclusion into connected components of $\Lambda_\rho^H$.
So the action of $\MT^\rho(G_H)$ on $(p_\theta^H)^{-1}(x_0) \cap \Orb(H)$ induces a transitive action of $\MT^\rho(G_H)$ on $\pi_0(\Orb(H))$.
By (\ref{claim:stabilizer-if-good}), this factors through a simply transitive action of $\mathfrak{S}_\theta^\rho(H)$ on $\pi_0(\Orb(H))$.

(\ref{claim:hom-to-M}).~By Lem.~\ref{lem:init-agreement-M}, for any $\gamma_1, \gamma_2 \in \Gamma$ and $\E \in \pi_0(\Orb(H))$ we have
$$\varphi_{\rho}^H(\gamma_1 \gamma_2) \cdot \E  = \rho_H(\gamma_1 \gamma_2) \cdot \mathcal{E} = \rho_H(\gamma_1) \rho_H(\gamma_2) \cdot \E = \varphi_\rho^H(\gamma_1) \varphi_\rho^H(\gamma_2) \cdot \E,$$
where the expressions are well-defined by (\ref{claim:M-acts-components}).
Furthermore, simple transitivity in (\ref{claim:M-acts-components}) shows that the above determines $\varphi_\rho^H(\gamma_1 \gamma_2) = \varphi_\rho^H(\gamma_1) \varphi_\rho^H(\gamma_2)$.
So $\varphi_\rho^H$ is a well-defined group homomorphism.
Furthermore, $\varphi_\rho^H$ is surjective because $\rho_H(\Gamma_H)$ acts transitively on $\pi_0(\Orb(H))$. $\qed$
\end{proof}

\subsection{Homotopically non-interacting lifting}\label{ss:non-interacting-lifting}

In this subsection, we describe a setting (see Def.~\ref{def:non-interacting-subgroup}) in which the only obstruction to lifting $\rho$ from $G$ to $G_H$ is the action of $\rho(\Gamma)$ on connected components of $\Lambda_\rho$; we then apply the results of \S\,\ref{ss:component-action} to analyze the lifting of orbitally tame representations in this setting.

For our Anosov representation $\rho : \Gamma\to G$ with limit map $\xi : \partial\Gamma \to G/P = \FT(G)$, we denote by $k(\rho)$ the infimum of integers $k>0$ such that $[\xi]^k$ belongs to $J_\theta < \pi_1(\FT(G))$.
The following observation guarantees that $k(\rho) \leq 2$, and is also used a number of times below.

\begin{rmk} \label{rem:squares-in-J}
	Suppose $G$ has trivial center and let $\beta \in \pi_1(\FT(G))$; then $\beta^2 \in J_\theta$.
	Indeed, the group $\MT(G)$ is $2$-torsion by Ex.~\ref{ex:MTG-algebraic}, and is canonically isomorphic to $\pi_1(\FT(G))/J_\theta$.
\end{rmk}

The case that we analyze in this subsection is:

\begin{definition} \label{def:non-interacting-subgroup}
	A subgroup $H$ of $\pi_1(G)$ containing $\ker(j_\theta)$ is \textit{homotopically non-interacting} for $\rho$ if $[\xi]^{k(\rho)} \in j_\theta(H)$.
\end{definition}

Here $j_\theta: \pi_1(G) \to \pi_1(G/P_\theta)$ is the $\theta$-visibility homomorphism of \S\,\ref{ss.remind-j-theta}.

The point of homotopic non-interaction is that in this case, on every connected component of $\Lambda_\rho^H$ the covering $\bar{p}_\theta^H : \Lambda_\rho^H \to \Lambda_\rho^\Or$ is a homeomorphism (Lem.~\ref{lem:hom-non-inter-consequences}).
So there is no ``unwinding'' of connected components of $\Lambda_\rho$ under homotopically non-interacting coverings. 

\begin{rmk} \label{rem:pi_H^-1(e)-in-MT}
For subgroups $H$ of $\pi_1(G)$ containing $\ker(j_\theta)$, the subset $\varpi_H^{-1}(e)$ canonically embeds into $\MT^\rho(G_H) < \MT(G_H)$.
For such groups, we will not notationally distinguish between $\varpi_H^{-1}(e)$ and its image in $\MT(G_H)$.
\end{rmk}

The following records consequences of homotopic non-interaction for the constructions of \S\,\ref{ss:component-action}.

\begin{lem} \label{lem:hom-non-inter-consequences}
\begin{enumerate}
  \item\label{item:hom-non-inter-conseq-1} The canonical identification $\pi_1 (\FT(G)) \cong \MT(G_\theta)$ (see Ex.~\ref{ex:MTG-algebraic}) gives an isomorphism $\langle [\xi]^{k(\rho)} \rangle \cong \langle s_\theta^\rho \rangle \cap ({\varpi}^\theta)^{-1}(e)$.
  \item\label{item:hom-non-inter-conseq-2} Let $H$ be a subgroup of $\pi_1(G)$ contaning $\ker(j_\theta)$ which is homotopically non-interacting.
  Then the covering $\bar{p}_\theta^H : \Lambda_\rho^H \to \Lambda_\rho^\Or$ restricts to a homeomorphism on every connected component of $\Lambda_\rho^H$, and $\langle s_\theta^\rho(H) \rangle$ and $(\varpi_H^\theta)^{-1}(e)$ have trivial intersection.
\end{enumerate}
\end{lem}

\begin{proof}
	\eqref{item:hom-non-inter-conseq-1}.~By definition, the identification $\pi_1(\FT(G)) \cong \MT(G_\theta)$ maps $[\xi]$ to $s_\theta^\rho$, and the subgroup $J_\theta$ of $\pi_1(\FT(G))$ to the subgroup $({\varpi}^\theta)^{-1}(e)$ of $\MT(G_\theta)$.
	We conclude using $\langle [\xi]^{k(\rho)} \rangle = \langle [\xi] \rangle \cap J_\theta$.
	
	\eqref{item:hom-non-inter-conseq-2}.~Because $\langle [\xi]^{k(\rho)} \rangle < H$ (as $H$ is homotopically interacting for $\rho$), by the lifting lemma, the $k(\rho)$-fold concatenation $\xi^{\circ k(\rho)}$ lifts to a loop in $\FT^\Or(G_H)$.
	On the other hand, by definition and the lifting lemma, $k(\rho)$ is the minimal integer $k>0$ such that $\xi^{\circ k(\rho)}$ lifts to a loop in $\FT^o(G)$.
	Therefore $\bar{p}_\theta^H$ restricts to a homeomorphism on every connected component of $\Lambda_\rho^H$.
	In particular, every component of $\Lambda_\rho^H$ contains at most one point in $\varpi_H^{-1}(e)\cdot \widetilde{x}_0$.
	Since $\langle s_\theta^\rho(H) \rangle$ preserves the component $\E_0^H$, we conclude that $(\langle s_\theta^\rho \rangle \cdot \widetilde{x}_0) \cap (\varpi_H^{-1}(e)\cdot \widetilde{x}_0)  = \{ \widetilde{x}_0\}$.
	Because $\langle s_\theta^\rho \rangle$ and $\varpi_H^{-1}(e)$ act freely on $(p_\theta^H)^{-1} (\widetilde{x}_0)$, we conclude that $\langle s_\theta^\rho(H) \rangle$ and $(\varpi_H^\theta)^{-1}(e)$ have trivial intersection. $\qed$
\end{proof}

\begin{lem}\label{lem:normal-s-to-normal-s}
In the setting of Lemma~\ref{lem:orb-tame-basics}, the surjection $q^H_\theta : \MT(G_H) \to \MT(G)$ of \eqref{eqn:q-theta} induces a surjection from $\mathfrak{S}_\theta^\rho(H)$ to $\mathfrak{S}_\theta^\rho$, which we also denote by $q_\theta^H$, and the following diagram commutes (where $\varphi_\rho^H : \Gamma_H \to \mathfrak{S}_\theta^\rho(H)$ is the group homomorphism of Prop.~\ref{prop:hom-to-M-etc}.\eqref{claim:hom-to-M}):
	\begin{center}
		\begin{tikzcd}
			 \mathfrak{S}_\theta^\rho(H) \arrow[r, "q_\theta^H"]  & \mathfrak{S}_\theta^\rho(\pi_1(G)) \\
			{\rho_H(\Gamma)_H} \arrow[u,"\varphi_\rho^H"] \arrow[r,"\varpi_H"] & \rho(\Gamma). \arrow[u, "\varphi_\rho^{\pi_1(G)}"']
		\end{tikzcd}
	\end{center} 
\end{lem}

\begin{proof}
	The existence of the induced surjection $q_\theta^H$ follows from $s_\theta^\rho(H) = \widetilde{q}_\theta^H(s_\theta^\rho)$ (Not.~\ref{not:s-theta-rho}) and from Lem.~\ref{lem:orb-tame-basics}.\eqref{claim:orb-tameness-descends}.
	The commutativity of the diagram follows from the construction of $\varphi_\rho^H$. $\qed$
\end{proof}

We are now ready to obtain a characterization of the lifting of $\rho$ in this setting.

\begin{prop}[Homotopically Non-interacting Lifting]\label{prop:non-interacting-lifting-G}
	In the setting of Lem.~\ref{lem:orb-tame-basics}, if $H$ is homotopically non-interacting for $\rho$, then the below is a commutative diagram whose horizontal rows are central extensions:
	\begin{center}	
		\begin{tikzcd}
			1 \arrow[r] &  \varpi_{H}^{-1}(e) \arrow[dash]{d} \arrow[r, "i'_\theta"] & \mathfrak{S}_\theta^\rho(H) \arrow[r, "q_\theta^H"]  & \mathfrak{S}_\theta^\rho(\pi_1(G)) \arrow[r] & 1 \\
			1 \arrow[r] &  \varpi_{H}^{-1}(e)  \arrow[r] & {\rho_H(\Gamma_H)} \arrow[u,"\varphi_\rho^H"] \arrow[r,"\varpi_H"] & \rho(\Gamma) \arrow[u, "\varphi_\rho^{\pi_1(G)}"'] \arrow[r] & 1.
		\end{tikzcd}
	\end{center}
Here we denote by $i'_\theta$ the composition of the inclusion $\varpi_H^{-1}(e) \hookrightarrow \MT^\rho(G_H)$ (see Rmk.~\ref{rem:pi_H^-1(e)-in-MT}) with the natural projection $\MT^\rho(G_H) \to \mathfrak{S}_\theta^\rho(H)$.
\end{prop}

\begin{proof}
	Lem.~\ref{lem:normal-s-to-normal-s} and the observation that $\varpi_H^{-1}(e) \in L_{\theta,H} \cap \rho_H(\Gamma_H)$ ensure that the top row is well-defined and that the right square is commutative.
	Because $H$ is homotopically non-interacting, $\langle {s}_{\theta}^\rho(H) \rangle$ and $\varpi_H^{-1}(e)$ have trivial intersection by Lem.~\ref{lem:hom-non-inter-consequences}.
	This implies that the top row of the diagram is a short exact sequence.
	That the bottom of the diagram is a short exact sequence and that the left square commutes are straightforward checks.
	Because $\varpi_H^{-1}(e)$ is contained in the center of $G_H$, the two short exact sequences are central extensions.
 $\qed$
\end{proof}

\begin{cor}\label{cor:lifts-if-abelian-G}
	In the setting of Lem.~\ref{lem:orb-tame-basics}, for $\Gamma = \Gamma_g$ a surface group, suppose that $H$ is homotopically non-interacting for $\rho$.
	Then $\chi_H(\rho) = \sign_\theta^H(\rho)$.
\end{cor}

\begin{proof}
	Let $a_1, b_1, \dots, a_g, b_g$ be generators for $\Gamma_g$ as in \eqref{eqn:Gamma_g-presentation}.
	Choose respective lifts $\h{\rho}(a_i)$ and $\h{\rho}(b_i)$ of $\rho(a_i)$ and $\rho(b_i)$ to $G_H$.
	Then $\chi_H(\rho) = \prod_{i=1}^{g}[\h{\rho}(a_i), \h{\rho}(b_i)]$ (see \S\,\ref{ss.chi-rho}).
	By commutativity of the diagram in Prop.~\ref{prop:non-interacting-lifting-G} and the fact that $\varphi_\rho^H$ is a group homomorphism (Prop.~\ref{prop:hom-to-M-etc}.\eqref{claim:hom-to-M}), we have
	\begin{align}
	i'_\theta(\chi_H(\rho)) &=  \prod_{i=1}^g [\varphi_\rho^H(\h{\rho}(a_i)), \varphi_\rho^H(\h{\rho}(b_i))] =  \left[\prod_{i=1}^g [\ell_\theta^H(\h{\rho}(a_i)), \ell_\theta^H(\h{\rho}(b_i))]\right] = [\sgn_\theta^H(\rho)].
	\end{align}
	Because $H$ is homotopically non-interacting, $i'_\theta$ is injective (see Prop.~\ref{prop:non-interacting-lifting-G}).
	As $\sgn_\theta^H(\rho) \in \varpi_H^{-1}(e)$ by Lem.~\ref{lem:sign-classes}.(\ref{claim:sign-J}), we have $i'_\theta(\chi_H(\rho)) = [\sgn_\theta^H(\rho)]= i'_\theta(\sgn_\theta^H(\rho))$, and so $\sgn_\theta^H(\rho) = \chi_H(\rho)$.
	$\qed$
\end{proof}

In the case where $\Gamma$ is not a closed surface group, we can directly prove Prop.~\ref{prop:boring-generalization}.

\begin{proof}[Proof of Prop.~\ref{prop:boring-generalization}]
	By definition (see \S\,\ref{ss:sign-class-non-surface}), the class $j_\theta(\chi(\rho))$ corresponds to the central extension $\varpi_{H_\theta}^{-1}(e) \to \rho_{H_\theta}( \Gamma_{H_\theta}) \to \rho(\Gamma)$.
	By the uniqueness part of \cite[Ch.\,IV, \S\,3, Exer.\,1]{brown1994cohomology}, the existence of the commutative diagram in Prop.~\ref{prop:non-interacting-lifting-G} shows that $j_\theta(\chi(\rho)) = \sgn_\theta(\rho)$.	$\qed$
\end{proof}

\subsection{Homotopically interacting lifting}\label{ss:interacting-lifting-split}

In this subsection, we treat the problem of lifting $\rho$ in the case where $\Lambda_\rho^\Or$ unwinds to a connected covering on each connected component in the associated covering of flag manifolds.
This is the complementary phenomenon to \S\,\ref{ss:non-interacting-lifting}.

Recall from \S\,\ref{ss:non-interacting-lifting} that $k(\rho)$ is the minimal integer $k>0$ such that $[\xi]^k \in J_\theta$.

\begin{definition} \label{def:interacting-subgroup}
	Suppose that $G$ is $\theta$-tame.
	We say $G$ is \textit{homotopically adapted} to $\rho$ if $\langle [\xi]^{k(\rho)} \rangle$ is a cyclic factor of $J_\theta$, \ie~$J_\theta = L \times \langle [\xi]^{k(\rho)} \rangle$.
	
	In this case, for any integer $d\geq 1$ we define the subgroup $H(d)$ of $\pi_1(G)$ to be $j_\theta^{-1}(L \times \langle [\xi]^{d k(\rho)} \rangle)$; we also set $H(\infty) := j_\theta^{-1}(L)$.
	We say that $H(d)$ is \textit{homotopically interacting} for $\rho$.
	We adopt the convention that in covers corresponding to $H(d)$ we write $d$ in place of $H(d)$ in all notation.
\end{definition}

Note that if $H(d)$ is homotopically interacting, then on every connected component of $\Lambda_\rho^{d}$, the covering $\bar{p}_\theta^d : \Lambda_\rho^d \to \Lambda_\rho^{\Or}$ is a $d$-sheeted covering.
So every connected component of $\Lambda_\rho^\Or$ ``unwinds'' $d$ times under taking preimages in $\FT^\Or(G_{d})$, \ie~as much as possible.

In this setting, we obtain the following result on characteristic invariants.

\begin{prop}[Homotopically interacting lifting]\label{prop:cyclic-interacting-lifting}
	In the setting of Lem.~\ref{lem:orb-tame-basics}, for $\Gamma = \Gamma_g$ a surface group, suppose that $G$ is homotopically adapted to $\rho$ and let $d$ be either $\infty$ or an integer $>1$ dividing the order of $[\xi]^{k(\rho)}$ in $\pi_1(\FT(G))$.
	Then
	\begin{align}
		j_{\theta,d}(\chi_{d}(\rho)) = \sgn_{\theta}^d(\rho)^{-1}[\xi]^{2g-2},
	\end{align}
where $\xi : \Gamma_g \to \FT$ is the limit curve of~$\rho$ and $j_{\theta,d} : \pi_1(G_d) \to \pi_1(\FT)$ the visibility homomorphism fo~$G_d$ (Obs.~\ref{obs:observable-Deck}).
\end{prop}

\begin{proof}
	The idea is to use the well-known fact from hyperbolic geometry (\eg~\cite{goldman1988components}) that the action of $\Gamma_g$ on $\partial \Gamma_g$ lifts to the $k$-sheeted connected covering ${(\partial \Gamma_g)}_k$ if and only if $k$ divides $2g-2$, and transport this fact to the structure of the actions of $\rho(\Gamma)$ on $\Lambda_\rho$ and ${\rho_{d}}(\Gamma_d)$ on $\Lambda_\rho^{d}$.
	
	Let $\Orb(d)$ be as above.
	As $H(d)$ is homotopically interacting for $\rho$, the restriction of $p_\theta^{d}$ to each component of $\Lambda_\rho^{d}$ is an $d k(\rho)$-sheeted covering of $\Lambda_\rho$.
	Let $\E_0^d$ be the distinguished base component of $\Orb(d)$ containing the distinguished base-point $\h{x}_0^d$ and let $a_1, b_1, \dots, a_g, b_g$ be generators for $\Gamma_g$ as in \eqref{eqn:Gamma_g-presentation}.
	Choose respective lifts $\h{\rho}(a_i) \in G_d$ of $\rho(a_i)$ and $\h{\rho}(b_i) \in G_d$ of $\rho(b_i)$.
	
	We next describe deck transformations that will allow us to fix the component $\E_0^d$.
	To this end, recall from \S\,\ref{ss:theta-signs-decks} that, with $G_d$ in place of $G$, there is a canonical anti-isomorphism $\psi_\theta: \pi_0(P_d) \to \Deck(p_\theta^d)$ that identifies $\Deck(p_\theta^{d})$ with $\pi_0(P_{d})$.
	By Lem.~\ref{lem:init-agreement-M} and the definition of $\MT^\rho(G_d)$, for $i = 1, ..., g$ there is an $\ell_\theta^{d}(\h{\rho}(a_i)) \in \MT^\rho(G_{d})$ that is a valid choice of $\theta$-sign of $\h{\rho}(a_i)$ such that $$\ell_\theta^{d}(\h{\rho}(a_i))\cdot ((p_\theta^d)^{-1}(x_0) \cap \E_0^d) \subset \h{\rho}(a_i)\cdot \E_0^d.$$
	By Remark \ref{rem:swap-to-Deck-gen} for $G_d$ instead of~$G$, there is an element $\overline{\wp}_{a_i} \in \pi_0(P_{d})$ conjugate to $\ell_\theta^{d}(\h{\rho}(a_i))$ such that $\h{x}_0^d \overline{\wp}_{a_i} \in  \h{\rho}(a_i)\cdot \E_0^d$, and hence $\E_0^d \cdot \overline{\wp}_{a_i} = \h{\rho}(a_i)\cdot \E_0^d$.
	Because $\MT^\rho(G_{d})$ is a normal subgroup of $\pi_0(P_{d})$ by orbital tameness and Lem.~\ref{lem:orb-tame-basics}.(\ref{claim:orb-tame-normal-signs}), we in fact have $\overline{\wp}_{a_i} \in \MT^\rho(G_{d})$.
	Then putting $\wp_{a_i} = \overline{\wp}_{a_i}^{-1}$, we have $\h{\rho}(a_i) \cdot \E_{0}^d \cdot \wp_{a_i} = \E_0^d$.
	Note that this expression is well-defined because the left action of $G_d$ on $\FT^\Or(G_d)$ commutes with the right action of $\pi_0(P_d)$ (\S\,\ref{ss:theta-signs-decks}).
	Define $\wp_{b_i}$ similarly so that, in particular, $\h{\rho}(b_i)\cdot \E_0^d \cdot \wp_{b_i} = \E_0^d$.
	We shall use the deck transformations $\psi_\theta(\wp_{a_i}), \psi_\theta(\wp_{b_i})$.
		
	Now, $\prod_{i=1}^g [ \psi_\theta(\wp_{a_i}) \h{\rho}(a_i),\psi_\theta(\wp_{b_i}) \h{\rho}(b_i)] \in \mathrm{Homeo}(\FT^\Or(G_d))$ lifts the identity on $\FT(G)$ and so is an element of $\Deck(p_\theta^{d})$.
	Note here that the maps $\psi_\theta(\wp_{a_i})\h{\rho}(a_i)$ and $\psi_\theta(\wp_{b_i})\h{\rho}(b_i)$ are in $\mathrm{Homeo}(\FT^\Or(G_d))$, and no longer in $\rho_{d}(\Gamma_d)$.
	
	Furthermore, as $\prod_{i=1}^g [ \psi_\theta(\wp_{a_i}) \h{\rho}(a_i),\psi_\theta(\wp_{b_i}) \h{\rho}(b_i)]$ lifts the identity on $\Lambda_\rho$, it acts as an element of $\langle [\xi] \rangle$ on $\E_0^d$.
	Because each term in the product fixes $\E_0^d$ setwise and lifts the corresponding group element's action on $\Lambda_\rho$, we see that $\prod_{i=1}^g [ \psi_\theta(\wp_{a_i}) \h{\rho}(a_i),\psi_\theta(\wp_{b_i}) \h{\rho}(b_i)] = [\xi]^{2g-2}$ as an element of $J_\theta(d)$ by classical facts on Gromov boundaries of surface groups (\eg~\cite{goldman1988components}).
	
	Note furthermore, as discussed in \S\,\ref{ss:theta-signs-decks}, the actions of $G_{d}$ and $\Deck(p_\theta^d)$ on $\FT^\Or(G_{d})$ commute.
So the deck transformations $\psi_\theta(\wp_{a_i})$ and $\psi_\theta(\wp_{b_i})$ commute with all of the group elements $\h{\rho}(a_i)$ and $\h{\rho}(b_i)$ ($i = 1, \dots, g$).
So,
	\begin{align}
		[\xi]^{2g-2} = \prod_{i=1}^g [ \psi_\theta(\wp_{a_i}) \h{\rho}(a_i),\psi_\theta(\wp_{b_i}) \h{\rho}(b_i)] =  \left( \prod_{i=1}^g [\psi_\theta(\wp_{a_i}), \psi_\theta(\wp_{b_i})] \right)	\left(\prod_{i=1}^g [\h{\rho}(a_i),\h{\rho}(b_i)] \right).\label{eq:hom-interacting-equality}
	\end{align}
	Note that in \eqref{eq:hom-interacting-equality}, both terms on the right-hand side are elements of $J_\theta < \mathrm{Homeo}(\FT^\Or(G_d))$, and so the right-most term is $j_{\theta,d}(\chi_d(\rho))$.
	Each component on the right-hand side preserves $\E_0^d$ by the hypothesis of homotopic interaction.
	
	The claim now follows from showing that  $\prod_{i=1}^g [\psi_\theta(\wp_{a_i}), \psi_\theta(\wp_{b_i})] = \sgn_{d}(\rho)$.
	Since both are deck transformations of the connected space $\FT^\Or(G_d)$, it suffices to show that $\prod_{i=1}^g [\psi_\theta(\wp_{a_i}), \psi_\theta(\wp_{b_i})] \cdot \h{x}_0^d = \sgn_d(\rho) \cdot \h{x}_0^d$ for the distinguished base-point $\h{x}_0^d = e P_d^0$.
	
	Let us make a few observations towards this end.
	By construction of $\psi_\theta$ (see Rmk.~\ref{rmk:anti-iso}), we have
	$$\prod_{i=1}^g [\psi_\theta(\wp_{a_i}), \psi_\theta(\wp_{b_i})] \cdot \h{x}_0^d = e P_d^0 [\wp_{b_g}^{-1}, \wp_{a_g}^{-1}] \cdots [\wp_{b_1}^{-1}, \wp_{a_1}^{-1}].$$
	First note that $\wp_{a_i}$ is conjugate to $\ell_{\theta}^{d}(\h{\rho}(a_i))^{-1}$ in $\pi_0(P_{d})$, and so $\wp_{a_i}^{-1}$ is conjugate to $\ell_{\theta}^d(\h{\rho}(a_i))$ in $\pi_0(P_d)$.
	As $\pi_0(P)$ is abelian (from $\theta$-tameness of $G$), we must have that $\wp_{a_i}^{-1} = c_i \ell_{\theta}^{d}(\h{\rho}(a_i))$ with $c_i \in \varpi^{-1}_{d}(e)$.
	Similarly, $\wp_{b_i}^{-1} = c_i' \ell_\theta^d(\h{\rho}(b_i))$ with $c_i' \in \varpi^{-1}_d(e)$.
	Because $\varpi^{-1}_d(e)$ is central in $\pi_0(P_d)$, we then have $[\wp_{b_i}^{-1},\wp_{a_i}^{-1}] = [\ell_\theta^d(\h{\rho}(b_i)), \ell_\theta^d(\h{\rho}(a_i))]$ for all $i = 1, ..., g$.
	
	Since $C_\theta(G)$ has order at most $2$ (by Lem.~\ref{lem:commutator-subgroup}), every element of $C_\theta(G)$ is equal to its own inverse.
	So $[\ell_\theta^d(\h{\rho}(b_i)), \ell_\theta^d(\h{\rho}(a_i))] = [\ell_\theta^d(\h{\rho}(a_i)), \ell_\theta^d(\h{\rho}(b_i))]$ for all $i = 1,..., g$.
	Furthermore, the commutators $[\ell_\theta^d(\h{\rho}(a_i)), \ell_\theta^d(\h{\rho}(b_i))]$ for $i=1,...,g$ are elements of $C_\theta(G)$ and so commute with each other.
	Putting this together, and using that $\sgn_\theta^d(\rho)$ is central in $\MT(G_d) = \pi_0(P_d)$ (Lem.~\ref{lem:sign-classes}) to change sides in the last step,
	\begin{align*}
		\prod_{i=1}^g [\psi_\theta(\wp_{a_i}), \psi_\theta(\wp_{b_i})] \cdot \h{x}_0^d &= \h{x}_0^d \cdot [\ell_\theta^d(\h{\rho}(a_g)), \ell_\theta^d(\h{\rho}(b_g))] \cdots [\ell_\theta^d(\h{\rho}(a_1)), \ell_\theta^d(\h{\rho}(b_1))] \\
		&= \h{x}_0^d \cdot [\ell_\theta^d(\h{\rho}(a_1)), \ell_\theta^d(\h{\rho}(b_1))] \cdots [\ell_\theta^d(\h{\rho}(a_g)), \ell_\theta^d(\h{\rho}(b_g))] \\ 
		&= \h{x}_0^d \cdot \sgn_\theta^d(\rho)  \\		
		&= \sgn_\theta^{d}(\rho) \cdot \h{x}_0^d.\end{align*}
	This completes the proof. $\qed$
\end{proof}

\subsection{General coverings}\label{ss:orb-tame-main}

In this subsection, we prove Theorem~\ref{thm:main} for orbitally tame Anosov representations. 

\begin{proof}[Proof of Theorem~\ref{thm:orb-tame-main}]
	Suppose $G$ is simple with trivial center and $\rho$ is $\theta$-orbitally tame.
	Our strategy is to break the covering $G_\theta \to G$ into a sequence
	$$G_\theta \longrightarrow G_H \longrightarrow G_{H'} \longrightarrow G$$
	of intermediate covers, where $H = j_\theta^{-1}(C_\theta(G))$ and $H' = j_\theta^{-1}(\langle [\xi]^{k(\rho)}, C_\theta(G) \rangle)$, so that only the final covering may have nontrivial characteristic invariant.
	We then repeatedly apply Cor.~\ref{cor:lifts-if-abelian-G} and Prop.~\ref{prop:cyclic-interacting-lifting} to show that $\rho$ lifts until the final covering, where we determine $j_\theta(\chi(\rho))$.
	In climbing the tower of coverings ending at $G_\theta$, it is necessary to examine a number of cases on how $\langle [\xi] \rangle$ interacts with $J_\theta$.
	
	We shall use throughout the proof when applying Prop.~\ref{prop:cyclic-interacting-lifting} that $\sgn_\theta(\rho) = \sgn_\theta(\rho)^{-1}$ because $\sgn_\theta(\rho)$ belongs to $C_\theta(G)$, which has order at most $2$ (Lemma~\ref{lem:commutator-subgroup}).
	By hypothesis, the requirement of orbital tameness in Cor.~\ref{cor:lifts-if-abelian-G} and Prop.~\ref{prop:cyclic-interacting-lifting} is satisfied in all of their uses below.
	
	\medskip
	
	\noindent \textbf{Step 1: $\rho$ lifts to $G_{H'}$.}
	By construction, $H' = j_\theta^{-1}(\langle [\xi]^{k(\rho)}, C_\theta(G) \rangle)$ is homotopically non-interacting for~$\rho$ (Def.~\ref{def:non-interacting-subgroup}).
	We next claim that $G_{H'}$ is $\theta$-tame (\ie~$\MT(G_{H'})$ is abelian).
Indeed, $\MT(G_{H'}) \cong \pi_0(P_{H'}) \cong \pi_1(G/P)/j_\theta(H')$ (see \S\,\ref{ss:signs} and \S\,\ref{ss:coverings-flags}) and $j_\theta(H')$ contains the commutator subgroup $C_\theta(G)$ of $\pi_1(G/P)$ by construction.
	Therefore $\sgn_{H'}(\rho)$ is trivial (see \S\,\ref{ss:sign-class}), and so $\chi_{H'}(\rho)$ is trivial by Cor.~\ref{cor:lifts-if-abelian-G}, \ie~$\rho$ lifts to a representation from $\Gamma_g$ to $G_{H'}$, which we still denote by~$\rho$.
	
	\medskip
	
	\noindent \textbf{Step 2: $\rho$ lifts to $G_\theta$ if $J_\theta$ contains a $\Zf$-subgroup.}
	Suppose $J_\theta$ contains a $\Zf$-subgroup.
	Then $C_\theta(G) = \{e\}$ by Lem.~\ref{lem:commutator-subgroup}, hence $H_\theta = H$.
	If $H = H'$, then we conclude by Step~1.
	There are two remaining cases to consider here.
	First, if $[\xi]$ has order $2$ and $[\xi] \in J_\theta$, then $\langle [\xi]^{k(\rho)}, C_\theta(G) \rangle \cong \Zf /2\Zf$ and $H'$ is homotopically adapted to $\rho : \Gamma_g\to G_{H'}$; furthermore, $H_\theta = H(2)$ in the notation of \S\,\ref{ss:interacting-lifting-split} for $G_{H'}$ instead of~$G$.
	So Prop.~\ref{prop:cyclic-interacting-lifting} shows $j_\theta(\chi(\rho)) = [\xi]^{2g-2} = e$ and (\ref{eq:main-formula}) holds in this case.
	Second, if $[\xi]$ has infinite order, then $H' \cong \Zf$ is generated by $[\xi]$ and is homotopically adapted to $\rho : \Gamma_g\to G_{H'}$, and $J_\theta = H(\infty)$ in the notation of \S\,\ref{ss:interacting-lifting-split} for $G_{H'}$ instead of~$G$.
	By Prop.~\ref{prop:cyclic-interacting-lifting} we have $j_\theta(\chi(\rho)) = \sgn_\theta(\rho) [\xi]^{2g-2}$, so (\ref{eq:main-formula}) holds in this case.

	\medskip
	
	\noindent \textbf{Step 3: $\rho$ lifts to $G_H$ if $J_\theta$ contains no $\Zf$-subgroups.}
	Suppose $J_\theta$ contains no $\Zf$-subgroups.
	By Rmk.~\ref{rem:squares-in-J}, we have $[\xi]^2 \in J_\theta$, hence $k(\rho) \in \{1,2\}$.
	If $[\xi]^{k(\rho)} \in C_\theta(G)$, then $H = H'$, and we conclude by Step~1.
	So we now assume $[\xi]^{k(\rho)} \notin C_\theta(G)$, which implies $k(\rho) = 1$ and $[\xi] \notin C_\theta(G)$.
	
	We first claim that $H'$ is homotopically adapted to $\rho : \Gamma_g \to G_{H'}$ (Def.~\ref{def:interacting-subgroup}).
	Indeed, in this setting,
	\begin{enumerate}
	  \item either $[\xi]^2 = c$ is a nontrivial element of $C_\theta(G)$, in which case $C_\theta(G) \cong \Zf/2\Zf$ by Lem.~\ref{lem:commutator-subgroup} and $J_\theta(H') = j_\theta(H') = \langle [\xi] \rangle \cong \Zf/4\Zf$,
	  \item or $[\xi]^2 = e$, in which case $j_\theta(H') = \langle [\xi] \rangle \times C_\theta(G)$.
	\end{enumerate}
	In both cases, $H'$ is homotopically adapted to $\rho : \Gamma_g \to G_{H'}$ and $H = H(2)$ in the notation of \S\,\ref{ss:interacting-lifting-split} for $G_{H'}$ instead of~$G$.
	
	As in Step (1), because $C_\theta(G) < j_\theta(H)$, the group $G_H$ is $\theta$-tame and so $\sgn_H(\rho) = e$.
	So by Prop.~\ref{prop:cyclic-interacting-lifting},
	\begin{align}
		j_{\theta}^H(\chi_H(\rho)) = [\xi]^{2g-2} = ([\xi]^2)^{g-1}, \label{eq:lifts-to-centralizer}
	\end{align}
	where $j_{\theta}^H : \pi_1(G_H) \to \Deck(p_\theta^H)$ is the visibility homomorphism for~$G_H$.
	Furthermore, because $\rho$ lifts to $G_{H'}$ and $H$ is homotopically interacting for $\rho$, (\ref{eq:lifts-to-centralizer}) determines $\chi_H(\rho)$.
	Note that $[\xi]^2 \in C_\theta(G)$ by Lem.~\ref{lem:commutator-subgroup}; because $j_\theta^{-1}(C_\theta(G)) < H$, the image of $[\xi]^2$ in $\Deck(p_\theta^H) \cong \pi_1(G/P)/j_\theta(H)$ is trivial and it follows that $\chi_H(\rho) = e$ as an element of $Z(G_H)$.
	So $\rho$ lifts to $G_H$.
	
	\medskip
	
	\noindent \textbf{Step 4: obstruction to $\rho$ lifting to $G_\theta$ if $J_\theta$ contains no $\Zf$-subgroups.}
	Suppose again that $J_\theta$ contains no $\Zf$-subgroups.
	Recall from Lem.~\ref{lem:commutator-subgroup} that $C_\theta(G)$ has order $\leq 2$.
	If $C_\theta(G) = \{e\}$, then $H_\theta = H$ and we conclude by Step~3.
	So we now assume that $C_\theta(G) = \langle c \rangle \cong \Zf/2\Zf$.
	If $\langle \xi \rangle \cap C_\theta(G) =\{e\}$, then $H_\theta$ is homotopically non-interacting as a subgroup of $\pi_1(G_H)$, and so by Cor.~\ref{cor:lifts-if-abelian-G} we have $j_\theta(\chi(\rho)) = \sgn_\theta(\rho)$.
	Since $\langle \xi \rangle \cap C_\theta(G) =\{e\}$, we must have that $[\xi]^2 = e$ and hence $[\xi]^{2g-2} = e$.
	So \eqref{eq:main-formula} holds in this case.
	On the other hand, if $\langle \xi \rangle \cap C_\theta(G) \neq \{e\}$, then $H_\theta$ is homotopically interacting and Prop.~\ref{prop:cyclic-interacting-lifting} shows that $j_\theta(\chi(\rho)) = \sgn_\theta(\rho) [\xi]^{2g-2}$, and \eqref{eq:main-formula} holds in this case. $\qed$
\end{proof}

\section{Reminders: representations of real semisimple Lie algebras}\label{ss:fundamental-weight-reps}

In this section, we set up some notation and collect some preliminary results in Lie theory, which will be used the following sections \ref{s:general-constraints-curves-signs} and~\ref{s:orb-tameness-group-by-group} to constrain the homotopy types $[\xi]$ of limit curves and the $\theta$-signs of Anosov representations, and prove the Orbital Tameness Theorem \ref{thm:orbital-tameness}.

We begin by setting notation and recalling some properties of real Lie algebras and their representations in \S\,\ref{sss:lie-notation-v2}.
In \S\,\ref{sss:proximal-reps}, we then describe (Lem.~\ref{lem:prox-facts}) certain representations of real Lie algebras that we call \textit{fundamental proximal representations} (Def.~\ref{def:fund-prox-reps}).
These representations and their properties will be used often in the following sections.

Throughout this section, we fix a connected semisimple real Lie group $G$ with Lie algebra $\mathfrak{g}$, and adopt the notation of \S\ref{s:reminders}.

\subsection{Real Lie algebras}\label{sss:lie-notation-v2}

In this subsection, we recall and set notation for Satake diagrams, $\sll_2$-triples, and representations of real Lie groups and Lie algebras.

\subsubsection{Real forms and Satake diagrams}

Let us begin by recalling some basic structure of semisimple real Lie algebras, following \cite[Ch. IX, \S F]{helgason1978differential}.
For $\mathfrak{g}$ a semisimple real lie algebra with Cartan involution $\vartheta$, let $\mathfrak{g}^\Cf$ be the complexification of $\mathfrak{g}$.
Let $\mathfrak{h}$ be a Cartan subalgebra of $\mathfrak{g}^\Cf$ that contains $\mathfrak{a}$, let $\Sigma_\Cf$ be the root system of $\mathfrak{g}^\Cf$, and pick a collection $\Delta_\Cf$ of simple roots.
We adopt the notation that $\vartheta^s$ is a Cartan involution associated to the split real form of $\mathfrak{g}^\Cf$.

Restricting to the Cartan subspace $\mathfrak{a}$ of $\mathfrak{h}$ gives a map from $\mathfrak{h}^* \to \mathfrak{a}^*$, which we denote by $\alpha \mapsto \bar{\alpha}$.
Denote by $\Delta_0$ the collection of $\alpha \in \Delta_\Cf$ so that $\bar{\alpha} = 0$, and let $\Delta$ be the set of nonzero elements of $\mathfrak{a}^*$ obtained by restricting $\alpha \in \Delta$.
Then $\Delta$ is a choice of simple roots for the restricted root system $\Sigma$ of $\mathfrak{g}$.

The data here is summarized by the \textit{Satake diagram} of $\mathfrak{g}$, which is obtained by decorating the Dynkin diagram of $\mathfrak{g}^\Cf$ as follows:
\begin{enumerate}
	\item Color every vertex in $\Delta_0$ black, and color all vericies in $\Delta_\Cf - \Delta_0$ white,
	\item If $\alpha, \beta \in \Delta_\Cf - \Delta_0$ have $\bar{\alpha} = \bar{\beta}$, then draw a curved arrow between $\alpha$ and $\beta$.
\end{enumerate}

Real semisimple Lie algebras are classified up to isomorphism by their Satake diagrams.
A list of them, together with many of the corresponding Lie algebras' properties, can be found in \cite[Table VI]{helgason1978differential}.

\begin{examples}
	Let $\mathfrak{g}^\Cf$ be a complex simple Lie algebra.
	Then the Satake diagram of the split real form $\mathfrak{g}^s$ of $\mathfrak{g}$ is the Dynkin diagram of $\mathfrak{g}^\Cf$ with all white verticies and the Satake diagram of the compact real form $\mathfrak{g}^k$ of $\mathfrak{g}^\Cf$ is the Dynkin diagram of $\mathfrak{g}^\Cf$ with all black verticies.
	
	Viewing $\mathfrak{g}^\Cf$ as a real Lie algebra by restriction of coefficients, the corresponding Satake diagram of $\mathfrak{g}^\Cf$ consists of two copies of the Dynkin diagram of $\mathfrak{g}^\Cf$, with arrows drawn between each of the corresponding verticies.
\end{examples}

\subsubsection{$\mathfrak{sl}_2$-triples} \label{sss:sl2-triples}
We recall that an $\mathfrak{sl}_2$-triple in a Lie algebra $\mathfrak{g}$ is a triple $(E, H, F)$ satisfying the relations of the standard generators of $\mathfrak{sl}(2,\Rf)$, i.e.~$[H,E] = 2E, [H,F] = -2F$ and $[E, F] = H$.
Such a triple spans a subalgebra of $\mathfrak{g}$ that is isomorphic to $\mathfrak{sl}(2,\Rf)$.

Given a root $\alpha \in \Delta,$ recall that the \textit{coroot} $H_\alpha \in \mathfrak{a}$ of $\alpha$ is the element of $\mathfrak{a}$ dual to $2 \alpha/\langle \alpha, \alpha \rangle$ under the identification $\mathfrak{a} \cong \mathfrak{a}^*$ induced by the Killing form.
Then if $E_\alpha \in \mathfrak{g}_\alpha - \{0\}$, there is an element $F_\alpha \in \mathfrak{g}_{-\alpha} - \{0\}$ so that $\{E_\alpha, H_\alpha, F_\alpha\}$ is an $\sll_2$-triple. 
When $\dim(\mathfrak{g}_\alpha) = 1$, we introduce the notation that $\mathfrak{s}_\alpha$ is $\mathfrak{g}_\alpha \oplus \mathfrak{g}_{-\alpha} \oplus \Rf\{H_\alpha\}$.
In particular, $\mathfrak{s}_\alpha$ is the span of any such $\sll_2$-triple.

Note that when $\dim(\mathfrak{g}_\alpha) = 1$, then $\vartheta(\mathfrak{g}_\alpha) = \mathfrak{g}_{-\alpha}$, and $E_\alpha \in \mathfrak{g}_\alpha$ can be chosen so that $\{E_\alpha, E_\alpha, -\vartheta(E_\alpha)\}$ is an $\sll_2$-triple.
This choice is unique up to negation.
The path $\gamma_\alpha$ in the dicussion of $\pi_1(G/P_\alpha)$ in \S\,\ref{sss:fund-group-flags-v2} is given, after reparameterization, by $\gamma_\alpha(s) = \exp(s \pi ( E_\alpha + \vartheta(E_\alpha)))$ for $0 \leq s \leq 1$ \cite{wiggerman1998fundamental}.

\subsubsection{Weights and representations of real Lie algebras}

We next discuss weight lattices and representations of real Lie algebras.

Recall that the \textit{weight lattice} of the root system $\Sigma$ is the collection $P_w$ of $\omega \in \mathfrak{a}^*$ so that $2\langle \omega, \alpha \rangle/\langle \alpha , \alpha \rangle \in \Zf$ for all $\alpha \in \Sigma$.
A weight $\omega \in P_w$ is said to be \textit{dominant} if $\langle \omega, \alpha\rangle \geq 0$ for all simple roots $\alpha \in \Delta$.
For $\alpha \in \Delta$, the \textit{fundamental weight} $\omega_\alpha$ associated to $\alpha$ is defined by the condition $$ 2\frac{\langle \omega_\alpha, \beta \rangle}{\langle \beta , \beta \rangle} =  \begin{cases}
	1 & \beta = \alpha \\
	0 & \beta \neq \alpha
\end{cases}, \qquad (\beta \in \Delta).$$ 

Write the partial order on $P_w$ induced by $\Delta$ as $\prec$, so that $\omega \prec \omega'$ if $\omega' - \omega = \sum_{\alpha \in \Delta} n_\alpha \alpha$ for some $n_\alpha \geq 0$ ($\alpha \in \Delta$) that are not all $0$.
For $\alpha \in \Delta$, let $\omega_\alpha$ denote the corresponding fundamental dominant weight, and let $\sigma_\alpha \in W$ be the reflection $\beta \mapsto \beta - 2 \langle \beta, \alpha \rangle / \langle \alpha, \alpha \rangle$.
For a representation $V$ of $\mathfrak{g}$ and a weight $\omega$ of $V$, we write the $\omega$-weight space by $V^\omega$.

For a dominant integral weight $\omega$ of $\Sigma_\Cf$, let $V(\omega)$ denote the corresponding highest weight module for $\mathfrak{g}^\mathbb{C}$.
Let $\iota(x) = -w_0(x)$ be the opposition involution, where $w_0$ is the longest element of the restricted Weyl group $W$. 

Let $\mathfrak{n} = \mathrm{Lie}(N)$ in the Iwasawa decomposition $G = KAN$.
For an irreducible representation $\mathfrak{r}: \mathfrak{g}\to \sll_n(\Rf)$, let us write $\dim(V^\mathfrak{n})$ the subspace annihilated by $\mathfrak{n}$.
Recall that $\mathfrak{r}$ is \textit{proximal} if $\dim V^{\mathfrak{n}} = 1$ \cite{benoist2000automorphismes}.
Integrating a representation $\mathfrak{r}:\mathfrak{g}\to\mathfrak{sl}_n(V(\omega))$ gives a representation $\widetilde{\tau}: \widetilde{G} \to \CSL(n,\Rf)$ from the universal cover of $G$ to $\CSL(n,\Rf)$.
We note that when $\mathfrak{r}$ is proximal and irreducible, it follows from the real Schur lemma that $\widetilde{\tau}(Z(\widetilde{G})) \subset  Z(\CSL(n,\Rf)).$ 
So $\widetilde{\tau}$ induces a representation $\tau: \Ad_{\widetilde{G}}(\widetilde{G}) \to \mathrm{PSL}_n(\Rf)$.

\subsection{Fundamental proximal representations}\label{sss:proximal-reps}

We shall deduce results for general $G$ from the case of $\PSL(n,\Rf)$ using representations whose highest restricted weight is the fundamental weight $\omega_\alpha$ corresponding to roots $\alpha \in \Delta$ of multiplicity $1$.
Lem.~\ref{lem:prox-facts} gives their relevant properties.

\begin{rmk}
	In the case of $G = \PSL(n,\Rf)$, the representations we use are the exterior product representations $\wedge^k : \PSL(\Rf^n) \to \PSL(\Lambda^k \Rf^n)$, and the facts we establish are simple to see directly.
\end{rmk}

\begin{lem}\label{lem:prox-facts}
	Let $\alpha \in \Delta$ be a simple restricted root of multiplicity $1$. Then the unique $\beta \in \Delta_\Cf$ so that $\bar{\beta} = \alpha$ satisfies: 
	
	\begin{enumerate}
		\item \label{claim:prox-simple} $\beta$ is simple,
		\item \label{claim:prox-restriction} The fundamental weight $\omega_\beta$ restricts to the fundamental weight $\omega_\alpha$,
		\item \label{claim:prox-type-I} The representation $V(\omega_\beta)$ of $\mathfrak{g}^\Cf$ is defined over $\Rf$ and is the complexification of a representation $V(\omega_\alpha)$ of $\mathfrak{g}$ of highest weight $\omega_\alpha$,
		\item \label{claim:prox-prox} The representation $V(\omega_\alpha)$ is proximal,
		\item \label{claim:prox-dim-two} If $x^+ \in V^{\omega_\alpha} -\{0\},$ then the irreducible representation $W_\alpha$ of $\mathfrak{s}_\alpha$ generated by $x^+$ has dimension $2$.
	\end{enumerate}
\end{lem}

\begin{proof}
	(\ref{claim:prox-simple}). To see that $\beta$ is simple, suppose that $\beta = \beta' + \beta''$ with $\beta', \beta'' \in \Sigma^+$.
	Then either $\beta'|_{\mathfrak{a}}$ and $\beta''|_{\mathfrak{a}}$ are nonzero or without loss of generality $\beta'|_{\mathfrak{\alpha}} = 0$.
	In the first case, $\alpha$ is not simple; in the second case, $\dim \mathfrak{g}_\alpha \neq 1$.
	
	(\ref{claim:prox-restriction}). For this claim, we use a number of results from Akari \cite{araki1962root}, which are surveyed by Helgason in \cite[Ch.\,IX, \S\,F]{helgason1978differential}.
	Let $\vartheta$ be the Cartan involution of $\mathfrak{g}$, which induces a map $\vartheta^*$ on $\mathfrak{h}^*$. 
	With respect to the dual forms induced by the Killing forms on $\mathfrak{h}$ and $\mathfrak{a}$, the restriction map $\mathfrak{h}^* \to \mathfrak{a}^*$ coincides with the composition of applying the orthogonal projection $q:  \alpha \mapsto \frac{1}{2} (\alpha - \vartheta^*(\alpha))$ within $\mathfrak{h}$ and then restricting to $\mathfrak{a}$ \cite[IX.F.1.(b)]{helgason1978differential}.
	This allows us to see $\mathfrak{a}^*$ as isometrically embedded inside of $\mathfrak{h}^*$.
	By \cite[IX.F.3]{helgason1978differential}, under this embedding, $\beta = \alpha$.
	
	Let us first show that $\omega_\beta \in \mathfrak{a}^*$.
	We do this showing that $\langle \omega_\beta, \gamma \rangle = 0 $ for all $\gamma$ in a basis of $\ker(q)$.
	By \cite[IX.F.7--8]{helgason1978differential}, such a basis can be chosen to consist of elements of the two forms:
	\begin{enumerate}[label=(\alph*)]
		\item $\gamma \in \Delta_0$,
		\item $\gamma + \gamma'$ with $\gamma, \gamma' \in \Delta_{\Cf}$ connected by an arrow in the Satake diagram of $\mathfrak{g}$. 
	\end{enumerate}
	One sees that because $\beta$ is not connected to any other vertex in the Satake diagram of $\mathfrak{g}$ by a curved arrow, the defining identity of $\omega_\beta$ applied with these elements implies $\omega_\beta \perp \ker(q)$. So $\omega_\beta \in \mathfrak{a}^*$.
	
	One finally verifies that $\omega_\beta = \omega_\alpha$ by checking inner products with a basis of $\mathfrak{a}^*$.
	By \cite[IX.F.3,7]{helgason1978differential}, a basis $\mathfrak{a}^*$ can be chosen to consist of elements of the following two forms:
	\begin{enumerate}[label=(\alph*)]
		\item $\gamma$ with $\gamma \in \Delta_\Cf$,
		\item $\frac{1}{2}(\gamma + \vartheta^*(\gamma))$ with $\gamma \in \Delta_{\Cf} - \{\beta\}$, and so $\vartheta^*(\gamma)=\gamma' + \sum_{\eta \in \Delta_0} n_\eta \eta$ with $\gamma' \in \Delta_\Cf -\{\beta\}$.
	\end{enumerate}
	Each of these cases follows by applying the definition of fundamental dominant weights.
	
	(\ref{claim:prox-type-I}). We first claim that restricting $V(\omega_\beta)$ to the action of $\mathfrak{g} \subset \mathfrak{g}^\Cf$ and then restricting coefficients of $V(\omega_\beta)$ to $\Rf$ gives a reducible representation $W(\omega_\beta)$ of $\mathfrak{g}$.
	
	So let $x^+_\Cf \in V^{\omega_\beta}$.
	By (\ref{claim:prox-restriction}), after restricting to $\mathfrak{g}$, we see that for all $a + m \in \mathfrak{a} \oplus \mathfrak{m}$ that $(a+m)\cdot x_0 = \omega_\alpha(a) \cdot x_\Cf^+$ and $\omega_\alpha(a) \in \Rf$.
	It follows that the irreducible $\mathfrak{g}$-representation generated by $x^+_\Cf$ does not contain $i x_\Cf^+$, and so $W(\omega_\beta)$ is reducible over $\Rf$.
	
	By a classical result of Cartan \cite{cartan1914groupes}, which is also presented as \cite[Th.\,1, p.\,65]{iwahori1959real}, this implies $V(\omega_\beta)$ is defined over $\Rf$ and that if $V(\omega_\alpha)$ is an irreducible sub-$\mathfrak{g}$-representation of $W(\omega_\beta)$, then $V(\omega_\beta)$ is the complexification of $V(\omega_\alpha)$.
	Note that $V(\omega_\alpha)$ is a real representation with highest restricted weight $q(\omega_\beta) = \omega_\alpha$ by construction and (\ref{claim:prox-restriction}).
	
	(\ref{claim:prox-prox}).
	By (\ref{claim:prox-type-I}), $V(\omega_\beta)$ is defined over $\Rf$, so Abels-Margulis-Soifer's characterization \cite[Th.\,6.3]{abelsMargulisSoifer1995semigroups} of the proximality of $V(\omega_\alpha)$ applies, and $V(\omega_\alpha)$ is proximal because $\omega_\beta$ is orthogonal to $\Delta_0$.
	
	(\ref{claim:prox-dim-two}). 
	Because $V(\omega_\beta)$ is the complexification of $V(\omega_\alpha)$, it suffices to prove the claim for the complex representation of $\mathfrak{s}_\alpha^\Cf$ generated by $x^+$, which in this case is a $\sll(2,\Cf)$-subalgebra given by $\mathfrak{g}_\beta^\Cf \oplus \mathfrak{g}_{-\beta}^\Cf \oplus \Cf\{ H_\alpha \}$.
	
	Let $\Pi(\omega_\beta)$ be the set of weights of $V(\omega_\beta)$.
	The claim is then equivalent to the maximal $\beta$-chain of weights in $\Pi(\omega_\beta)$ through $\omega_\beta$ having length $2$, \ie~$\omega_\beta - k\beta \in \Pi(\omega_\beta)$ if and only if $k \in \{0,1\}$.
	
	To see this, first note that $\omega_\beta - \beta \in \Pi(\omega_\beta)$ because $2\langle \omega_\beta, \beta \rangle/\langle \beta, \beta \rangle = 1$ and $\Pi(\omega_\beta)$ is saturated \cite[\S\,21.3, Prop.]{humphries1972introduction}.
	On the other hand, note that $\sigma_\nu (\omega_\beta) = \omega_\beta - \delta_{\beta \nu} \beta$ for $\nu \in \Delta_{\Cf}$ by the definition of fundamental dominant weights, where $\delta_{\beta \nu}$ is the Dirac $\delta$-function.
	So $\sigma_\beta (\omega_\beta - k\beta) = \omega_\beta + (k-1)\beta$ and hence $\omega_\beta \prec \sigma_\beta (\omega_\beta - k \beta)$ for $k > 1$.
	As $\Pi(\omega_\beta)$ is invariant under the Weyl group and has highest weight $\omega_\beta$, we see that $\omega_\beta - k \alpha \in \Pi(\omega_\beta)$ if and only if $k \in \{0,1\}$.
	$\qed$
\end{proof}

In order to refer concisely to the representations appearing in Lem.~\ref{lem:prox-facts}, we adopt the following terminology.

\begin{definition}\label{def:fund-prox-reps}
	Let $G$ be a connected simple real Lie group and let $\alpha \in \Delta$ have multiplicity $1$.
	Then the representations $\mathfrak{r}_\alpha : \mathfrak{g}\to \mathfrak{sl}(V(\omega_\alpha))$ and $\tau_\alpha: \Ad_G(G) \to \PSL(V(\omega_\alpha))$ of Lem.~\ref{lem:prox-facts}.(\ref{claim:prox-type-I}) are the \textit{fundamental proximal representations associated to $\alpha$}.
\end{definition}

\section{Restrictions on signs and homotopy types of limit curves} \label{s:general-constraints-curves-signs}

We now turn directly to constraining the values of $[\xi] \in \pi_1(G/P_\theta)$ and of the $\theta$-signs $\sign_\theta(\rho(\gamma))$ (Def.~\ref{def:sign}) for $P_\theta$-Anosov representations $\rho : \Gamma_g \to G$.
This section contains the portions of our proofs of these constraints that rely only on general theory.
We then apply these restrictions in \S\,\ref{s:orb-tameness-group-by-group} using the classification of simple real Lie groups through Satake diagrams.
We adopt the notation of \S\,\ref{s:reminders} throughout the section.

\subsection{Monotone projective Anosov representations}\label{ss:monotonicity}

The constraints that we find in this section rely on the following characterization of convex cocompactness in $\RP^{n-1}$ (in the sense of \cite{dancigerGueritaudKassel2024ConvexCocompact}), which comes from the study of $P_1$-Anosov representations that do not preserve convex domains.
Let $\RP^{n-1,*}$ be the projective space of the dual space $(\Rf^n)^*$.
Throughout this subsection, we view any $P_1$-Anosov representation into $\PSL_n(\Rf)$ as a $P_{\{1,n-1\}}$-Anosov representation (see \S\,\ref{ss:Anosov-reps}), and expand the entries of the limit curve $\xi : \partial \Gamma \to \F_{\{1, n-1\}}(\Rf^n)$ as $\xi = (\xi^1, \xi^{n-1}): \partial\Gamma \to \RP^{n-1} \times \RP^{n-1,*}$.

Our first goal will be to prove Prop.~\ref{prop:monotone-characterization} in the introduction.
In the process of doing so, we develop some basic structure of $P_1$-Anosov representations that do not preserve a convex domain.

To begin, there are two basic possibilities for the local geometry of limit curves of Anosov representations, as follows.

\begin{definition}\label{def:crossing}
	A continuous transverse map $\xi: \Sf^1 \to \F_{\{1,n-1\}}(\Rf^n)$ is \textit{crossing} at $x \in \Sf^1$ if for every neighborhood $U$ of $x$ and affine chart $\mathcal{A}$ for $\RP^{n-1}$ containing $x$, each connected component of $\mathcal{A}-\xi^{n-1}(x)$ contains points in $\xi^1(U)$.
	
	Otherwise, there exists a neighborhood $U$ of $x$ in $\Sf^1$ and an affine chart $\mathcal{A}$ for $\RP^{n-1}$ containing $x$ so that $\xi(U)-\{x\}$ is entirely contained in one connected component of $\mathcal{A}-\xi^{n-1}(x)$. In this case, we say $\xi$ is \textit{non-crossing} at $x \in \Sf^1$.
\end{definition}

We then define:

\begin{definition}[Danciger-N.]\label{def:monotone}
	Let $\Gamma$ be a one-ended Gromov hyperbolic group.
	A $P_1$-Anosov representation $\rho : \Gamma \to \PSL(n,\Rf)$ is \textit{monotone} if the corresponding limit map $\xi : \partial \Gamma \to \F_{\{1, n-1\}}(\Rf^n)$ is crossing for every $x \in \partial \Gamma$.
\end{definition}

Note that if there is some point $x \in \partial \Gamma$ for which $\xi$ is not crossing, then $\rho$ cannot be convex cocompact.
In particular, this shows that if $\xi$ is not crossing at some point, then a result of Zimmer \cite{zimmer2021anosov} shows that $\partial \Gamma \simeq \Sf^1$.
A modification of Zimmer's proof that montonicity of $\rho$ implies $\partial \Gamma \simeq \Sf^1$ \cite{zimmer2021anosov} gives:

\begin{lem}\label{lem:crossing-iff-monotone}
	If $\Gamma$ is a one-ended Gromov hyperbolic group and $\rho : \Gamma \to \PSL(n,\Rf)$ a $P_1$-Anosov representation, then either $\rho$ is everywhere crossing or nowhere crossing.
	Furthermore, $\rho$ is monotone if and only if $\rho$ is not convex cocompact in $\RP^{n-1}$.
\end{lem}

\begin{proof}
	Let $\xi = (\xi^1,\xi^{n-1}) : \partial\Gamma_g \to \RP^{n-1} \times \RP^{n-1,*}$ be the boundary map of~$\rho$, and let $\Lambda_\rho = \xi^1(\partial \Gamma)$.
	
	We first claim that crossing is an open property for $x \in \partial \Gamma$; the dichotomy of $\xi$ being everywhere crossing or nowhere crossing follows.
	Note that by continuity of $\xi$, for $x \in \partial \Gamma$ it suffices to check crossing at $x$ in a single affine chart.
	So take such an affine chart $\mathcal{A}$ for $x$ and a connected neighborhood $U$ of $x$ that is chosen to be small enough so that $\xi^1(U) \subset \mathcal{A}$.
	Since the Gromov boundary of any one-ended hyperbolic group $\Gamma$ is linearly connected with respect to any visual metric on $\partial \Gamma$ \cite[Prop.~4]{bonkKleiner2005quasi}, there is a smaller neighborhood $U'$ of $x$ so that all $p, q \in U'$ are connected by a path in $U$.
	Now take points $p_1, p_2 \in U'$ with $\xi^1(p_i)$ ($i=1,2$) in different connected components of $\mathcal{A} - \xi^{n-1}(x)$.
	
	Then for all $y$ in a small neighborhood $U'' \subset U'$ of $x$, the points $\xi^1(p_i)$ ($i=1,2$) are in different connected components of $\mathcal{A} - \xi^{n-1}(y)$, and there are paths from $y$ to $p_i$ ($i=1,2$) in $U'$.
	Since $\xi$ is transverse, continuous, and the images of the paths from $p_i$ $(i=1,2)$ to $y$ are connected, that $\xi$ is crossing at $y$ follows.
	This shows that $\xi$ is everywhere crossing or nowhere crossing.
	
	Since convex cocompact representations have nowhere crossing boundary maps, what remains to be shown is that if there is a point $x_0 \in \partial \Gamma$ about which $\xi$ is non-crossing, then $\rho$ preserves a properly convex domain and so is convex cocompact by \cite{dancigerGueritaudKassel2024ConvexCocompact}.
	So suppose that $\xi$ is non-crossing at $x_0$.
Then there is a neighborhood $U$ of $\xi^1(x_0)$ in $\RP^n$ so that $(\Lambda_\rho - \{\xi^1(x_0)\}) \cap U$ is entirely contained in one connected component of $U - \xi^{n-1}(x_0)$.
Note that $\Lambda_\rho- (U \cap \Lambda_\rho)$ is compact and disjoint from $\xi^{n-1}(x_0)$.
So fix a codimension-$2$ projective subspace $L \subset \xi^{n-1}$ disjoint from $\xi^1(x_0)$, and let $x_t$ be a path in the connected component $V$ of $U$ disjoint from $\Lambda_\rho$.
Then for a small  $t > 0$, the projective hyperplane $P_t = L \oplus x_t$ is disjoint from $\Lambda_\rho$.

So let $W$ be any hyperplane disjoint from $\Lambda_\rho$; these exist by above discussion.
Let $\Omega$ be the convex hull of $\Lambda_\rho$ determined by $W$.
We claim that $\Omega$ is preserved by $\rho(\Gamma)$.
To prove this, it suffices to show that $\Omega$ is the convex hull of $\Lambda_\rho$ with respect to $\rho(\gamma) W$ for all $\gamma \in \Gamma$.
Note that for any $\gamma \in \Gamma$ that $\rho(\gamma)W$ does not intersect $\Lambda_\rho$.
Now, as any hyperplane $Q$ that intersects the convex hull $CH(A)$ of a path-connected set $A$ must intersect $A$, we conclude that $\Omega$ is disjoint from $\rho(\gamma)W$, and so $\Omega$ is the convex hull of $\Lambda_\rho$ with respect to $\rho(\gamma) W$ as desired. $\qed$
\end{proof}

We now prove Prop.~\ref{prop:monotone-characterization}.

\begin{proof}[Proof of Prop.~\ref{prop:monotone-characterization}]
	As affine charts for $\RP^{n-1}$ are contractible, that $\rho$ is convex cocompact implies $\xi^1_*(\pi_1(\partial \Gamma)) = \{e\}$.
	The other implication is equivalent to monotonicity of $\rho$ implying $\xi^1_*(\pi_1(\partial \Gamma)) \neq \{e\}$.
	So suppose $\rho$ is monotone, which implies that $\partial \Gamma \simeq \Sf^1$ by \cite{zimmer2021anosov}.
	Let $x_1, x_2 \in \partial \Gamma$ and $U_1, U_2$ be the connected components of $\partial \Gamma - \{x_1, x_2\}$.
	Let $p_i \in U_i$, and let $\mathcal{A}_j$ ($j \neq i$) be affine charts for $\RP^{n-1}$ with $\xi^1(p_j) \oplus (\xi^{n-1}(x_1) \cap \xi^{n-1}(x_2))$ the hyperplane at infinity.
	By transversality, each $\xi^1(U_i)$ is contained in the closure in $\mathcal{A}_i$ of the strip between $\xi^{n-1}(x_1)$ and $\xi^{n-1}(x_2)$ containing $p_i$, which is contractible.
	So $\xi^{1}|_{U_i}$ is homotopic rel $\{x_1, x_2\}$ to the projective line segment in $\mathcal{A}_i$ between $\xi^1(x_1)$ and $\xi^1(x_2)$.
	Because $\xi$ is crossing at $x_i$, the map $\xi^1$ is homotopic rel $\{x_1, x_2\}$ to a parameterization of the projective line $\xi^1(x_1) \oplus \xi^1(x_2)$, which generates $\pi_1(\RP^{n-1})$. $\qed$
\end{proof}

One interesting consequence of Prop.~\ref{prop:monotone-characterization} is that there is a symmetry in the homotopy types of the limit curves of $P_1$-Anosov representations in $\RP^{n-1}$ and $\RP^{n-1,*}$.
We considerably generalize this observation in \S\,\ref{ss:homotopy-types-limit-curves}.

\begin{cor}[Homotopy symmetry]\label{cor:homotopy-symmetry}
	Let $\rho : \Gamma_g\to\PSL(n,\Rf)$ be a $P_1$-Anosov representation with limit curves $\xi^1 : \partial \Gamma_g \to \RP^{n-1}$ and $\xi^{n-1} : \partial\Gamma_g \to \RP^{n-1,*}$. Then
	$[\xi^1] = e \in \pi_1(\RP^{n-1})$ if and only if $[\xi^{n-1}] = e \in \pi_1(\RP^{n-1,*})$.
\end{cor}

\begin{proof}
	By \cite{dancigerGueritaudKassel2024ConvexCocompact}, a $P_1$-Anosov representation $\rho$ is convex cocompact if and only if its dual is, and so the claim follows from Prop. \ref{prop:monotone-characterization}.
	$\qed$
\end{proof}

\subsubsection{Signs of eigenvalues of Anosov representations}

We also have a similar symmetry on signs of eigenvalues of $P_1$-Anosov representations, which is considerably generalized in Prop. \ref{prop:general-sign-symmetry} below.
The following generalizes of an observation of Benoist \cite{benoist2000automorphismes}.

\begin{prop}[Sign symmetry]\label{prop:sign-symmetry}
	Let $\Gamma$ be a one-ended Gromov hyperbolic group, let $\rho : \Gamma\to G$ be a $P_1$-Anosov representation, and let $\gamma \in \Gamma$ have infinite order. Then $\lambda_1(\gamma)/\lambda_n(\gamma)$ is positive if either:
	\begin{enumerate}
		\item $\rho$ is convex cocompact in $\RP^{n-1}$,
		\item $\rho$ is monotone and $\Gamma$ acts orientation preservingly on $\partial \Gamma$.
	\end{enumerate} 
\end{prop}

We mention that Prop.~\ref{prop:sign-symmetry} is false if the hypothesis of one-endedness is omitted or if $\Gamma$ is allowed to be the fundamental group of a non-orientable surface.

\begin{proof}
	Let $\gamma \in \Gamma$, and consider $L(\gamma) = \xi^1(\gamma^+) \oplus \xi^1(\gamma^-)$ with corresponding eigenvalues $\lambda_1$ and $\lambda_n$.
	Then $\lambda_1/\lambda_n$ is positive if and only if the action of $\rho(\gamma)$ on $L(\gamma) - \{\xi^1(\gamma^+), \xi^1(\gamma^-)\}$ preserves the connected components setwise.
	
	Let $U$ be a small neighborhood of $\gamma^+$ in $\partial \Gamma$, and consider the relative position of $\xi^1(U)$ and $\xi^{n-1}(\gamma^+)$.
	If $\rho$ is non-monotone, $\xi^1(U)$ is entirely contained in one closed side of $\RP^{n-1} - \xi^{n-1}(\gamma^+)$, which obstructs $\rho(\gamma)$ nontrivially permuting the connected components of $L(\gamma) - \{\xi^1(\gamma^+), \xi^1(\gamma^-)\}$, finishing the non-monotone case.
	
	On the other hand, suppose $\rho$ is monotone and $\Gamma$ acts on $\partial \Gamma$ by orientation-preserving homeomorphisms.
	In particular, this implies Then $\partial \Gamma \cong \Sf^1$.
	 So if $U'$ is a small connected neighborhood of $\gamma^+$ that does not contain $\gamma^-$ and $U$ is a connected component of $U' - \{\gamma^+\}$ then $\xi^1(U)$ is entirely contained in one closed side of $(\RP^{n-1} - \xi^{n-1}(\gamma^+)) \cap V$ for a small neighborhood $V$ of $\xi^1(\gamma^+)$ in $\RP^{n-1}$ and $\rho(\gamma) \xi^1(U) \subset \xi^1(U)$.
	This again obstructs $\rho(\gamma)$ nontrivially permuting the connected components of $L(\gamma) - \{\xi^1(\gamma^+), \xi^1(\gamma^-)\}$, as desired. $\qed$
\end{proof}

\subsection{Restrictions on Anosov representations}\label{ss:general-restrictions}

In this subsection, we give general restrictions on the signs of group elements and homotopy types of limit curves of $P$-Anosov representations into split real Lie groups, some of which directly extend the results of \S\,\ref{ss:monotonicity}.

For the remainder of the section, we fix a Lie group $G$ with Lie algebra $\mathfrak{g}$ and a choice of simple roots $\Delta$, and additionally adopt the notation of \S\,\ref{ss:fundamental-weight-reps}.

\subsubsection{Homotopy types of limit curves}\label{ss:homotopy-types-limit-curves}  

In this subsection, we will prove the following restriction on homotopy types of limit curves of Anosov representations:

\begin{prop}\label{prop:general-homotopy-restrictions}
	Let $G$ be a simple real Lie group and let $\alpha\in \Delta.$
	Let $\rho : \Gamma_g \to G$ be $P_\alpha$-Anosov with limit curves $\xi^\alpha : \partial \Gamma_g \to G/P_\alpha$ and $\xi^{\iota(\alpha)}: \partial \Gamma_g \to G/P_{\iota(\alpha)}$.
	Then $[\xi^\alpha] = e$ in $\pi_1(G/P_\alpha)$ if and only if $[\xi^{\iota(\alpha)}] = e$ in $\pi_1(G/P_{\iota(\alpha)})$.
	
	Furthermore, if $\alpha = \iota(\alpha)$, then the class $[\xi^\alpha] \in \pi_1(G/P_\alpha)/ 2 \pi_1(G/P_\alpha)$ is trivial if and only if the fundamental proximal representation $V(\omega_\alpha)$ is orthogonal and nontrivial if and only if $V(\omega_\alpha)$ is symplectic.
\end{prop}

We use the following to reduce the claim to properties of projective Anosov representations into $\PSL(n,\Rf)$.

\begin{lem}\label{lem:split-homotopy-types-representations}
	For $\alpha \in \Delta$ of multiplicity $1$, the fundamental proximal representation $\tau_\alpha: G \to \PSL(n,\Rf)$ induces a map $G/P_\alpha \to \PP(V(\omega_\alpha))$ whose induced homomorphism on fundamental groups sends any primitive element of  $\pi_1(G/P_\alpha)$ to the nontrivial element of $\pi_1(\PP(V(\omega_\alpha))$.
\end{lem}

\begin{proof}
	There is an induced map, for instance, by \cite[Lem.~1.1]{evansRiestenberg2025transverse}.
	Let $x_0$ be the preimage of $V^{\omega_\alpha}$ in $G/P_\alpha$.
	By Fact~\ref{fact:wiggerman}, the fundamental group of $G/P_\alpha$ is generated by the curve $\gamma_\alpha(s) = \exp(s\pi(E_\alpha +\vartheta(E_\alpha))$ ($0 \leq s \leq 1$) in the notation of \S\,\ref{sss:sl2-triples}.
	Then because the $\mathfrak{s}_\alpha$-submodule of $V(\omega_\alpha)$ is isomorphic to the standard $2$-dimensional representation of $\mathfrak{sl}_2(\Rf)$ by Lem.~\ref{lem:prox-facts}.(\ref{claim:prox-dim-two}), the image of $\gamma_\alpha$ under the map $G/P_\alpha \to \RP^{n-1}$ is a homeomorphism onto an $\RP^1$ inside $\RP^{n-1}$.
	This proves the claim. $\qed$
\end{proof}
	
	We are now ready to prove Prop. \ref{prop:general-homotopy-restrictions}.
	
\begin{proof}[Proof of Prop.~\ref{prop:general-homotopy-restrictions}]
	The proof is carried out in all cases by examining $\tau_\alpha \circ \rho$, which \eg~\cite{guichardWienhard2012anosov} or \cite{kapovitchLeebPorti2018morse} implies is $P_1$-Anosov in $\PSL(V(\omega_\alpha))$.
	
	Let us first suppose that $\iota(\alpha) \neq \alpha$, and let $\tau_{\iota(\omega_\alpha)}$ be the fundamental proximal representation of $\iota(\alpha)$, identified with the dual representation of $\tau_\alpha$.
	Let $\phi : G/P_\alpha \to \PP(V(\omega_\alpha))$ and $\phi^- : G/P_{\iota(\alpha)} \to \PP(V(\omega_\alpha))$ be the induced maps.
	Write the limit curves of $\rho$ in $G/P_\alpha$ and $G/P_{\iota(\alpha)}$ as $\xi^\alpha$ and $\xi^{\iota(\alpha)}$.
	By \cite{guichardWienhard2012anosov}, the limit maps of $\tau_\alpha \circ \rho$ to $\PP(V(\omega_\alpha))$ and $\PP^*(V(\omega_\alpha))$ are $\phi \circ \xi^{\alpha}$ and $\phi^- \circ \xi^{\iota(\alpha)}$, respectively.
	By Prop. \ref{prop:monotone-characterization}, $[\phi \circ \xi^{\alpha}] \in \pi_1(\PP(V(\omega_\alpha)))$ and $[\phi^- \circ \xi^{\iota(\alpha)}] \in \pi_1(\PP^*(V(\omega_\alpha)))$ are either both trivial or both nontrivial.
	The claim in this case now follows from Lem.~\ref{lem:split-homotopy-types-representations}.
	
	Now assume $\alpha = \iota(\alpha)$.
	Then $\tau_{\alpha}$ preserves a bilinear form by \cite[\S\,7]{gueritadGuichardKasselWienhard2017Anosov}, which must be symplectic or orthogonal because $\tau_{\alpha}$ is irreducible.
	Denote by $\Lambda_\tau$ as the image of the boundary map $(\phi \circ \xi^\alpha, \phi^- \circ \xi^{\iota(\alpha)})$ in the line-hyperplane flag manifold of $V(\omega_\alpha)$.
	By \cite[Ex.\,2.1]{benoist2000automorphismes}, $\Lambda_\tau$ is $3$-by-$3$ positive if $\tau_\alpha$ is orthogonal and $3$-by-$3$ negative if $\tau_\alpha$ is symplectic.
	From \cite{benoist2000automorphismes} and the connectivity of $\partial \Gamma$, these conditions imply that $\Lambda_\tau$ is crossing if $\tau_\alpha$ is symplectic and non-crossing if $\tau_\alpha$ is orthogonal, in the sense of Def. \ref{def:crossing}.
	The claim now follows by Lem.~\ref{lem:split-homotopy-types-representations} and Cor. \ref{prop:monotone-characterization}. $\qed$
\end{proof}

We note the following corollary, in the notation of \S\,\ref{s:split-lifting}:

\begin{cor}\label{cor:opposition-limit-curves}
	Let $\rho : \Gamma_g \to G$ be a $P_\theta$-Anosov representation.
	Then $s_\theta^\rho \in \pi_1(G/P_{\theta})^{\iota}$.
\end{cor}

In applying Prop.~\ref{prop:general-homotopy-restrictions} for $\iota$-invariant restricted roots in general real simple $\mathfrak{g}$, the following observation is useful for reducing to the split case.

\begin{lem}\label{lem:reduce-to-split}
	Let $\mathfrak{g}$ be a real simple Lie algebra and let $\alpha$ be a simple restricted root of $\mathfrak{g}$ of multiplicity $1$ and so $\iota_{\mathfrak{g}}(\alpha) = \alpha$.
	Suppose also that if $\alpha^s$ is the root of $\mathfrak{g}^s$ corresponding to the unique simple root $\beta$ so $\beta|_{\mathfrak{a}} = \alpha$ and that $\iota_{\mathfrak{g}^s} (\alpha^s) = \alpha^s$.
	
	Then the representations $V(\omega_\alpha)$ of $\mathfrak{g}$ and $V(\omega_{\alpha^s})$ both preserve nondegenerate bilinear forms $b$ and $b^s$.
	Furthermore, $b$ is symplectic (\resp~orthogonal) if and only if $b^s$ is symplectic (\resp~orthogonal).
\end{lem}

\begin{proof}
	Because of \eg~\cite[\S\,7]{gueritadGuichardKasselWienhard2017Anosov}, both $\mathfrak{g}^s$ and $\mathfrak{g}$ preserve nondegenerate bilinear forms $b^s$ and $b$ on $V_s(\omega_\alpha)$ and $V(\omega_\alpha)$, respectively.
	Because of irreducibility, $b^s$ and $b$ are either symmetric or symplectic.
	
	By Lem.~\ref{lem:prox-facts}.(\ref{claim:prox-type-I}), both $V(\omega_\alpha)$ and $V_s(\omega_\alpha)$ complexify to the $\mathfrak{g}^\Cf$-module $V(\omega_\beta)$.
	So both $b^s$ and $b$ extend to complex bilinear $\mathfrak{g}^\Cf$-invariant forms $b^s_\Cf$ and $b_\Cf$ on $V(\omega_\beta)$.
	By the Schur lemma, $b^s_\Cf \in \Cf^* \{b_\Cf\}$, and so $b^s$ is symmetric if and only if $b$ is symmetric. $\qed$
\end{proof}

\subsubsection{Symmetries in the group of signs}

Let $G$ be a simple real Lie group with trivial center and $\theta \subset \Delta$.
Then $\MT(\widetilde{G})$ is canonically identified with $\pi_1(\F_\theta(G))$.
For a root $\alpha$ with multiplicity one and $\iota(\alpha) \neq \alpha$, write $S_\alpha = \pi_1(G/P_{\{\alpha, \iota(\alpha)\}})/ \langle t_\alpha t_{\iota(\alpha)}  \rangle$.
Note that $\langle t_\alpha t_{\iota(\alpha)} \rangle$ is normal and $S_\alpha$ has order $2$ as a consequence of the discussion in \S\,\ref{sss:fund-group-flags-v2}.
Write $q_\alpha : \pi_0(P_{\{\alpha, \iota(\alpha)\}}) \to S_\alpha$ as the quotient.
We write
$\pi_{\alpha}^L = q_\alpha \circ \pi_{\{\alpha, \iota(\alpha)\}}$, and view $\pi_\alpha^L$ as a map $\MT(\widetilde{G}) \to S_\alpha$.
Our constraint on signs of Anosov representations is the following.

\begin{prop}\label{prop:general-sign-symmetry}
	Let $G$ be a $\theta$-tame simple real Lie group with $\theta \subset \Delta$ and let $\alpha \in \theta$ have multiplicity $1$ and satisfy $\alpha \neq \iota(\alpha)$.
	Then $\pi_\alpha^L$ factors to a map $\MT(G) \to S_\alpha$.
	
	Suppose that $\Gamma$ is a one-ended Gromov hyperbolic group, and if $\partial \Gamma \simeq \Sf^1$ suppose further that $\Gamma$ acts orientation-preservingly on $\partial \Gamma$.
	Let $\rho$ be a $P_{\{\alpha, \iota(\alpha)\}}$-Anosov representation.
	Then for all $\gamma \in \Gamma$ of infinite order, all $\theta$-signs $\sign_\theta(\rho(\gamma))$ are contained in $\ker(\pi_\alpha^L)$.
\end{prop}

\begin{proof}
	Take the fundamental proximal representation $V(\omega_\alpha)$ of the quotient $\Ad_G(G)$ of $G$ with trivial center, and write $\theta(\alpha) = \{\alpha, \iota(\alpha)\}$.
	For $\beta \in \Delta$ of multiplicity $1$, recall the notation from \S\,\ref{sss:sl2-triples} that $\mathfrak{s}_\beta$ is the subalgebra generated by a $\mathfrak{sl}_2$-triple of the form $\{E_\beta, H_\beta, -\vartheta(E_\beta)\}$, with $H_\beta$ the coroot of $\beta$ and $E_\beta \in \mathfrak{g}_\beta$.
	By \eg~\cite{guichardWienhard2012anosov}, $\tau_\alpha \circ \rho$ is $P_1$-Anosov, there is a map $\phi_{\theta(\alpha)}: G/P_{\theta} \to \PSL(V(\omega_\alpha)) / P_{\{\alpha_1, \alpha_{n-1}\}}$ where $n = \dim(V(\omega_\alpha))$, and the limit map of $\tau_\alpha \circ \rho$ is $\phi_{\theta(\alpha)} \circ \xi$.
	Let us normalize our choice of parabolic subgroup so that the fixed-points $x^{\pm} \in G/P_{\{\alpha, \iota(\alpha)\}}$ of $L_\theta$ are in $\Lambda_\rho$.
	
	Note that the action of $\tau_\alpha(L_\theta(G))$ on the orientations of $\PP(V^{\omega_\alpha} \oplus V^{w_0(\omega_\alpha)})$ defines a homomorphism $\psi_\alpha : \MT(\widetilde{G}) \to \Zf/2\Zf$ that factors through $\MT(G)$.
	We claim that $\psi_\tau$ induces an isomorphism $S_\alpha \cong \Zf/2\Zf$, and hence $\ker(\pi_\alpha^L) = \ker(\psi_\alpha)$.
	The orientations of $\PP(V^{\omega_\alpha} \oplus V^{w_0(\omega_\alpha)})$ are invariant under $\{\pm \mathbb{1}\}$ in $\SL(V(\omega_\alpha)),$ so we may work with representatives in $\SL(V(\omega_\alpha))$ of elements of $\tau_\alpha(G)$.

	Let $W^- = \bigoplus_{\lambda \in \Pi(\omega_\alpha) - \{\omega_\alpha\}} V^{\lambda}$ and $W^{+} = \bigoplus_{\lambda \in \Pi(\omega_\alpha) - \{w_0{\omega_\alpha}\}} V^{\lambda}$.
	Then $P_\alpha = \mathrm{Stab}_G(V^{\omega_\alpha})$, $P_{\iota(\alpha)} = \mathrm{Stab}_G(W^+)$ and $P_{\iota(\alpha)}^{-} = \mathrm{Stab}_G(V^{w_0 (\omega_\alpha)})$ and $P_{\alpha}^{-} = \mathrm{Stab}_G(W^-)$.
	
	For $\beta \in \theta$, we write the element in $\MT(\widetilde{G})$ associated to $t_\beta$ as $\ell_\beta$.
	We first note that all squares of elements of $\MT(\widetilde{G})$ are contained in $\ker(\psi_\alpha)$, so it suffices to consider $\psi_\alpha(\ell_\beta)$ for $\beta \in \theta$.

	By Fact~\ref{fact:wiggerman}, $\ell_\beta = \exp(\pi (E_\beta + \vartheta(E_\beta)))$.
	We first analyze the element $\ell_\alpha$.
	We have $\tau_\alpha(\ell_\alpha) = \exp ( \pi(\mathfrak{r}_{\omega_\alpha}(E_\alpha) +  \mathfrak{r}_{\omega_\alpha}(\vartheta(E_\alpha)))).$ 
	By Lem.~\ref{lem:prox-facts}.(\ref{claim:prox-dim-two}) the $\mathfrak{s}_\alpha$-module generated by $V^{\omega_\alpha}$ has dimension $2$, and $\mathfrak{s}_\alpha \subset \mathfrak{p}_{\iota(\alpha)}^{-}$.
	It follows that $\tau_\alpha(\ell_\alpha)$ is diagonal, with restriction to $V^{\omega_\alpha}$ given by $-\mathbb{1}$ and restriction to $V^{w_0(\omega_\alpha)}$ given by $\mathbb{1}$.
	So $\ell_\alpha \notin \ker(\psi_\alpha)$.
	Similarly, $\ell_{\iota(\alpha)} \notin \ker(\psi_{\alpha})$.
	
	We next claim that $\ell_\beta$ $(\beta \notin \theta)$ has a representative that acts trivially on $V^{\omega_\alpha}$ and $V^{\omega_{\iota(\alpha)}}$; this will prove the desired claim on $\psi_\alpha$.
	For this, note that $\mathfrak{s}_\beta \subset \mathfrak{p}_{\theta(\alpha)} \cap \mathfrak{p}_{\theta(\alpha)}^{-}$, so that $\ell_\beta$ belongs to $(P_{\theta(\alpha)} \cap P_{\theta(\alpha)}^{-})^0$, so that $\tau_\alpha(\ell_\beta)$ lies in the same connected component of $P_{\{1,n-1\}}$ as $\diag(1, *,\dots, *, 1)$, and hence $\ell_\beta \in \ker(\psi_\alpha)$.
	
	This finishes the proof that $\ker(\psi_\alpha) = \ker(\pi_{\alpha}^L)$.
	As $\psi_\alpha$ factors through $\MT(G)$, this implies that $\pi_\alpha^L$ does as well and proves the first claim.
	
	Now let $\gamma \in \Gamma$.
	We claim $\sign_\theta(\rho(\gamma)) \in \ker(\psi_\alpha)$.	

	The point is that $\tau_{\omega_{\alpha}}(\rho(\gamma))$ preserves the orientation of $(\phi_{\theta(\alpha)} \circ \xi)^1(\gamma^+) \oplus (\phi_{\theta(\alpha)} \circ \xi)^1(\gamma^-)$ by Prop.~\ref{prop:sign-symmetry}.
	We now translate this into a statement on $\sign_\theta(\rho(\gamma))$.
	Because $\rho$ is $P_{\{\alpha,\iota{\alpha}\}}$-Anosov, $\rho(\gamma)$ is $\{\alpha, \iota(\alpha)\}$-proximal and as in \S\,\ref{ss:component-action} we can find a path $g_t : [0,1] \to G$ so that $g_t \rho(\gamma) g_t^{-1}$ so that:
	\begin{enumerate}
		\item $g_t \rho(\gamma) g_t^{-1}$ has transverse fixed points $x_t^{\pm} \in \FT(G)$ for all $t$,
		\item $g_0 = e$ and $g_1 \rho(\gamma) g_1^{-1} \in L_{\{\alpha, \iota(\alpha)\}}$ is $\{\alpha, \iota(\alpha)\}$-proximal.
	\end{enumerate}
	Note that we do not ask for $x_t^\pm \in \Lambda_\rho$ for all $t$, so that such a path exists without relying on facts on the connectivity of $\Lambda_\rho$.
	
	As $G$ is $\theta$-tame, $\sign_\theta(\rho(\gamma)) = [g_1 \rho(\gamma) g_1^{-1}]$ by Lem.~\ref{lem:signs}.
	By continuity, $\tau_{\omega_\rho}(g_t\rho(\gamma)g_t^{-1})$ preserves the orientation of $\PP(\phi_{\theta(\alpha)}(x_t^+)^1 \oplus \phi_{\theta(\alpha)}(x_t^-)^1)$ for all $t$.
	The statement at $t = 1$ is that $\sign_\theta(\rho(\gamma))$ preserves the orientation of $\PP(V^{\omega_\alpha} \oplus V^{w_0(\omega_\alpha)})$, which we have seen is equivalent to $\sign_\theta(\rho(\gamma)) \in \ker(\pi_\alpha^L)$. $\qed$
\end{proof}

\begin{rmk}\label{rmk:component-permutation}
	A more general formulation of the mechanism of the proof of Prop. \ref{prop:general-sign-symmetry} is that $\sign_\theta(\rho(\gamma))$ must preserve a connected component of the space $\Omega(G)$ of flags transverse to $x^\pm$ in $G/P_{\theta}$, and this constrains $\sign_\theta(\rho(\gamma))$.
	
	This more general perspective seems to yield little beyond Prop.~\ref{prop:general-sign-symmetry} without further assumptions on $\rho$.
	For one example, $\Omega(G_{2(2)})$ has $11$ connected components by \cite{rietsch1997Intersections}.
	As $11$ is odd and $\#\MG_\Delta(G_{2(2)}) = 4$, by orbit-stabilizer there is a $\MG_\Delta(G_{2(2)})$-invariant connected component of $\Omega(G_{2(2)})$.
	So arguments of this form must yield nothing in $G_{2(2)}$.
	With more effort, one sees from the analysis of \cite[\S\,2--\S\,6]{shaprioShapiroVainshtein1998skewSymmetric} that for $n \geq 3$ there is a connected component of $\Omega(\PSL(n,\Rf))$ that is invariant under exactly $\bigcap_{\alpha \neq \iota(\alpha)} \ker(\pi_{\alpha}^L)$.
	So no improvements over Prop. \ref{prop:general-sign-symmetry} are possible with this mechanism in $\PSL(n,\Rf)$.
\end{rmk}

As an immediate consequence of Prop. \ref{prop:general-sign-symmetry} and Cor. \ref{cor:opposition-limit-curves}, we have the following constraint on the group of $\theta$-signs of $\rho$, in the notation of \S\,\ref{s:split-lifting}.

\begin{cor}\label{cor:signs-general-containment}
	Let $\rho : \Gamma_g \to G$ be a $P_\theta$-Anosov representation.
	Then $\MT^\rho < \MT(G)^\iota$.
\end{cor}

\begin{proof}
	In the notation of \S\,\ref{s:split-lifting}, let $\E_0$ be the connected component of $\widetilde{\Lambda}_\theta$ containing $\widetilde{x}_0$ and let $\Orb$ be the $\rho_{H_\theta}(\Gamma_{H_\theta})$-orbit of $\E_0$.
	By Cor.~\ref{cor:opposition-limit-curves}, $\E_0 \cap \widetilde{p}_\theta^{-1}(x_0) \subset \pi_1(G/P_{\theta})^{\iota} \cdot\widetilde{x}_0$.
	So by Lem.~\ref{lem:init-agreement-M} and Prop.~\ref{prop:general-sign-symmetry}, we have $\Orb \cap \widetilde{p}_\theta^{-1}(x_0) \subset \pi_1(G/P_{\theta})^{\iota} \cdot x_0.$
	Because $\MT(G)$ acts simply transitively on $\widetilde{p}_\theta^{-1}(x_0)$, any $\ell \in \MT(G)$ so that $\ell \cdot x_0 \in\pi_1(G/P_{\theta})^{\iota} \cdot x_0 $ is in $\pi_1(G/P_{\theta})^{\iota}$.
	We conclude that $\MT^\rho < \pi_1(G/P_{\theta})^{\iota}$. $\qed$
\end{proof}

\section{Restrictions in examples and the orbital tameness theorem} \label{s:orb-tameness-group-by-group}

In this section, we combine the restrictions of \S\,\ref{s:general-constraints-curves-signs} with the classification of simple real Lie groups by Satake diagrams to obtain constraints on the signs of eigenvalues and homotopy types of limit curves that are adapted to the structure of individual $G$ and used in applying Theorem~\ref{thm:main}.
Throughout the section, we fix a connected semisimple Lie group $G$ with Lie algebra $\mathfrak{g}$ and choice $\Delta$ of simple restricted roots, and adopt the notation of \S\,\ref{s:reminders}.

In the process, we will see the following general phenomenon:

\begin{thm}[Centrality, {$\iota$}-invariance]
	Let $\rho : \Gamma_g \to G$ be a $P_\theta$-Anosov representation with limit curve $\xi : \partial\Gamma_g \to G/P_\theta$.
	Then $[\xi] \in Z(\pi_1(G/P_{\theta})^{\iota})$.
\end{thm}

\subsection{Centers and commutator subgroups}\label{ss:centers-commutators}

We begin by describing the center and commutator subgroup of $\pi_1(\F_\theta(G))$.

We note from the classification of simple Lie groups by Satake diagrams and the computation of multiplicites of roots (\eg~\cite[Ch.\,IX, \S\,F]{helgason1978differential}) that the set $\Delta^1$ of multiplicity $1$ roots are as follows.
We note that $\Delta^1$ can be uniformly characterized as the maximal set $\Theta \subset \Delta$ for which $(\mathfrak{g},\Theta)$ is positive in the sense of Guichard-Wienhard \cite{guichardWienhard2022generalizinglusztigs}:
\begin{enumerate}
	\item If $\mathfrak{g}$ is split, $\Delta^1 = \Delta$,
	\item If $\mathfrak{g}$ is non-split, noncompact, not complex, and $\Delta$ has type $B_n, C_n,$ or $F_4$ then $\Delta^1$ is empty or the collection of long roots. The cases where are $\Delta^1$ is nonempty are:
	\begin{enumerate}
		\item Type $B_n$: Satake diagrams $\text{BI}, \text{DI}_{n,p},$ ($2 \leq p \leq n-1$) ($\mathfrak{g}$ is $\mathfrak{so}(p,q)$),
		\item Type $C_n$: Satake diagrams $\text{AIII}_{2p-1,p}, \text{DIII}_{2p}, \text{EVII}$ ($\mathfrak{g}$ is Hermitian of tube type),
		\item Type $F_4$: Satake diagrams $\text{EII}, \text{EVI}, \text{EIX}$.
	\end{enumerate}
	\item Otherwise, $\Delta^1 = \emptyset$.
\end{enumerate}

In particular, in all cases $\Delta^1$ gives a connected subgraph of the Dynkin diagram $D$.
Let us define the \textit{noncommutative part} $\Delta_N$ of $\Delta^1$ as the unique maximal connected subset of the graph obtained by removing all double edges between roots in $\Delta^1$ that contains no root on the short side of a double edge.
We similarly define the \textit{commutative part} $\Delta_A$ of $\Delta^1$ to be the maximal connected subset of the graph obtained by removing all double edges from $\Delta^1$ that contains a root on the short end of a double edge.
When $\Delta_N$ has at most one element, then one sees $\pi_\theta : \pi_1(G/P_\theta) \to \prod_{\alpha \in \theta} \pi_1(G/P_\alpha)$ is an isomorphism for any $\theta \subset \Delta$.

Assume now that $\# \Delta_N \geq 2$.
As in \S\,\ref{sss:fund-group-flags-v2}, one sees from the above that when $\Delta_N\not\subset \theta$ then $t_\alpha^2 = e$ in $\pi_1(G/P_\theta)$ for all $\alpha \in \theta$ and so $\pi_\theta$ is an isomorphism.
On the other hand, when $\Delta_N \subset \theta$, it is an exercise to show that $t_\alpha^2 = t_\beta^2 \neq e$ for all $\alpha, \beta \in \Delta_N$ and $t_\alpha^2 = e$ for all $\alpha \notin \Delta_N$.
For such groups, write $c = t_\alpha^2$ for any $\alpha \in \Delta_N$, and note that $c^2 = t_\alpha^4 = e$.
Then $\{e,c\}$ is exactly the kernel of $\pi_{\Delta^1}$, and $c$ is contained in the center of $\pi_1(G/P_\theta)$.
In particular, $c$ is the only nontrivial element of the commutator subgroup of $\pi_1(G/P_\theta)$, which in the case of $\theta = \Delta^1$ gives:

\begin{lem}[Commutators]
	Let $G$ be a connected simple real Lie group with trivial center.
	\begin{enumerate}
	\item The commutator subgroup $C_\theta(G) = [\pi_1(G/P_\theta), \pi_1(G/P_\theta)]$ has order at most $2$,
	\item  $C_\theta(G)$ has order $2$ if and only if $\Delta_N \subset \theta$ and $\# \Delta_N \geq 2$, in which case $C_G^\theta = \{e, t_\alpha^2\}$ for any $\alpha \in \Delta_N$.
	\end{enumerate}
\end{lem}

Let us briefly mention some useful identities for roots in $\Delta_N$.
First, $(c t_{\alpha}) t_\alpha = t_\alpha^{-2} t_\alpha^2 = e$ and so $t_\alpha^{-1} = ct_\alpha$ for all $\alpha \in \Delta_N$.
In particular, from Fact~\ref{fact:wiggerman}, we have the commutation identity 
\begin{align}\label{eq:commutation-identity}
	t_\alpha t_\beta = c t_\beta t_\alpha \qquad (\alpha, \beta \in \Delta_N \text{ adjacent}).
\end{align}

The center $Z(\pi_1(G/P))$ of $\pi_1(G/P)$ is quite useful to us to compute.
We begin by defining $\mathcal{A}_\theta(G)$ to be the subgroup of $\pi_1(G/P_\theta)$ generated by $\pi_\theta(t_\alpha)$ for $\alpha \in \theta \cap \Delta_A$.
Then $\mathcal{A}_\theta(G)$ is contained in $Z(\pi_1(G/P_\theta))$ and isomorphic to $\prod_{\alpha \in \theta \cap \Delta_A} \pi_1(G/P_\alpha)$.
We define $\mathcal{Z}_\theta(G)$ to be the subgroup of $Z(\pi_1(G/P_\theta))$ consisting of elements that are in the subgroup generated by $\pi_\theta(t_\alpha)$ with $\alpha \in \Delta_N$.

We adopt the notation that $Z(D)$ is the center of $\pi_1(G/P_\Delta)$ for the Lie group $G$ with trivial center and with Lie algebra the split real Lie algebra $\mathfrak{g}$ with root system of type $D$, and we adopt the analogous notation $\mathcal{Z}(D)$ for the corresponding subgroup of $Z(D)$.

In addition to $\mathcal{A}_\theta$ and $c$, by taking commutators with $t_\alpha$ ($\alpha \in \Delta_N$) one sees for $S \subset \Delta_N$ that $\prod_{\alpha \in S} t_\alpha$ is in $Z(D)$ if and only if every root in $\Delta_N$ is adjacent to an even number of elements of $S$.
From this, it is an exercise to compute all $Z(\pi_1(G/P_\theta))$; the solution to this exercise is recorded in the following.
We use Bourbaki's convention for labelling roots \cite[Ch.\,VI, \S\,4]{bourbaki1968groupesAlgebresIVtoVI}.

\begin{lem}[Centers]\label{lem:centers}
	Let $G$ be a connected simple real Lie group.
	The center of $\pi_1(G/P_\theta)$ satsifies the following.
	\begin{enumerate}
		\item $Z(\pi_1(G/P_\theta)) = \mathcal{A}_\theta(G) \times \mathcal{Z}_\theta(G)$.
		\item If $\Delta_N \nsubseteq \theta$ then $\pi_1(G/P_\theta)$ is abelian.
		\item If $\mathfrak{g}$ is non-split and $\Delta^1 \neq \emptyset,$ then $\Delta^1 = \Delta_N$ and $\Delta_N$ is isomorphic to $A_n$ for some $n$.
		If $\Delta^1 \subset \theta$, the isomorphism $\Delta_* \cong A_n$ induces an isomorphism $Z(A_n) \cong Z(\pi_1(G/P_{\Delta^1}))$.
		\item For $\mathfrak{g}$ non-split with $\Delta^1 \neq \emptyset$, we have the following isomorphisms:
		\begin{enumerate}
			\item $Z(\pi_1(G/P_{\Delta^1})) \cong Z(A_{n-1})$ if $\Delta$ has type $B_{n}$,
			\item $Z(\pi_1G/P_{\Delta^1})) \cong Z(A_1) \cong \Zf$ if $\Delta$ has type $C_n$,
			\item $Z(\pi_1(G/P_{\Delta^1})) \cong Z(A_2) \cong \Zf/2\Zf$ if $\Delta$ has type $F_4$.
		\end{enumerate}
	\item For split $G$, the isomorphism types and generators of $\mathcal{Z}(D)$ are given by the following, with the Bourbaki labelling:
\begin{enumerate}
	\item $\mathcal{Z}(D) = \langle c \rangle \cong \Zf / 2\Zf$ for $D = A_{2n}, E_6, E_8, F_4$ and $G_2$,
	\item $\mathcal{Z}(D) \cong \Zf$ for $D = A_1$ or $C_n$,
	\item  $\mathcal{Z}(A_{2n+1}) = \langle c, \prod\limits_{i \text{ odd}} t_{\alpha_i} \rangle$, with $\mathcal{Z}(A_{4n-1}) \cong (\Zf/2\Zf)^2$ and $\mathcal{Z}(A_{4n+1}) \cong \Zf/4\Zf$,
	\item $\mathcal{Z}(B_n) \cong \mathcal{Z}(A_{n-1})$, induced by the map $A_{n-1} \to B_n$,
	\item $\mathcal{Z}(D_{n}) \cong \mathcal{Z}(A_{n-1}) \times \langle t_{\alpha_{n-1}}t_{\alpha_n}  \rangle$ with $Z(A_{n-1})$ factor induced by any map $A_{n-1} \to D_n$,
	\item $\mathcal{Z}(E_7) \cong \mathcal{Z}(A_5) \cong \Zf/4\Zf$, induced by the map $A_5 \to (\alpha_2, \alpha_4, \alpha_5, \alpha_6, \alpha_7) \subset E_7$.
\end{enumerate} 		
	\end{enumerate}
\end{lem}

\subsection{Limit curves of Anosov representations}

We now combine the results of \S\,\ref{s:general-constraints-curves-signs} and \S\,\ref{ss:centers-commutators} to give constraints on homotopy types of limit curves of Anosov representations.
The split real Lie groups with root systems of types $A_n$ and $E_6$ require individual treatment and there is some special structure to record in type $A_n$; we handle all other cases at once and then address these cases.

\subsubsection{Generic case}

The simple real $\mathfrak{g}$ with $\Delta^1 \neq \emptyset$ and nontrivial opposition involution are the split real forms of $A_n$ ($n \geq 2$), $D_{2n+1}$, and $E_6$, where the opposition involution is the unique order-$2$ automorphism of each Dynkin diagram.
The fundamental weights whose highest weight representations are symplectic or orthogonal are recorded for split groups by Bourbaki in \cite[Table\,1]{bourbaki1975groupesChSevenEight}.
By examining the classification of Satake diagrams (e.g.~\cite[IX.F]{helgason1978differential}), one sees every root $\alpha$ of multiplicity $1$ with $\iota(\alpha) = \alpha$ of a non-split simple real Lie group corresponds to a root $\beta$ in the Dynkin diagram of $\mathfrak{g}^s$ that is
fixed by opposition in $\mathfrak{g}^s$.
So Lem.~\ref{lem:reduce-to-split} allows us to deduce the general case from the split case.
After doing so, all of the roots of multiplicity $1$ for all real simple Lie algebras where the corresponding representation is symplectic are given by Table~\ref{table:bourbaki}.

\begin{table}	
	\begin{tabular}{ | c | c | c|  }
		\hline
		$\mathfrak{g}$ & Restricted Root System & Roots, in Bourbaki labelling \\
		\hline
		$\mathfrak{sl}(4k+2, \Rf)$ & $A_{4k+1}$ & $\alpha_{k+1}$ \\  
		\hline
		$\mathfrak{so}(p,p+1)$, $p \equiv 0,1 \pmod 4$ & $B_p$ & $\alpha_p$ \\
		\hline
		$\mathfrak{sp}(2k,\Rf)$ & $C_k$ & $\alpha_{2j+1}$ ($1 \leq 2j+1 \leq 2k$) \\
		\hline
		$\mathfrak{su}(2k+1,2k+1)$ & $C_{2k+1}$ & $\alpha_{2k+1}$ \\
		\hline
		$\mathfrak{so}^*(8k+4)$ & $C_{2k+1}$ & $\alpha_{2k+1}$ \\
		\hline
		$\mathfrak{e}_{7(-25)}$ & $C_3$ & $\alpha_3$ \\
		\hline
		$\mathfrak{so}(4k+2,4k+2)$ & $D_{4k}$ & $\alpha_{4k+2}, \alpha_{4k+1}$ \\
		\hline
		$\mathfrak{e}_{7(7)}$ & $E_7$ & $\{\alpha_2, \alpha_5, \alpha_7\}$ \\			\hline
	\end{tabular}
	\caption{An irreducible representation of a simple real Lie algebra $\mathfrak{g}$ with highest weight the fundamental dominant weight corresponding to a simple root $\alpha$ of multiplicity $1$ preserves a symplectic form if and only if it appears in this table. In this table, $k \geq1$ and $p \geq 2$. This table extends that of Bourbaki \cite[Table\,I]{bourbaki1975groupesChSevenEight} to include non-split $\mathfrak{g}$.}\label{table:bourbaki}
\end{table}

Combining this classification with Prop.~\ref{prop:general-homotopy-restrictions}, Lem.~\ref{lem:reduce-to-split}, and Lem.~\ref{lem:centers} gives the following key corollary, which is Cor.~\ref{cor:centrality} in the introduction and gives Theorem \ref{thm:homotopy-central} when combined with Cor.~\ref{cor:homotopy-type-central} and Cor.~\ref{cor:signs-general-containment}.\label{A: noting statement in introduction here}

\begin{cor}\label{cor:homotopy-type-central}
	Let $G$ be a connected simple
	real Lie group with trivial center that is not the split real form of type $A_n$ or $E_6$.
	Let $\rho: \Gamma_g \to G$ be $P_\theta$-Anosov with limit curve $\xi: \partial \Gamma_g \to G/P_\theta$. Then $[\xi] \in Z(\pi_1(G/P_\theta))$.
\end{cor}

\begin{rmk}\label{remark:remarkable}
	It would be interesting to find a more conceptual proof of Cor. \ref{cor:homotopy-type-central}.
	
	We do not immediately see why the pattern of fundamental weights with symplectic or proximal highest weight representations of $\mathfrak{g}$ should be related to the center of $Z(\pi_1(G^s/P_\Delta))$ for a split real form $G^s$ of $\mathfrak{g}^\Cf$, but Cor. \ref{cor:homotopy-type-central} seems prohibitively unlikely to happen by coincidence.
	
	To illustrate the point: for just the exceptional split groups of types $E_6, E_7, E_8, F_4,$ and $G_2$, there are $2^{21} = 2,097,152$ ways that the roots relevant to Cor.~\ref{cor:homotopy-type-central} could be labelled with symplectic or orthogonal. Only $2$ of these labellings would give Cor. \ref{cor:homotopy-type-central} for these groups, and the one that actually occurs is the unique one that works and has any symplectic representations.
\end{rmk}

\subsubsection{Type {$A_n$}}

In this case $G = \PSL(n,\Rf)$.
Here, let us write $G/P_\Delta = \F(\Rf^n)$ and $t_{\alpha_i} = t_i$.
A piece of special structure in $\PSL(2n,\Rf)$ is that the order of limit curves of Borel Anosov representations is uniquely determined.

\begin{lem}[Squares]\label{lem:limit-curve-squares}
	If $\rho : \Gamma_g \to \mathrm{PSL}(2n,\Rf)$ is Borel Anosov with limit curve $\xi$, then $[\xi]^2 = c^n$.
\end{lem}

\begin{proof}
	This is a computation based on the restrictions given by Prop.~\ref{prop:general-homotopy-restrictions}.
	
	We first note that for all $\beta \in \pi_1(\F(\Rf^n))$ that the value of $\beta^2$ is determined by $\pi_\Delta(\beta)$.
	Indeed, if $\pi_\Delta(\beta_1) = \pi_\Delta(\beta_2)$ then $\beta_2 \in \{\beta_1, c\beta_1\}$ and so $\beta_1^2 = \beta_2^2$ because $c^2 = e$.
	
	Now suppose that $n \equiv 2 \pmod{4}$.
	Then by Cor.~\ref{cor:homotopy-symmetry} and Prop.~\ref{prop:general-homotopy-restrictions}, a representative of $\pi_\Delta^{-1}(\pi_\Delta([\xi]))$ has the form (with $w$ and $\bar{w}$ possibly empty) for some $l \leq n$
	\begin{align}
		w t_{n - l}  \cdots t_{n+ l} \bar{w}  \quad w = t_{i_1}\cdots t_{i_j}, \quad \bar{w} = t_{n - i_j} \cdots t_{n-i_1} \quad (i_1 < \dots < i_j \leq n -l -2).
	\end{align}
	The symmetry of $w$ and $\bar{w}$ implies that either $w^2 = \bar{w}^2 = e$ or $w^2 = \bar{w}^2 = c$.
	Then $w$ and $\bar{w}$ commute with all other terms in the word and
	\begin{align}
		( w t_{n - l}  \cdots t_{n+ l} \bar{w})^2 = w^2 (t_{n - l}  \cdots t_{n+ l})^2 \bar{w}^2 = (t_{n - l}  \cdots t_{n + l})^2.
	\end{align}
	Now, applying the relations in given by Fact~\ref{fact:wiggerman} in $\pi_1(\F(\Rf^n))$ to the remaining term shows
	\begin{align*}
		(t_{n/2-l} \cdots t_{n/2+ l} )^2 &= t_{n/2-l} t_{n/2-l+1} t_{n/2-l} t_{n/2-l+2} \cdots t_{n/2+l-1} t_{n/2-l +1} \cdots t_{n/2+l} t_{n/2 +l-1} t_{n/2 + l} \\
		&= (t_{n/2 - (l- 1)} \cdots t_{n/2 + (l -1)})^2,
	\end{align*}
	and inducting gives $(t_{n/2-l} \cdots t_{n/2+ l} )^2 = t_{n/2}^2 = c$.
	
	Next suppose $n \equiv 0 \pmod 4$.
	Then by Cor. \ref{cor:homotopy-symmetry} and Prop.~\ref{prop:general-homotopy-restrictions} a representative of $\pi_\Delta^{-1}(\pi_\Delta([\xi]))$ has the form
	\begin{align}
		w \bar{w}  \quad w = t_{i_1}\cdots t_{i_j}, \quad \bar{w} = t_{n - i_j} \cdots t_{n-i_1} \quad (i_1 < \dots < i_j < n/2).
	\end{align}
	Because of the lack of a $t_{n/2}$ entry, $w$ and $\bar{w}$ commute.
	Because of the symmetry of $w$ and $\bar{w}$ either $w^2 = \bar{w}^2 = e$ or $w^2 = \bar{w}^2 = c$.
	In either case, $(w \bar{w})^2 = w^2 \bar{w}^2 = e$. $\qed$
\end{proof}

We shall also use that the $\iota$-invariant subgroup of $\pi_1(\F(\Rf^n))$ is abelian.

\begin{lem}\label{lem:opposition-invariant-abelian}
	$\pi_1(\F(\Rf^n))^\iota$ is abelian for all $\theta \subset \Delta$.
\end{lem}

\begin{proof}
	If $\theta \neq \Delta$ then all of $\pi_1(\PSL(n,\Rf)/P_\theta)$ is abelian by Lem.~\ref{lem:centers}, and the claim follows.
	So it suffices to check that a generating set of $\pi_1(\F(\Rf^n))^\iota$ commutes.
	We take this generating set to be $\{c\} \cup \{t_i t_{n-i}\}_{i=1, \dots, \lfloor(n-1)/2\rfloor}$ if $n -1$ is even and $\{c\} \cup \{t_{n/2}\} \cup \{t_i t_{n-i}\}_{i=1, \dots, \lfloor(n-1)/2\rfloor}$ if $n-1$ is odd.
	Using the presentation of $\pi_1(\FT(\Rf^n))$ we have:
	\begin{align*}
		(t_i t_{n-i})(t_j t_{n-j}) &= (t_j t_{n-j})(t_i t_{n-i})  &(i -j > 1), \\
		(t_i t_{n-i})(t_{i+1} t_{n-(i +1)}) &= c^2 t_{i+1} t_{n-(i+1)} t_i t_{n-i} = (t_{i+1} t_{n-(i+1)}) (t_i t_{n-i}) &(i < \lfloor (n-1)/2\rfloor), \\
		(t_{n/2}) (t_{n/2 -i} t_{n/2 + i}) &= (t_{n/2 -i} t_{n/2 + i}) (t_{n/2}) \qquad &(n \text{ even}, i > 1), \\
		(t_{n/2}) (t_{n/2-1} t_{n/2+1}) &= c^2  (t_{n/2-1} t_{n/2+1})(t_{n/2}) = (t_{n/2-1} t_{n/2+1})(t_{n/2}). & (n \text{ even). }\qed
	\end{align*}
\end{proof}

\subsubsection{Type {$E_6$}}

The split real form $E_{(6)6}$ of $E_6$ has a behavior in-between that of $A_n$ and the generic case: as in $A_n$ the opposition involution is strong enough to play a major role in verifying orbital tameness, but as in the generic case, $\pi_1(G/P_{\Delta})^\iota$ is not abelian and constraints on the projections of limit curves in $G/P_{\alpha}$ with $\alpha$ opposition-invariant play an important role.

\begin{lem}\label{lem:E6}
	Let $\rho: \Gamma_g \to E_{6(6)}$ be $P_\theta$-Anosov. Then $s_\theta^\rho$ is contained in $Z(\pi_1(E_{6(6)}/P_{\theta})^{\iota})$.
\end{lem}

\begin{proof}
	If $\theta \neq \Delta$, then $\pi_1(E_{6(6)}/P_\theta)$ is abelian by Lem.~\ref{lem:centers} and the claim follows.
	
	So assume $\theta = \Delta$.
	Let $\alpha_2 $ and $\alpha_4$ be the $\iota$-invariant roots of $E_6$.
	We first claim that the center of $\pi_1(E_{6(6)}/P_{\Delta})^\iota$ is the group $\pi_1(E_{6(6)}/P_{\Delta})_0^\iota$ consisting of the $\beta \in \pi_1(E_{6(6)}/P_{\Delta})^\iota$ that have $\pi_{\{\alpha_2, \alpha_4\}}(\beta) = e$.
	Up to modifying by $c$, a general $\beta \in \pi_1(E_{6(6)}/P_{\Delta})^\iota$ has the form $w w_0 \bar{w}$ with $w_0 \in \langle t_2, t_4\rangle$, $w$ a word in $\{t_1, t_3 \}$ and $\bar{w}$ a word in in $\{t_5, t_6\}$ so that $w = \iota \bar{w}$.
	Note that $\beta$ is in $\pi_1(E_{6(6)}/P_{\Delta})_0^\iota$ if and only if $w_0$ is trivial.
	So $\pi_1(E_{6(6)}/P_{\Delta})_0^\iota = \langle c, t_1 t_6, t_3t_5 \rangle$ and $\pi_1(E_{6(6)}/P_{\Delta})^\iota = \langle \pi_1(E_{6(6)}/P_{\Delta})^{\iota}_0, t_2, t_4 \rangle$.
	Because $\alpha_2$ is adjacent to none of $\{\alpha_1, \alpha_3, \alpha_5, \alpha_6\}$, the element $t_2$ commutes with $\pi_1(E_{6(6)}/P_{\Delta})_0^\iota.$
	The remaining identities to verify already appeared in type $A_5$ of Lem.~\ref{lem:opposition-invariant-abelian} with a different labelling and are:
	\begin{align*}
		(t_1 t_6)(t_3 t_5) = c^2 (t_3t_5) (t_1 t_6) = (t_3t_5) (t_1 t_6), \quad (t_3t_5)t_4 = c^2 t_4(t_3 t_5) = t_4 (t_3 t_5), \quad (t_1 t_6) t_4 = t_4 (t_1 t_6).
	\end{align*}
	
	Next, for $\rho : \Gamma_g \to E_6$ a $\Delta$-Anosov representation, note from Prop.~\ref{prop:general-homotopy-restrictions} and \cite[Table\,I]{bourbaki1975groupesChSevenEight} that $\pi_{\alpha_i}(s_\Delta^\rho) = e$ for $i = 2,4$, so that by Cor.~\ref{cor:opposition-limit-curves} we have $s_\Delta^\rho \in \pi_1(E_{6(6)}/P_{\Delta})_0^\iota$, and the lemma follows. $\qed$
\end{proof}

\subsection{Orbital tameness}

We now deduce from the results of the last two sections that all Anosov representations of surface groups are orbitally tame.
In the following, we also adopt the notation of \S\,\ref{s:sign-class} and \S\,\ref{s:split-lifting}.

\begin{thm}\label{thm:orbital-tameness}
	Let $G$ be a connected simple real Lie group with trivial center.
	Then any $P_{\theta}$-Anosov representation $\rho : \Gamma_g \to G$ is $\theta$-orbitally tame.
\end{thm}

\begin{proof}
	Note that if $\theta$ is not $\iota$-invariant, then by the classification of $\Theta$-positivity structures and \S \ref{ss:centers-commutators}, then $\pi_1(\FT(G))$ is abelian and $\rho$ is orbitally tame.
	
	So assume that $\theta$ is $\iota$-invariant.
	From Cor.~\ref{cor:opposition-limit-curves}, Cor.~\ref{cor:signs-general-containment}, Cor.~\ref{cor:homotopy-type-central}, Lem.~\ref{lem:opposition-invariant-abelian}, and Lem.~\ref{lem:E6}, we have  $\MT^\rho(\theta) < \pi_1(G/P_{\theta})^{\iota}$ and $s_\theta^\rho \in Z(\pi_1(G/P_{\theta})^{\iota})$.
	What is left is to show that $s_\theta^\rho  \in \MT^\rho(\widetilde{G})$.
	
	So let $\Orb$ be an orbit of the component of $\widetilde{\Lambda_\rho}$ containing a fixed lift $\widetilde{x}_0$ of a base-point $x_0$, and let $\E$ be a connected component of $\Orb$.
	We wish to show that $s_\theta^\rho \cdot (\E \cap \widetilde{p}_\theta^{-1}(x_0)) = \E \cap \widetilde{p}_\theta^{-1}(x_0)$, and hence $s_\theta^\rho \in \MT^\rho(\widetilde{G})$.
	Let $\E_0$ be the component of $\Orb$ containing $\widetilde{x}_0$, so that $s_\theta^\rho \cdot (\E_0 \cap \widetilde{p}^{-1}(x_0)) =(\E_0 \cap \widetilde{p}_\theta^{-1}(x_0)) $.
	By definition, $\MT^\rho(\widetilde{G})$ acts transitively on $\pi_0(\Orb)$, so let $\sign \in \MT^\rho(\widetilde{G})$ be such that $\sign \cdot (\E_0 \cap \widetilde{p}_\theta^{-1}(x_0)) = \E \cap \widetilde{p}_\theta^{-1}(x_0)$.
	Then $s_\theta^\rho$ and $\sign$ commute as $\sign \in \pi_1(G/P_\theta)^\iota$ and $s_\theta^\rho \in Z(\pi_1(G/P_\theta)^\iota)$, so
	\begin{align*}
		s_\theta^\rho \cdot (\E \cap \widetilde{p}_\theta^{-1}(x_0)) &= s_\theta^\rho \sign \cdot (\E_0 \cap \widetilde{p}_\theta^{-1}(x_0)) = \sign s_\theta^\rho \cdot (\E_0 \cap \widetilde{p}_\theta^{-1}(x_0)) = (\E \cap \widetilde{p}_\theta^{-1}(x_0)).
	\end{align*}
	So $\rho$ is $\theta$-orbitally tame. $\qed$
	\end{proof}
	
	With orbital tameness of Anosov representations known, Theorem~\ref{thm:main} is now a straightforward deduction from Theorem~\ref{thm:orb-tame-main}.
	
\begin{proof}[Proof of Theorem~\ref{thm:main}]
	We first consider the case where $G$ has trivial center.
	In this case, $G$ decomposes as a direct product $G \cong \prod_{i=1}^k G_i$ such that $G_i$ is simple and has trivial center.
	Make choices of positive roots $\Delta_i$ for each $G_i$, and let $\theta \subset \Delta$.
	Put $\theta_i = \theta \cap \Delta_i$. 
	Let $\rho : \Gamma_g \to G$ be $P_\theta$-Anosov with projections to factors given by $\rho_i$ ($i=1, ..., k$) and with limit curves $\xi_i$ and $\xi_i^-$.
	Then because $G$ is a direct product, the characteristic invariant satisfies $\chi(\rho) = \prod_{i=1}^k(\chi(\rho_i))$, the visibility homomorphism satisfies $j_{\theta} = \prod_{i=1}^k j_{\theta_i}$, the sign invariant satisfies $\sign_\theta(\rho) = \prod_{i=1}^{k}\sign_\theta(\rho_i)$, and the homotopy type of $\xi$ satisfies $[\xi] = \prod_{i=1}^k [\xi_i]$.
	As everything decomposes as a product and the factors $G_i$ have trivial center, this case of Theorem \ref{thm:main} follows from Theorem \ref{thm:orb-tame-main} and the Orbital Tameness Theorem \ref{thm:orb-tame-main}.

	We now deduce the general case from the case in which $G$ has trivial center.
	So let $G$ be any connected semisimple real Lie group and $\rho : \Gamma_g \to G$ be $P_\theta$-Anosov.
	Let $\Ad_G(G)$ be the unique group with trivial center covered by $G$, and let $\varpi_{\Ad}$ be the covering $G \to \Ad_G(G)$.
	Then $\varpi_{\Ad} \circ \rho$ is $P_\theta$-Anosov with the same limit curve $\xi$.
	By the case of Theorem \ref{thm:main} for $G$ with trivial center established above, $j_\theta(\chi(\varpi_{\Ad}\circ\rho))) =  \sgn_\theta(\varpi_{\Ad} \circ \rho) [\xi]^{2g-2}$.
	
	Because the lifts of $\sign_\theta(\rho(a_i))$ and $\sign_\theta(\rho(b_i))$ to $\MT(\widetilde{G})$ in Def.~\ref{def:sign-class} are valid lifts of $\sign_\theta(\varpi_{\Ad}(\rho(a_i)))$ and $\sign_\theta(\varpi_{\Ad}(\rho(b_i)))$, we have $\sgn_\theta(\rho) = \sgn_\theta(\varpi_{\Ad} \circ \rho)$.
	In the same way, since lifts $\h{\rho}(a_i)$ and $\h{\rho}(b_i)$ of $\rho(a_i)$ and $\rho(b_i)$ to $\widetilde{G}$ are also valid lifts of $\varpi_{\Ad}(\rho(a_i))$ and $\varpi_{\Ad}(\rho(b_i))$, we have $\chi(\rho) = \chi(\varpi_{\Ad} \circ \rho )$.
	So we conclude that, as desired,  \[ 
	j_\theta(\chi(\rho)) = j_\theta(\chi(\varpi_{\Ad} \circ \rho)) = \sign_\theta(\varpi_{\Ad} \circ \rho) [\xi]^{2g-2} =  \sgn_\theta(\rho) [\xi]^{2g-2}.
	\]
\end{proof}

\section{Characteristic invariant restrictions and constructions}\label{s:components}

In this section, we apply our main results on characteristic invariants of Anosov representations and deduce the remaining statements made in the introduction.
We adopt the notation of \S\,\ref{s:reminders}, \S\,\ref{s:sign-class}, and \S\,\ref{ss:fundamental-weight-reps} in the below.

\subsection{Simplifications in cases}\label{ss:restrictions-in-cases}

We first prove Theorem \ref{thm:simplifications}, recording restrictions on $\sgn_\theta(\rho)$ and $[\xi]^{2g-2}$.

\begin{proof}[Proof of Theorem \ref{thm:simplifications}]
We begin with the claimed restrictions on $\sgn_\theta(\rho)$.
Our source of these constraints is that if $\pi_1(G/P_{\theta})^{\iota}$ is abelian, then $\sgn_\theta(\rho) = e$ by Prop.~\ref{cor:signs-general-containment}.
By \S\ref{ss:centers-commutators}, this is true whenever $\theta \not\supseteq \Theta$ for a nontrivial $\Theta$ for which $(\mathfrak{g},\Theta)$ is Guichard-Wienhard positive.
It is also true for $G = \PSL(n,\Rf)$ by Lem.~\ref{lem:opposition-invariant-abelian}.
When $G$ is Hermitian of tube type, this follows from the fact that $\pi_1(G/P_\Delta)$ is abelian.
This proves the claimed constraints on $\sgn_\theta(\rho)$.

We next give cases in which $[\xi]^{2g-2} = e$.
As $2g-2$ is even, to prove this it suffices to show that $[\xi]^2 = e$.
For the split groups with $\Delta$ of type $B_p, D_q, E_8, F_4,$ and $G_2$ ($p \geq 3, q \geq 4$), consulting Table~\ref{table:bourbaki} and applying Lem.~\ref{prop:general-homotopy-restrictions} shows that $[\xi]^2 = e$, as desired. 
The case of $A_{4n+1}$ $(n \geq 1)$ follows from Lem.~\ref{lem:limit-curve-squares}, and the case of $E_6$ follows from examining Table~\ref{table:bourbaki} and then proceeding as in the case of $A_5$.
If $G$ is not split and not Hermitian of tube type, then by Fact~\ref{fact:wiggerman}, the only remaining cases where $[\xi]$ can be nontrivial are $\mathrm{PSO}(p,q)^0$ with $2 < p < q-1 $ and the exceptional real Lie groups with restricted root system of type $F_4$.
For such groups, Table~\ref{table:bourbaki} contains no symplectic representations and so we conclude $[\xi] \in \{e,c\}$ and so $[\xi]^{2g-2} = e$.
This establishes the desired cases where $[\xi]^{2g-2} =e$.

We next turn to giving cases where $[\xi]^{2g-2} = c^{g-1}$, which occurs if and only if $[\xi]^2 = c$.
The case of $\PSL(4n+2,\Rf)$ $(n \geq 1)$ follows from Lem.~\ref{lem:limit-curve-squares}, and the case of $E_{7(7)}$ follows from Lem.~\ref{prop:general-homotopy-restrictions}, Table~\ref{table:bourbaki}, and that $(t_{\alpha_2} t_{\alpha_5} t_{\alpha_7})^2 = c^3 = c$.
Finally, in $\SL(3,\Rf)$, an Anosov representation $\rho : \Gamma_g \to \SL(3,\Rf)$ is Hitchin if and only if $\rho$ is convex cocompact by work of Choi-Goldman \cite{choi1993convex,goldman1990convex}.
By Prop.~\ref{prop:monotone-characterization}, this shows that if $\rho : \Gamma_g \to \SL(3,\Rf)$ is non-Hitchin then $\pi_\Delta([\xi]) = t_1 t_2$ and so $[\xi]^2 = t_1 t_2 t_1 t_2 = c^3 = c$, as desired.

In $\SL(2k+1, \Rf)$, the constraint $[\xi]^{2g-2} \in \{ e, c^{g-1} \}$ follows from the fact that all elements of $\F_\Delta(\SL(2k+1, \Rf))$ have order at most $4$.

The parity constraints on $[\xi]$ for Hermitian groups of tube type in Table~\ref{table:constraints} follow directly from Lem.~\ref{prop:general-homotopy-restrictions} combined with Table~\ref{table:bourbaki}.
The remaining claim on indices is immediate from Milnor-Wood type inequality in this setting, which states that $|j_\theta(\chi(\rho))| \leq \text{rank}_\Rf(G) (2g-2) t_\beta$ (e.g.~\cite{burgerIozziLabourieWienhard2005,clercOrsted2001maslov}).$\qed$
\end{proof}

Theorems \ref{thm:components-split}, \ref{thm:components-hermitian}, and \ref{thm:components-PO} are all consequences of Theorem \ref{thm:simplifications}, together with statements on visibility homomorphisms $j_\theta$.
In the case of split groups, the claims on $j_\theta$ are simple and we can immediately deduce Theorem \ref{thm:components-split}.

\begin{proof}[Proof of Theorem \ref{thm:components-split}]
	First, if $G$ is split and $B = P_\Delta$ is a Borel subgroup, then the Langlands decomposition $B = M AN$ shows that the identity component $B_0$ of $B$ is given by $AN$, which is contractible.
	This implies that $H_\Delta$ is trivial, and so $j_\Delta$ is an isomorphism and Theorem \ref{thm:main} gives a formula for $\chi(\rho)$.
	
	The desired constraints are immediate corollaries of Theorems \ref{thm:main} and \ref{thm:simplifications}, and the sizes of $\pi_1(G)$ are given in \cite[Table 10]{onishchikVinberg1990Lie}.
	$\qed$
\end{proof}

In the setting where $G$ is a connected simple split real Lie group and $\theta \subsetneqq \Delta$, we remark that examining the constraints given by applying Theorems \ref{thm:main} and~\ref{thm:simplifications} in the case of $\theta \subsetneqq \Delta$, no information is lost beyond what is made necessary by applying $j_\theta$.
Here is a precise statement; there is an analogue for Theorem \ref{thm:components-PO}.

\begin{rmk}\label{thm:components-proper}
	Let $G$ be a Lie group appearing in Theorem~\ref{thm:components-split} and let $\theta \subset \Delta$.
	Let $X_\Delta \subset \pi_1(G)$ be the set of characteristic invariants allowed for $\Delta$-Anosov representations by Theorem~\ref{thm:components-split}. 
	Then $j_\theta (\chi(\rho)) \in j_\theta(X_\Delta)$ for all $P_\theta$-Anosov representations $\rho : \Gamma_g \to\nolinebreak G$.
\end{rmk}

\subsection{Visibility: typical case}\label{ss:visibility:typical}

In the next two subsections, we now record information about the visibility homomorphisms $j_\theta$, which includes the last information needed for Theorem \ref{thm:components-PO} and everything remaining except constructions of examples for Theorem \ref{thm:components-hermitian}.
We generally move from general considerations towards specific cases.

Let us begin with some general observations.
First, if $\beta \in \pi_1(G/P_\theta)$ then $\beta^2 \in J_\theta$ by Rmk.~\ref{rem:squares-in-J}.
In particular, if $\pi_1(G/P) \cong \Zf$, then $2 \pi_1(G/P) \subset J_\theta$.
Similarly, if $C_\theta(G) \neq e$, then there is some $\alpha \in \Delta^1$ so $t_\alpha^2 = c$, and hence $C_\theta(G) \subset J_\theta$.
This implies that if $\Theta \subset \theta$ is Guichard-Wienhard positive, then $j_\theta$ is nontrivial.

We also have the restriction that $\mathrm{Im}(j_\theta) \subset Z(\pi_1(G/P_\theta))$.
In cases where $Z(\pi_1(G/P_\theta))$ is small, this can allow us to quickly deduce the image of $j_\theta$.
For instance, if $G$ has reduced root system of type $F_4$ and $\Theta$ is the collection of long roots, then $Z(\pi_1(G/P_\Theta)) \cong \Zf/2\Zf$.
For the non-split groups $G$ with reduced root system of type $F_4$ there is an isomorphism $\pi_1(G/P_\Theta) \cong \pi_1(G/P_{\Delta})$, and so $J_{\theta} = \langle c \rangle$ if $\Theta \subset \theta$ and $J_\theta$ is trivial otherwise.
The same result is obtained for the split real form $F_{4(4)}$ using that $\pi_1(F_{4(4)}) \cong \Zf/2\Zf$.
A similar argument allows one to deduce the image of $J_\Delta$ for the split groups of type $A_n, D_n, E_6, E_7, E_8, G_2$, and $B_n$ with $n$ even.

When this is not enough to fully understand $J_\theta$, it is useful to explicitly analyze the relevant elements of $\pi_1(G)$ through representations.

\subsubsection{{$\PSO(p,q)^0$}}

When $p, q$ are even, then $\SO(p,q)^0$ contains $-\mathbb{1}$, and we are interested in the image of $-\mathbb{1}$ in $\pi_1(G/P_{\Theta})$.
The behavior here is simple to treat with the help of Lem.~\ref{lem:prox-facts}.
Let $\tau_1$ be the fundamental proximal representation associated to $\alpha_1$ (Def.~\ref{def:fund-prox-reps}).
Then $\tau_1$ is just the defining representation of $\mathrm{SO}(p,q)$ in $\SL(p+q,\Rf)$, and so $-\mathbb{1}$ maps to $-\mathbb{1}$.
Then in $\SL(p+q,\Rf)$, the element $-\mathbb{1}$ embeds as the generator of $\pi_1(\RP^{p+q-1})$, from which it follows that, viewing $-\mathbb{1}$ as an element of $\pi_1(G/P_\Theta)$, we have $\pi_{\alpha_1}(-\mathbb{1}) \neq e$.
This allows us to deduce Theorem \ref{thm:components-PO}:

\begin{proof}[Proof of Theorem \ref{thm:components-PO}]
When $p > 2$, the above implies that $j_\Theta(-\mathbb{1}) \neq c$, and so $\# J_\Theta \geq 4$.
As $\# Z(G/P_\Theta) \leq 4$ by Prop.~\ref{lem:centers}, this shows $\# J_\Theta = 4$.

The constraint $j_\Theta(\chi(\rho)) \in \{e,c\}$ is immediate from the constraints $\sgn_\theta(\rho), [\xi]^{2g-2} \in \{e,c\}$ and Theorem \ref{thm:main}.
The order of $\pi_1(G)$ is given by \cite[Table 10]{onishchikVinberg1990Lie}. $\qed$
\end{proof}

The above discussion also allows us to deduce the behavior of $j_\theta$ for other groups $\PSO(p,q)^0$ with $2 \leq p < q-1$.
First, in the special case $p = 2$, we have $\pi_1(G/P_\Theta) \cong \Zf$ and our discussion shows that $-\mathbb{1} \notin 2\Zf$.
Since $2\Zf \subset j_\Theta(\pi_1(G))$, this shows that $j_\Theta$ is surjective.

When, on the other hand, $p$ or $q$ is odd, then $-\mathbb{1}$ is not contained in $\SO(p,q)^0$, and the image of $\tau_1$ intersects $\pm \mathbb{1} \subset \mathrm{GL}(n,\Rf)$ in $\{\mathbb{1}\}$.
This shows that the image of $J_{\{\alpha_1\}}$ under the induced map $\pi_1(G/P_{\alpha_1}) \to \pi_1(\RP^{p+q-1})$ is trivial.
By Lem.~\ref{lem:prox-facts}, this shows that $J_{\alpha_1} \subset 2 \pi_1(G/P_{\alpha_1})$.
By consulting Lem.~\ref{lem:centers}, this shows that when $p > 2$ that $\# J_\Theta = 2$.
On the other hand, when $p = 2$ and $q$ is odd, this shows $J_\Theta = 2 \pi_1(G/P_{\alpha_1})$.

\subsection{Visibility: Hermitian Lie groups}

For groups $G$ with restricted root system of type $C_n$, deductions that rely on the center of $\pi_1(G/P_\theta)$ being small run into the problem that $\pi_1(G/P_\Delta)$ is abelian.
So a different approach from \S\,\ref{ss:visibility:typical} is needed in this case.
We shall see that the approach used to analyze $\mathrm{PSO}(2,q)^0$ above largely extends to the general case after being rephrased in the correct manner; the question comes down to understanding when there is an element in $G$ like $-\mathbb{1}$ in $\SO(2,2k+1)^0$ that lands on a generator of $\pi_1(G/P_{\alpha_n})$ under a fundamental proximal representation.
The answer is as follows:

\begin{prop}[$J_\Theta$ in Hermitian Groups]\label{prop:hermitian-single-or-double}
	Let $G$ be a simple real Hermitian Lie group of tube type with trivial center, and let $\Theta = \{\beta\}$ be the long simple restricted root.
	Then $\pi_1(G/P_\beta) \cong \Zf$ and $J_\Theta = \pi_1(G/P_{\beta})$ or $J_\Theta = 2 \pi_1(G/P_\beta)$.
	We have $\pi_1(G/P_{\beta}) = J_\Theta $ if and only if $G = \mathrm{PSO}(2,2p)^0, \PSp(4k+2,\Rf), \mathrm{PSU}(p,p), \mathrm{PSO}^*(4p)$, or $E_{7(-25)}$ ($k \geq 1, p \geq 2$).	
\end{prop}

To treat this question systematically, which is desirable to avoid heavy computations for the exceptional group $E_{7(-25)}$, the point of view of linear algebraic groups proves useful.
We will recall the relevant notions from algebraic groups in \S\,\ref{sss:alg-groups-reminders}, then prove Prop.~\ref{prop:hermitian-single-or-double} in \S\,\ref{sss:visibility-computations-hermitian}.
We have arranged the proofs to do as much as possible in the setting of complex linear algebraic groups.

\subsubsection{Reminders from complex algebraic groups}\label{sss:alg-groups-reminders}

Let $\mathfrak{g}$ be a real simple Lie algebra, defined by a Cartan involution $\vartheta$ of $\mathfrak{g}^\Cf$.
Given a simple complex linear algebraic group $\mathbb{G}$ with Lie algebra $\mathfrak{g}^\Cf$, let $\mathbb{G}(\Rf)$ be the real points of $\mathbb{G}$.
By \eg~\cite[Prob.\,4, p.\,101]{onishchikVinberg1990Lie}, $\mathbb{G}(\Rf)$ is a real form of $\mathbb{G}$ and so in particular has Lie algebra $\mathfrak{g}$.
Let $P_r \subset \mathfrak{h}^*_{\Cf}$ be the root lattice of $\mathfrak{g}^\Cf$ and let $P_w \subset \mathfrak{h}^*_{\Cf}$ be the weight lattice.

We note that $\mathbb{G}(\Rf)$ need not be connected in the real topology: for instance, if $\mathbb{G} = \PSL(2,\Cf)$, then $\mathbb{G}(\Rf) = \PGL(2,\Rf)$.
An informative comment on what is happening with this phenomenon is that the matrix $\diag(i, -i)$ is mapped to a real point of the image of the adjoint representation of $\SL(2,\Cf)$.

We fix a maximal torus $H_{\Cf}$ of $\mathbb{G}$, and let $\mathbb{X}(H_\Cf)$ denote the groups of characters of $H_{\Cf}$.
Taking differentials at $e$ embeds $\mathbb{X}(H_\Cf)$ into $\mathfrak{h}_\Cf^*$.
Any irreducible representation $\tau : \mathbb{G}\to \SL(n,\Cf)$ induces a character $X(\tau)$ on $H_{\Cf}$ by examining the action of $H_\Cf$ on the highest weight space of $\tau$.
We have $P_r \subset \mathbb{X}(H_{\Cf}) \subset P_w$, and taking the character induced by an irreducible representation gives a bijection between isomorphism classes of irreducible representations of $\mathbb{G}$ and dominant weights contained in $\mathbb{X}(H_{\Cf})$.

In particular, the elements of $\mathbb{X}(H_{\Cf})$ correspond to the highest weight representations of $\mathfrak{g}^{\Cf}$ that integrate to representations $\mathbb{G} \to \SL(V)$, instead of only representations $\mathbb{G} \to \PSL(V)$.
This fact is responsible for the utility of the perspective of algebraic groups to Prop.~\ref{prop:hermitian-single-or-double}.

The complex linear algebraic groups $\mathbb{G}$ with Lie algebra $\mathfrak{g}^\Cf$ are classified by lattices $P$ so that $P_r \subset P \subset P_w$, by the identification of $\mathbb{X}(H_\Cf)$ with such a lattice.
The two extreme cases are the \textit{adjoint group} $\mathbb{G}_{ad}$ with $\mathbb{X}(H_\Cf) = P_r$ and the \textit{algebraically simply connected group} $\mathbb{G}_{sc}$ with $\mathbb{X}(H_\Cf) = P_w$.

\begin{ex}
	The algebraically simply connected group with Lie algebra $\sll(2,\Cf)$ is $\SL(2,\Cf)$, and $\PSL(2,\Cf)$ is the corresponding adjoint group.
	In this example, the difference in the sizes of $\mathbb{X}(H_\Cf)$ corresponds to all highest weight representations of $\SL(2,\Cf)$ lifting to $\SL(n,\Cf)$, while only odd-dimensional representations of $\SL(2,\Cf)$ give maps $\PSL(2,\Cf) \to \SL(n,\Cf)$.
\end{ex}

As we are working over $\Cf$, algebraic simple connectivity and the usual sense of simple connectivity in the analytic topology coincide; we warn the reader that this is not the case for more general fields, including for $\Rf$.
The terminology is in general motivated by a parallel phenomenon to the covering space correspondence in topology.
In particular, if $\mathbb{G}$ and $\mathbb{G}'$ have maximal tori $H_\Cf$ and $H_{\Cf}'$ with $\mathbb{X}(H_{\Cf}) \supset \mathbb{X}(H_{\Cf}')$ then there is an isogeny $\mathbb{G} \to \mathbb{G}'$ with kernel contained in $Z(\mathbb{G})$ isomorphic to $\mathbb{X}(H_{\Cf}) / \mathbb{X}(H'_{\Cf})$ \cite{chevalley2005classification}.
In particular, the center of $\mathbb{G}_{sc}$ is identified with $P_w /P_r$ and $\mathbb{G}_{ad}$ has trivial center.
This is responsible for the terminology (\eg~\cite[p.\,58]{humphries1972introduction}) that the \textit{fundamental group of a root system} $\Delta$ is the quotient $P_w / P_r$.
 
Let $\mathbb{G}_{sc}(\Rf)$ be the group of real points of $\mathbb{G}_{sc}$, given the analytic topology.
Then $\mathbb{G}_{sc}(\Rf)$ is connected.
The source for this fact is Borel-Tits \cite[Cor.\,4.7]{borelTits1972complements}, who say that this was known to Cartan.

\subsubsection{Visibility computations}\label{sss:visibility-computations-hermitian}

We are now ready to state and prove the lemma from which we will deduce Prop.~\ref{prop:hermitian-single-or-double}.

\begin{lem}\label{lem:from-alg-groups}
	Let $G$ be a Hermitian simple real Lie group of tube type with trivial center, and let $\beta$ be the long restricted root of $\Delta$.
	Let $\alpha \in \Delta_\Cf$ be the root that restricts to $\beta$ and $\omega_\alpha$ the corresponding fundamental weight.
	Let $\mathbb{G}_{sc}$ be the algebraically simply connected Lie group with Lie algebra $\mathfrak{g}^\Cf$, and let $\tau_\alpha : \mathbb{G}_{sc} \to \SL(V(\omega_\alpha))$ be the representation with character $\omega_\alpha$.
	
	Then $J_{\{\beta\}} = \pi_1(G/P_\beta)$ if and only if $-\mathbb{1} \in \tau_\alpha(\mathbb{G}_{sc}(\Rf))$.
\end{lem}

\begin{proof}
	Note that in the real topology, $\mathbb{G}_{sc}(\Rf)$ is a connected real Lie group with Lie algebra $\mathfrak{g}$ and so is a connected covering of $G$. 
	By Lem.~\ref{lem:prox-facts}, factoring $\tau_\alpha$ to a map $G \to \PSL(V_\Rf(\omega_\alpha))$ induces a surjective homomorphism $\iota_\alpha : \pi_1(G/P_\beta) \to \pi_1(\mathbb{P}(V_\Rf(\omega_\alpha)))$.
	By construction $J_{\{\beta\}}$ is the image of the center of $\widetilde{G}$ in $\pi_1(G/P_\beta)$, and $\iota_\alpha(\pi_1(G/P_\beta))$ is the image of $\tau_\alpha(Z(\widetilde{G}))$ in $\pi_1(\mathbb{P} (V_\Rf(\omega_\alpha)))$.
	
	We can examine this map through the partial covering $\mathbb{G}_{sc}(\Rf)$.
	In particular, because $\tau_{\alpha}(\mathbb{G}_{sc}(\Rf))$ is contained in $\SL(V_{\Rf}(\omega_\alpha))$, the image of $\pi_1(\SL(V_\Rf(\omega_\alpha)))$ in $\pi_1(\PP(V_\Rf(\omega_\alpha)))$ is trivial, and $j_{\alpha_1}(-\mathbb{1})$ generates $\pi_1(\PP(V_\Rf(\omega_\alpha)))$, we see that $J_{\beta}$ strictly contains $2 \pi_1(G/P_\beta)$ if and only if $-\mathbb{1} \in \tau_\alpha(\mathbb{G}_{sc}(\Rf))$.
	$\qed$
\end{proof}

The condition $-\mathbb{1}\in \tau_\alpha(\mathbb{G}_{sc})$ can be checked for Hermitian groups of tube type with information on root systems that is readily available, through the following.

\begin{cor}\label{cor:deduce-one-or-two}
	In the setting of Lem.~\ref{lem:from-alg-groups}, suppose that $Z(\mathbb{G}_{sc}) = Z(\mathbb{G}_{sc}(\Rf))$. Then $\omega_\alpha \in P_r$ if and only if $J_{\beta} = 2\pi_1(G/P_{\beta})$.
\end{cor}

\begin{proof}
	First, if $\omega_\alpha \in P_r$, then $\tau_\alpha$ factors to the group $\mathbb{G}_{ad}$ with trivial center, and so $-\mathbb{1} \notin \tau_\alpha(\mathbb{G}_{sc})$ and the claim follows from Lem.~\ref{lem:from-alg-groups}.
	On the other hand, if $\omega_\alpha \notin P_r$, then $\tau_\alpha$ does not factor to $\mathbb{G}_{ad}$ and so there is an element $z \in Z(\mathbb{G})$ that is not mapped to $e$.
	By hypothesis $z \in  \mathbb{G}_{sc}(\Rf)$.
	Because $\omega_\alpha$ is defined over $\Rf$ by Lem.~\ref{lem:prox-facts}.(\ref{claim:prox-type-I}), $\tau_\alpha(z) \in \SL(V_\Rf(\omega_\alpha))$ and hence $\tau_\alpha(z) = -\mathbb{1}$.
	So the claim follows from Lem.~\ref{lem:from-alg-groups}.	$\qed$
\end{proof}

We now prove Prop.~\ref{prop:hermitian-single-or-double}.

\begin{proof}[Proof of Prop.~\ref{prop:hermitian-single-or-double}]
	We claim that for all Hermitian Lie groups of tube type, we have $Z(\mathbb{G}_{sc}) = Z(\mathbb{G}_{sc}(\Rf))$.
We note that this is not true for general real simple Lie groups; for instance, it is false for $\mathfrak{g}= \sll(n,\Rf)$.
It seems instructive to do the example of $\mathrm{PSU}(k,k)$ by hand, before referring to tables for the others.
The Lie algebra $\mathfrak{su}(2k)$ is a real form of $\sll(2k,\Cf)$, and we have $\mathbb{G}_{sc} = \SL(2k,\Cf)$ and $\mathbb{G}_{sc}(\Rf) = \mathrm{SU}(k,k)$.
The center of $\SL(2k,\Cf)$ consists of the scalar matrices that are $2k$-th roots of unity, i.e.~$\{\exp^{j \pi i/k} \mathbb{1} \}$ $(0 \leq j \leq 2k)$, and all of these are contained in $\mathrm{SU}(k,k)$.
So the claim holds in this case.

For other Lie groups (or just as well $\mathrm{PSU}(k,k)$), the centers of real non-compact Lie groups are extensively documented in Onishchik-Vinberg \cite[Table\,10]{onishchikVinberg1990Lie}.
In that table, the group $\mathbb{G}_{sc}(\Rf)$ is referred to as $G_{\mathrm{lin}}$, the center of the universal covering of $G$ is referred to as $Z(G)$, and the center of $G_{\mathrm{lin}}$ is given by $Z(G)/\Lambda(G)$, in the notation of the table.
The verifications that $Z(\mathbb{G}_{sc}) = Z(\mathbb{G}_{sc}(\Rf))$ for the remaining groups $G= \PSp(2k,\Rf), \PSO^*(4k), \PSO(2,q)^0$, and $E_{7(-25)}$ ($k \geq\nolinebreak 2, q \geq 3$) are direct from consulting \cite[Table\,10]{onishchikVinberg1990Lie}, examining the Satake diagram of $\mathfrak{g}$, and comparing this to the computation of $P_r/P_w$ (\eg~\cite[p.\,68--69]{humphries1972introduction}).

So Cor.~\ref{cor:deduce-one-or-two} applies, and the question reduces to checking if $\omega_\alpha \in P_r$, for which one needs expressions of fundamental weights in terms of roots.
These expressions appear in Bourbaki \cite[Ch.\,6, \S\,4.7]{bourbaki1968groupesAlgebresIVtoVI}.
Consulting this, one sees that the only cases for which $\omega_\alpha \in P_r$ are $\mathrm{SO}(2,2k+1)^0$ and $\PSp(4k, \Rf)$.
So the result follows. $\qed$
\end{proof}

\subsection{Examples and sample constraints}\label{ss:examples-and-samples}

In this subsection, we give the constructions of Anosov representations and sample component constraints noted in the introduction.
In constructions of representations, the following elementary fact will be repeatedly useful.

\begin{lem}\label{lem:chi-in-products}
	Let $G$ be a connected real Lie group, let $\rho, \rho' : \Gamma_g \to G$ be any representations of $\Gamma_g$, and suppose that $\rho(\Gamma_g) \subset Z_G(\rho'(\Gamma_g))$.
	Then the product $\rho \rho' : \gamma \mapsto \rho(\gamma) \rho'(\gamma)$ is a representation $\Gamma_g \to G$ and $\chi(\rho \rho') = \chi(\rho) + \chi(\rho')$.
\end{lem}

\subsubsection{Representations with nonvanishing sign invariant}\label{ss:nonvanishing-sign-exs}

We begin by using work of Kineider-Troubat \cite{kineiderTroubat2026connected} to produce $\Delta$-Anosov representations
in $\SO(n,3n)^0$ with nonvanishing $\sgn_\Delta(\rho)$ for all $n \geq 3$.
Throughout the following, let $n \geq 3$.

We write $\Rf^{n,3n} = \bigoplus_{i=1}^n W_i$ as a direct sum of $n$ copies of $\Rf^{1,3}$.
We write as $s_i' \in \SO(n,3n)$ the element that preserves this decomposition and so that $s_i'|_{W_j} = (-1)^{\delta_{ij}}\mathbb{1}$.
Then $s_i'$ is an element of the non-identity component of $\mathrm{SO}(n,3n)$.
We write $s_i = s_i' s_{n}'$, which is an element of $\mathrm{SO}(n,3n)^0$.
The elements $s_i$ all commute with each other, and generate a group $\mathcal{S}$ isomorphic to $(\Zf/2\Zf)^{n-1}$.

The $\Theta$-flag manifold of $\SO(n,3n)^0$ is given by flags $f = (V_1, \dots, V_{n-1})$ of isotropic subspaces $V_i$ of dimension $i = 1, \dots, n-1$ of $\Rf^{n,3n}$.
Let $P_\Theta$ be the stabilizer of a reference flag $f_0$.
The group $\MG_{\Theta}(\SO(n,3n)^0)$ is isomorphic to $(\Zf/2\Zf)^{n-1}$, and is identified with $\pi_0(P_\Theta)$.
The isomorphism is given by placing a $1$ in all indices $i$ where $\ell \in L_\Theta$ reverses the orientation of $V_i$, and zeroes on the other indices.

Kineider-Troubat \cite{kineiderTroubat2026connected} note that as a consequence of work of Deroin-Tholozan \cite{deroinTholozan2016dominating}, there are sequences $\rho_1, \dots, \rho_n$ of quasi-Fuchsian representations $\Gamma_g \to \SO(1,3)^0$ for which each $\rho_i$ strictly dominates $\rho_{i+1}$.
In particular, this shows that with respect to the decomposition of $\Rf^{n,3n}$ above, the representation $\vec{\rho} = \bigoplus_{i=1}^n \rho_i$ is $P_\Delta$-Anosov.

Because irreducibly embedded Fuchsian representations $\rho: \Gamma_g \to \SO(2,1)^0$ have $\sign_\Delta(\rho(\gamma)) = e$ $(\gamma \in \Gamma_g)$, we have $\sign_{\Theta}(\vec{\rho}(\gamma_g)) = e$ for all $\gamma \in \Gamma_g$.
It follows that $\sgn_\Theta(\vec{\rho}) = e$.

We note that $\mathcal{S} \subset Z_{\SO(n,3n)^0}(\vec{\rho}(\Gamma_g))$, and so multiplying $\rho$ by a representation $\nu : \Gamma_g \to \mathcal{S}$ gives a new representation to $\SO(n,3n)^0$ that remains $P_\Delta$-Anosov.
Furthermore, one checks that for all $\gamma \neq e$ in $\Gamma_g$ that the map $\mathcal{S} \to \MT(\SO(n,3n)^0)$ given by $s \mapsto \sign_\Theta(s \vec{\rho}(\gamma))$ is an isomorphism.
So let $\nu : \Gamma_g \to \mathcal{S}$ be a representation so that $\sign_\Theta(\nu(a_1) \vec{\rho}(a_1)) = \sign_{\alpha_1}$ and $\sign_\Theta(\nu(b_1) \vec{\rho}(b_i)) = \sign_{\alpha_2}$, and all other $\nu(a_i)$ and $\nu(b_i)$ are trivial.
Let $\bar{\rho} = \nu \vec{\rho}$.
Then $[\sign_\Theta(\bar{\rho}(a_1)), \sign_\Theta(\bar{\rho}(b_1))] = c$ and $[\sign_\Theta(\bar{\rho}(a_i)), \sign_\Theta(\bar{\rho}(b_i))] = e$ for all $1 < i \leq g$.

So $\varepsilon_{\Theta}(\rho) = c$.
Because the element $\ell_n \in \MG_\Delta(\SO(n,3n)^0)$ corresponding to the short root $\alpha_n$ is contained in $Z(\MG_\Delta(\SO(n,3n)^0))$ this implies $\varepsilon_\Delta(\rho) = c$, as well.
We conclude that, as desired:

\begin{prop}
	Let $n \geq 3$. Then representations $\bar{\rho}: \Gamma_g \to \SO(n,3n)^0$ of the form above are $P_\Delta$-Anosov and have $\sgn_\Delta(\bar{\rho}) = c$.
\end{prop}

\subsubsection{Sample component constraints and constructions}\label{ss:constructions-components-exs}

In this paragraph, we explain how to deduce the consequences of Theorem~\ref{thm:main} in \S\ref{ss:sample-applications} and other remarks made in the introduction, then conclude by deducing Theorem \ref{thm:components-hermitian}.

First, we discuss the action of $\PGL(n,\Rf)$ by conjugacy on the connected components of $\mathfrak{X}_{\PSL(2n,\Rf)}(\Gamma_g)$.
With respect to a basis $(e_i)_{i=1}^n$ of~$\Rf^n$, an element of $\PGL(n,\Rf)$ that represents the negative determinant component is $g_- = (-1, 1, \dots, 1)$.
Conjugation by this element preserves $P_i$, and so induces a map on each $\Gr_k(\Rf^n)$ and on $\pi_1(G/P_\Delta)$.
The fundamental group of $\Gr_k(\Rf^n)$ is generated by the curve $\gamma_t = A_{n-k} + l_t$ where $A_{n-k} = \text{span}(e_2, \dots, e_{k-1})$ and $t_t = \Rf ( \cos(t) e_1 + \sin(t) e_n)$ for $0 \leq t \leq \pi$.
The action of $g_-$ reverses the parameterization of $\gamma_t$, and so induces a map on $\pi_1(G/P_\Delta)$ that sends $t_i \to t_i^{-1}$ for all $i \in \{1, \dots, n-1\}$ in the notation of Fact~\ref{fact:wiggerman}.
It follows that conjugation by $g_-$ acts by the negation homomorphism on the abelian group $\pi_1(G)$.
The claims on this action in \S\,\ref{ss:sample-applications} now follow.

The constraints on $\chi(\rho)$ needed to deduce the restriction statements on components in \S\,\ref{ss:sample-applications} have already been demonstrated; what remains are some statements on sharpness that require constructions of Anosov representations with certain characteristic invariants.

Let us begin with an example that demonstrates the necessity of taking $j_\theta(\chi(\rho))$ in Theorem~\ref{thm:main}, and shows that for all $n \geq 4$ there are $P_1$-Anosov representations in both $\mathcal{C}(e)$ and $\mathcal{C}(c)$.

Suppose $g\geq 3$ and let $\rho_b : \Gamma_g \to \mathrm{SL}_2(\Rf)$ have Euler number $2$.
By \cite{deroinTholozan2016dominating}, there is a Fuchsian representation $\rho_m: \Gamma_g \to \mathrm{SL}_2(\Rf)$ strictly dominating $\rho_b$.
Let $\rho_{c} \in \mathrm{Hit}_3(S_g)$ be the second symmetric product of $\rho_m$.
By strict domination, the representations $\rho_m' = \rho_m \oplus \rho_b \oplus \mathbb{1}_{n-4}$ ($n \geq 4$) and $\rho_c' = \rho_c \oplus \rho_b \oplus \mathbb{1}_{n-5}$ ($n \geq 5$) are $P_1$-Anosov.
One notes that $\sgn_\theta(\rho) = \sgn_\theta(\rho') = e$ because $\MG_{\{\alpha_1, \alpha_{n-1}\}}(\PSL(n,\Rf))$ is abelian, and that $\rho$ and $\rho'$ have identical limit maps by construction.

An argument using the homomorphism $\widetilde{\PSL}(2,\Rf) \to \widetilde{\SL}(n,\Rf)$ induced by including $\SL(2,\Rf)$ as a diagonal $2\times 2$ block in $\SL(n,\Rf)$ shows that $\chi(\rho_b \oplus \mathbb{1}_{n-k}) = c$ for all $k \geq 1$.
Combining this with Lem.~\ref{lem:chi-in-products},

\begin{ex}\label{ex:limit-curve-indifferent}
	For $n \geq 4$, exactly one of $\rho_m \oplus \mathbb{1}_{n-2}$ and $\rho_m'$ lifts to $\widetilde{\mathrm{SL}}_n(\Rf)$.
	For $n \geq 5$, exactly one of $\rho_c \oplus \mathbb{1}_{n-3}$ and $\rho_c'$ lifts to $\widetilde{\mathrm{SL}}_n(\Rf)$.
	However, $\rho_m \oplus \mathbb{1}_{n-2}$ and $\rho_m'$ (\resp~$\rho_c \oplus \mathbb{1}_{n-3}$ and $\rho_c'$) have identical values of $\sgn_\theta$ and~$[\xi]$.
\end{ex}

For $\SL(2n+1,\Rf)$, the relevant existence claims for Borel Anosov representations follow from Theorem~\ref{thm:main} and showing that there are non-Hitchin Borel Anosov representations with limit curves of both orders $2$ and $4$.
These are supplied by sums $\rho_1 \oplus \rho_2$ where $\rho_1 : \Gamma_g \to \SL(2k+1,\Rf)$ and $\rho_2 : \Gamma_g \to \SL(2j,\Rf)$ are Hitchin and have $j \equiv 0 \pmod 2$ and $j \equiv 1 \pmod 2$, respectively.
We use the convention that the trivial representation in $\SL(1,\Rf)$ is Hitchin here.

\subsubsection{Hermitian Groups}\label{sss:hermitian-conclusion}
We now give examples in Hermitian groups of tube type as described in the introduction, and then indicate how Theorem \ref{thm:components-hermitian} follows from the above development.

In $\Sp(2n,\Rf)$, examples of maximal representations are given as follows.
Let $x_1, y_1, \dots, x_n, y_n$ be a symplectic basis for $\Rf^n$ with the standard symplectic form.
With respect to the decomposition $\Rf^{2n}= \oplus_{i=1}^n \langle x_i , y_i\rangle$, embed $\SL(2,\Rf) \to \Sp(2n,\Rf)$ by the map $\iota_n : A \mapsto (A, A, \dots, A)$.
Then one sees that $\iota_n \circ \rho$ has $\chi(\iota_n \circ \rho) = n (g-1)$, where working in $\Sp(2n,\Rf)$ instead of $\PSp(2n,\Rf)$ results in the division by $2$.
To change the characteristic invariants, let $\rho'$ be a Fuchsian representation in the opposite Fuchsian component, \ie~$\chi_{\SL(2,\Rf)}(\rho) = -(g-1)$.
Then $P_n$-Anosov representations with the desired characteristic invariants are given by sums $(\bigoplus_{i=1}^j \rho) \oplus (\bigoplus_{i=j+1}^n \rho')$ with respect to the above decomposition, where the values of $\chi$ are deduced with Lem.~\ref{lem:chi-in-products}.

These examples give us the final input needed to deduce Theorem \ref{thm:components-hermitian}:

\begin{proof}[Proof of Theorem \ref{thm:components-hermitian}]
	The constraint on $j_\theta(\chi(\rho))$ is due to Theorems \ref{thm:main} and \ref{thm:simplifications} and the claim on the image of $j_\theta$ is Prop.~\ref{prop:hermitian-single-or-double}.
	
	What is left is the claim that all values of $j_\theta(\chi(\rho))$ allowed by Theorem \ref{thm:components-hermitian} occur in examples.
	This follows exactly as in the case of $\Sp(2n,\Rf)$, using the distinguished copy of $\SL(2,\Rf)^{\text{rank}_\Rf(G)}$ associated to the maximal polydisk in $G$ \cite[Example 3.9]{burgerIozziLabourieWienhard2005} together with the property that a Fuchsian representation into one factor has limit curve a generator of $\pi_1(G/P_\beta)$.
	This can be deduced, for instance, by using the description of the maximal polydisk in \cite[Part I]{wolf1972fine} to see that each curve associated to the factor $\mathfrak{s}_i$ of the associated $\sll(2,\Rf)^{\mathrm{rank}_\Rf(G)}$ has the same image in $\pi_1(G/P_{\{\beta\}})$, and that the examples of \cite[Example 3.9]{burgerIozziLabourieWienhard2005} attain the maximal Toledo invariant.
	$\qed$
\end{proof}

\subsection{An alternative proof of \eqref{eqn:components-hermitian} in Theorem~\ref{thm:components-hermitian}} \label{ss:other-proof-Hermitian}

After this work was completed, Marc Burger pointed out to us that \eqref{eqn:components-hermitian} can also be deduced from a result of his with Iozzi and Wienhard on bounded cohomology \cite{burgerIozziWienhard2010surface}, as follows.
We thank him for his input.

Assume that $G$ is Hermitian and simple and let $\theta = \{ \beta\}$ where $\beta\in\Delta$ is the long simple restricted root.
The symmetric space $G/K$ of~$G$ is biholomorphic to a bounded domain $\mathcal{D}$ in a complex vector space, on which $G$ acts by birational transformations defined on and preserving the closure~$\overline{\mathcal{D}}$.
The \emph{Shilov boundary} of~$\mathcal{D}$ is a certain $G$-invariant closed subset of the topological boundary $\partial\mathcal{D}$, which identifies with $G/P_\theta$.

Let $\mathcal{D}^{(3)}$ be the set of triples of pairwise distinct points in~$\mathcal{D}$, and $(G/P_\theta)^{(3)}$ the set of triples of pairwise transverse points in $G/P_\theta$, seen as the Shilov boundary of~$\mathcal{D}$.
The map from $\mathcal{D}^{(3)}$ to~$\Rf$ sending $(x,y,z)$ to $1/(2\pi)$ times the integral of $\omega$ over the geodesic triangle defined by $(x,y,z)$, extends continuously to a cocycle $\beta : (G/P_\theta)^{(3)} \to \Rf$ (\emph{generalized Maslov cocycle}) \cite{clerc2007invariant}.
By \cite{clercOrsted2001maslov} (see \cite[Cor.\,3.10]{burgerIozziWienhard2007hermitian}), if $\mathcal{D}$ (or equivalently $G/K$) is of tube type, then $\beta$ is constant on the connected components of $(G/P_\theta)^{(3)}$ and takes the values
\begin{equation} \label{eqn:values-beta-cocycle}
	-\frac{r}{2}, -\frac{r}{2}+1, \dots, \frac{r}{2}-1, \frac{r}{2}
\end{equation}
where $r:=\mathrm{rank}_{\Rf}(G)$.

Let us realize $\Gamma_g$ as a uniform lattice in $\PSL(2,\Rf)$, so that $\PSL(2,\Rf)$ acts on $\partial\Gamma_g \simeq\partial\mathbb{H}^2$.
By \cite[Th.\,3.3]{burgerIozziWienhard2010surface} and \cite[Th.\,5]{burgerIozzi2007bounded}, if $\rho : \Gamma_g\to G$ is a $P_\theta$-Anosov representation with limit curve $\xi : \partial\Gamma_g \to G/P_\theta$, then the Toledo number $j_\theta(\chi(\rho))$ is given, for any $(\eta,\eta',\eta'') \in (\partial\Gamma_g)^{(3)}$, by
$$j_\theta(\chi(\rho)) = (4g-4) \int_{\Gamma_g\backslash\PSL(2,\Rf)} \beta(\xi(h\cdot\eta), \xi(h\cdot\eta'), \xi(h\cdot\eta''))\,dh,$$
where $dh$ is the $\SO(2)$-invariant probability measure on $\partial \Hf^2$.
Since the set $(\partial\Gamma_g)^{(3)}$ is connected (see \eg~\cite[Fact\,A.1]{dancigerGK2018pseudohyperbolic}) and $\xi$ is continuous, there is a unique connected component $\mathcal{C}$ of $(G/P_\theta)^{(3)}$ such that $(\xi(h\cdot\eta), \xi(h\cdot\eta'), \xi(h\cdot\eta'')) \in \mathcal{C}$ for all $h\in\PSL(2,\Rf)$ and $(\eta,\eta',\eta'') \in (\partial\Gamma_g)^{(3)}$.
It then follows from \eqref{eqn:values-beta-cocycle} that $j_\theta(\chi(\rho))$ is of the form $(r - 2j) (2g-2)$ where $0 \leq j \leq r$ is an integer.

Conversely, by considering polydisks, we see as in \S\,\ref{sss:hermitian-conclusion} that any such value can be realized.

\subsection{Sambarino's question}

We now briefly explain how Theorem~\ref{thm:sambarino} can be deduced from Table~\ref{table:bourbaki}.

\begin{proof}[Proof of Theorem \ref{thm:sambarino}]
We note that for the given pairs $(G,\alpha)$ we have $\alpha = \iota(\alpha)$.

	Let $\Gamma$ be an infinite Gromov hyperbolic group and let $\rho : \Gamma_g \to G$ be a $P_\alpha$-Anosov representation with limit map $\xi : \partial\Gamma_g \to G/P_\alpha$.
	By hypothesis on the group $G$ and root $\alpha$, Lem.~\ref{lem:prox-facts}, Table~\ref{table:bourbaki}, and \eg~\cite[Lem\,1.1]{evansRiestenberg2025transverse}, the representation $\mathfrak{r}_{\alpha}$ preserves a symplectic form and $\tau_\alpha: G \to \PSp(2n,\Rf)$ induces a transversality preserving map $G/P_{\alpha} \to \PSp(2n,\Rf)/P_{\alpha_1}$ for some $n$.
	
	In \cite{pozzettiTsouvalas2024projective}, Pozzetti-Tsouvalas show that every tranverse circle in $ \PSp(2n,\Rf)/P_{\alpha_1}$ is maximal among transverse subsets.
	As $\xi(\partial \Gamma)$ is transverse for every Anosov representation, this implies that if $\alpha$ appears in Table~\ref{table:bourbaki}, then $\xi(\partial \Gamma)$ cannot properly contain a circle.
	By a result of Gabai \cite{gabai1992convergence}, this implies that $\Gamma$ contains a surface group or free group of finite index.
	$\qed$
\end{proof}

\bibliographystyle{plain}
\bibliography{refs}

\end{document}